\documentclass[11pt,a4paper]{article}
\usepackage[T1]{fontenc}
\usepackage{lmodern,amsmath,amssymb,amsthm,booktabs}
\usepackage[margin=30mm,top=30mm,bottom=30mm,headheight=17pt,headsep=6mm]{geometry}
\usepackage{microtype,fancyhdr,needspace,tikz}
\usepackage[unicode,hidelinks,bookmarksnumbered]{hyperref}
\usepackage{bookmark}
\hypersetup{pdftitle={Long-time dynamics of a free boundary model with preferred density at the fronts in a spatially periodic environment},pdfauthor={Wenjie Ni},
	pdfkeywords={Fisher-KPP equation, free boundary, periodic environment, spreading, transition, vanishing}}

\usepackage{xcolor}
\newif\ifshowrev
\showrevtrue

\allowdisplaybreaks[1]
\numberwithin{equation}{section}
\newtheorem{theorem}{Theorem}[section]
\newtheorem{proposition}[theorem]{Proposition}
\newtheorem{lemma}[theorem]{Lemma}
\newtheorem{corollary}[theorem]{Corollary}
\theoremstyle{definition}
\newtheorem{example}[theorem]{Example}
\newtheorem{remark}[theorem]{Remark}
\begin{document}
\thispagestyle{plain}
\begin{center}
{\LARGE\bfseries Long-time dynamics of a free boundary model\\[2pt]
	with preferred density at the fronts\\[2pt]
	in a spatially periodic environment\par}
\vspace{1.15em}
{\large Wenjie Ni\par}
\vspace{0.4em}
{\small School of Science and Technology, University of New England,\\
Armidale, NSW 2351, Australia\\
\href{mailto:wni2@une.edu.au}{\texttt{wni2@une.edu.au}}\par}
\end{center}

\begin{abstract}
	This paper is concerned with the long-time behavior of solutions of a diffusive logistic equation with two free boundaries in a spatially periodic environment, assuming, as in Du (2024), that the species maintains a preferred population density $\delta>0$ at both free boundaries. Although the free boundaries may advance or retreat, Du showed that in a homogeneous environment spreading always occurs in both directions provided that $\delta$ is less than the carrying capacity of the environment. It is shown here that the situation can be quite different in a spatially periodic environment, where a spreading--vanishing--transition trichotomy holds, and necessary and sufficient conditions are obtained for each of the three alternatives to occur for some initial data. In particular, spreading may occur in only one direction even when the intrinsic growth rate is positive everywhere and there is no advection. Moreover, for fixed initial data, spreading occurs in both directions for all small spatial periods $L$ if the average of the intrinsic growth rate is greater than $\delta$, whereas in general the long-time behavior of the solution may change infinitely many times as $L$ tends to zero or to infinity. 
\end{abstract}
\medskip
{\small\noindent\textit{Mathematics Subject Classification (2020).} 35R35, 35K57, 35B40, 92D25.\par
\par}
\setcounter{tocdepth}{2}
\begingroup
\small
\makeatletter
\let\oldaddvspace\addvspace
\renewcommand{\addvspace}[1]{\oldaddvspace{2pt}}
\makeatother
\tableofcontents
\endgroup
\clearpage

\section{Introduction}\label{sec:intro}

\subsection{Background}\label{subsec:background}

In 2024, Du~\cite{Du} proposed a new free boundary problem to describe the spreading of a species in a homogeneous environment, where $u(t,x)$ denotes the population density at time $t$ and position $x$, and $[g(t),h(t)]$ denotes the population range at time $t$. Under the assumption that the species maintains a ``preferred population density'' $\delta$ at the range boundary by advancing or retreating the fronts, the following model was obtained in~\cite{Du}:
\begin{equation}\label{eq:du}
\left\{\begin{aligned}
 &u_t=du_{xx}+f(u), && t>0,\quad g(t)<x<h(t),\\
 &u(t,g(t))=u(t,h(t))=\delta, && t>0,\\
 &g'(t)=-\frac d\delta u_x(t,g(t)), && t>0,\\
 &h'(t)=-\frac d\delta u_x(t,h(t)), && t>0,\\
 &-g(0)=h(0)=h_0,\quad u(0,x)=u_0(x), && -h_0\le x\le h_0 .
\end{aligned}\right.
\end{equation}
Here $d>0$ is the diffusion coefficient, $h_0>0$, $0<\delta<1$ and $u_0\in C^2([-h_0,h_0])$ is positive with $u_0(\pm h_0)=\delta$. The function $f\in C^1([0,\infty))$ is of monostable type, namely,
\[
 f(0)=f(1)=0,\quad f'(0)>0>f'(1),\quad
 f(u)>0\ \text{for }0<u<1,\quad f(u)<0\ \text{for }u>1.
\]
A typical example is $f(u)=u(1-u)$. The free boundaries in \eqref{eq:du} may retreat; for example, if $u_0'(-h_0)<0<u_0'(h_0)$, then $g'(t)>0$ and $h'(t)<0$ for all sufficiently small $t>0$. Nevertheless, it was proved in~\cite[Theorem~1.2]{Du} that spreading always occurs in both directions, namely,
\[
 \lim_{t\to\infty}g(t)=-\infty,\quad
 \lim_{t\to\infty}h(t)=+\infty,\quad
 \lim_{t\to\infty}u(t,x)=1\ \text{locally uniformly for }x\in\mathbb R.
\]

In this paper we study the effect of a spatially periodic environment on the spreading of the species. More precisely, the logistic term $f(u)=u(1-u)$ in \eqref{eq:du} is replaced by $u(m_L(x)-u)$, where the intrinsic growth rate is $m_L(x)=M(x/L)$ with $L>0$, and $M$ is a smooth function satisfying
\[
 M(y+1)=M(y)\quad (y\in\mathbb R),\qquad \max_{y\in[0,1]}M(y)=1.
\]
The function $M$, whose mean is denoted by $\bar m=\int_0^1 M(y)\,dy$, is allowed to change sign, so that regions unfavorable for the growth of the species may occur periodically in space. Since the mean, minimum and maximum of $m_L$ are $\bar m$, $\min M$ and $1$, respectively, for every $L>0$, varying $L$ changes only the spatial scale of the environment. Our main interest is in how the long-time behavior of the population density $u(t,x)$ and of the free boundaries $g(t)$ and $h(t)$ depends on the spatial period $L$.

Thus, for $d>0$ and $0<\delta<1$, we consider the free boundary problem
\begin{equation}\label{eq-model}
\left\{\begin{aligned}
 &u_t=d u_{xx}+u(m_L(x)-u), && t>0,\quad g(t)<x<h(t),\\
 &u(t,g(t))=u(t,h(t))=\delta, && t>0,\\
 &g'(t)=-\frac d\delta u_x(t,g(t)), && t>0,\\
 &h'(t)=-\frac d\delta u_x(t,h(t)), && t>0,\\
 &g(0)=g_0,\quad h(0)=h_0,\quad u(0,x)=u_0(x), && g_0\le x\le h_0 ,
\end{aligned}\right.
\end{equation}
where, throughout this paper, the initial data $(g_0,h_0,u_0)$ are assumed to satisfy
\begin{equation}\label{eq:initial}
 g_0<h_0,\quad u_0\in C^2([g_0,h_0]),\quad
 u_0>0\ \text{on }[g_0,h_0],\quad u_0(g_0)=u_0(h_0)=\delta .
\end{equation}
The existence and uniqueness of a global solution $(u,g,h)$ of \eqref{eq-model} under condition \eqref{eq:initial} follow from Theorems~3.1 and~3.2 of Du, Li, Ni and Shabgard~\cite{DLNS} (see Lemma~\ref{lem:basic-bounds} below). Integrating the first equation in \eqref{eq-model} over $[g(t),h(t)]$ and using the free boundary conditions, we see that the total population changes only through the reaction term, namely,
\[
 \frac{d}{dt}\int_{g(t)}^{h(t)}u(t,x)\,dx
 =\int_{g(t)}^{h(t)}u(t,x)\big(m_L(x)-u(t,x)\big)\,dx .
\]
In the homogeneous case $m_L\equiv1$, the reaction term at both free boundaries is $\delta(1-\delta)>0$, whereas in \eqref{eq-model}, even if $m_L(x)>0$ for all $x\in\mathbb R$, the reaction terms $\delta[m_L(g(t))-\delta]$ and $\delta[m_L(h(t))-\delta]$ at the two free boundaries may change sign as the free boundaries move. It turns out that the behavior of $g(t)$ and $h(t)$ can be much more complicated than in the homogeneous case.

For the corresponding Cauchy problem $u_t=du_{xx}+u(m_L(x)-u)$, $x\in\mathbb R$, Berestycki, Hamel and Roques~\cite{BHR} showed that the persistence of the species is determined by the sign of the principal eigenvalue of the linearized problem at $u=0$ with periodic boundary conditions. Weinberger~\cite{Weinberger} studied spreading speeds and traveling waves for a general class of order-preserving population models in periodic environments, while for periodic equations of Fisher--KPP type, a variational formula for the minimal speed of pulsating traveling fronts was obtained by Berestycki, Hamel and Nadirashvili~\cite{BHN}.

For the diffusive logistic equation with the Stefan type free boundary conditions $u=0$, $h'(t)=-\mu u_x(t,h(t))$, where $\mu>0$ is a constant, Du and Lin~\cite{DuLin} obtained a spreading--vanishing dichotomy, first for one free boundary and then for two. For the corresponding problem with two free boundaries and more general nonlinearities, Du and Lou~\cite{DuLou} obtained a spreading--vanishing--transition trichotomy in the bistable and combustion cases, where the population range still converges to the whole real line when transition occurs. In a radially symmetric environment which is asymptotically periodic in the radial direction, Du and Liang~\cite{DuLiang} determined the spreading speed by a pulsating semi-wave, and in space--time periodic media, Ding, Du and Liang established a spreading--vanishing dichotomy in~\cite{DDL1} and determined the spreading speed in~\cite{DDL2}.

For problems with the free boundary conditions in \eqref{eq:du}, we refer to~\cite{DLNS} for the Allee effect and for the case $\delta\ge1$, \cite{DMW,MDW} for time-periodic environments, \cite{DHL} for a shifting environment, \cite{CMZ} for the effect of advection and~\cite{SSD} for a numerical study of propagation through a barrier. When $\delta$ exceeds the carrying capacity and the population range is $[g(t),\infty)$, convergence to a receding wave as $t\to\infty$ was proved by Cao, Du and Ni~\cite{cdn}. When the population range is $[0,h(t)]$ and $u(t,0)=\delta_0<\delta=u(t,h(t))$, Cao, Du, Ni and Zhang~\cite{CDNZ} obtained a trichotomy for monostable, bistable and combustion type nonlinearities, with $\delta$ in a suitable range determined by the nonlinearity. Vanishing in~\cite{CDNZ} means that $h(t)$ reaches $0$ in finite time, whereas the solution of \eqref{eq-model} exists for all $t>0$, and hence $[g(t),h(t)]$ can shrink to a point only as $t\to\infty$.

It will be shown that in problem \eqref{eq-model} the population range $[g(t),h(t)]$ may shrink to a point (vanishing) or converge to a finite interval of positive length (transition) as $t\to\infty$, and that spreading may occur in only one direction even if $m_L(x)>0$ for all $x\in\mathbb R$. Moreover, for fixed initial data, spreading occurs in both directions for all small $L$ if $\bar m>\delta$, and the long-time behavior of $(u,g,h)$ is the same for all large $L$ if $M(0)\ne\delta$. In the remaining cases it can change infinitely many times as $L$ varies, with spreading and transition occurring alternately as $L\to\infty$ in one example, and vanishing and transition occurring alternately as $L\downarrow0$ in another.

\subsection{A trichotomy for the long-time behavior}\label{subsec:trichotomy}

To describe the limiting population density when spreading occurs, let $\lambda_L$ be the principal (largest) eigenvalue of the periodic eigenvalue problem
\[
 \left\{\begin{aligned}
 &d\phi''+m_L(x)\phi=\lambda\phi,\quad 0<x<L,\\
 &\phi(0)=\phi(L),\quad \phi'(0)=\phi'(L).
 \end{aligned}\right.
\]
By Lemma~\ref{lem:equilibrium}, the equation
\begin{equation}\label{eq:periodic}
 dP_L''+P_L(m_L-P_L)=0 \quad\text{on }\mathbb R
\end{equation}
has a unique positive $L$-periodic solution $P_L$ when $\lambda_L>0$, and has no positive $L$-periodic solution when $\lambda_L\le0$.

\begin{theorem}[Trichotomy]\label{intro:bounded-limits}
	Let $(u,g,h)$ be the solution of \eqref{eq-model} with initial data satisfying \eqref{eq:initial}. Then the limits
	\[
	g_\infty:=\lim_{t\to\infty}g(t),\qquad h_\infty:=\lim_{t\to\infty}h(t)
	\]
	exist in $[-\infty,+\infty]$, and exactly one of the following three alternatives holds.

	\begin{enumerate}
		\item[(i)] \textbf{Vanishing.} As $t\to\infty$, the interval $[g(t),h(t)]$ shrinks to a point $x_*\in\mathbb R$ satisfying $m_L(x_*)\le\delta$, i.e., $g_\infty=h_\infty=x_*$, and the population density $u$ satisfies
		\[
		\lim_{t\to\infty}\max_{g(t)\le x\le h(t)}|u(t,x)-\delta|=0,\qquad
		\lim_{t\to\infty}\int_{g(t)}^{h(t)}u(t,x)\,dx=0 .
		\]

		\item[(ii)] \textbf{Transition.} The limits satisfy $-\infty<g_\infty<h_\infty<+\infty$, and
		\[
		\lim_{t\to\infty}\|u(t,\cdot)-U\|_{L^\infty(\mathbb R)}=0,\qquad
		\lim_{t\to\infty}\int_{g(t)}^{h(t)}u(t,x)\,dx
		=\int_{g_\infty}^{h_\infty}U(x)\,dx>0,
		\]
		where $U\in C^2([g_\infty,h_\infty])$ is the unique positive solution of
		\begin{equation}\label{intro:stationary-interval}
			\left\{\begin{aligned}
				&dU''+U(m_L(x)-U)=0,\quad g_\infty<x<h_\infty,\\
				&U(g_\infty)=U(h_\infty)=\delta,\quad U'(g_\infty)=U'(h_\infty)=0 .
			\end{aligned}\right.
		\end{equation}
		Here $u(t,\cdot)$ and $U$ are extended by $\delta$ outside $[g(t),h(t)]$ and $[g_\infty,h_\infty]$, respectively.

		\item[(iii)] \textbf{Spreading.} The principal eigenvalue satisfies $\lambda_L>0$, and
		\begin{align*}
			&g_\infty=-\infty\quad\text{or}\quad h_\infty=+\infty,\qquad
			\lim_{t\to\infty}[h(t)-g(t)]=+\infty,\\
			&\lim_{t\to\infty}u(t,x)=U(x)\quad\text{locally uniformly for }x\in(g_\infty,h_\infty),
		\end{align*}
		where $U$ is positive on $(g_\infty,h_\infty)$. If $g_\infty=-\infty$ and $h_\infty=+\infty$, then $U=P_L$ on $\mathbb R$. If $g_\infty\in\mathbb R$, then $U$ satisfies
		\[
		\left\{\begin{aligned}
			&dU''+U(m_L(x)-U)=0,\quad g_\infty<x<+\infty,\\
			&U(g_\infty)=\delta,\quad U'(g_\infty)=0,\quad
			\lim_{x\to+\infty}[U(x)-P_L(x)]=0 ,
		\end{aligned}\right.
		\]
		while if $h_\infty\in\mathbb R$, then $U$ satisfies
		\[
		\left\{\begin{aligned}
			&dU''+U(m_L(x)-U)=0,\quad -\infty<x<h_\infty,\\
			&U(h_\infty)=\delta,\quad U'(h_\infty)=0,\quad
			\lim_{x\to-\infty}[U(x)-P_L(x)]=0 .
		\end{aligned}\right.
		\]
	\end{enumerate}
\end{theorem}

The main difficulty in proving Theorem~\ref{intro:bounded-limits} is to show that $g(t)$ and $h(t)$ have limits as $t\to\infty$, since neither of them need be monotone. The key observation is that, although $u_t$ may change sign, the equation satisfied by $u_t$ and the free boundary conditions imply
\[
u_t(t,x)\ge -Ce^{-\eta t}\quad\text{for }t>0,\quad g(t)<x<h(t),
\]
where $C$ and $\eta$ are positive constants (see Lemmas~\ref{lem:positive-density} and~\ref{lem:initial-residual}). This lower bound for $u_t$ rules out the possibility that $h(t)$ crosses a fixed interval $[r,s]$ of positive length from left to right infinitely many times as $t\to\infty$, and similarly for $g(t)$ from right to left (see Step~1 in the proof of Theorem~\ref{intro:bounded-limits}).

The next theorem determines, for fixed $M$, $d$, $L$ and $\delta$, which of the three alternatives in Theorem~\ref{intro:bounded-limits} can occur as the initial data vary. Spreading to the right (resp. to the left) is said to be possible if $h_\infty=+\infty$ (resp. $g_\infty=-\infty$) for some initial data satisfying \eqref{eq:initial}, and a solution is said to spread only to the right if $h_\infty=+\infty$ and $g_\infty\in\mathbb R$, and only to the left if $g_\infty=-\infty$ and $h_\infty\in\mathbb R$.

\begin{theorem}[Criteria for vanishing, transition and spreading]\label{intro:threshold}
For problem \eqref{eq-model} with initial data satisfying \eqref{eq:initial}, the following conclusions hold.
\begin{enumerate}
\item[(i)] Vanishing occurs for some initial data if and only if $\min M<\delta$.
\item[(ii)] Transition occurs for some initial data if and only if $\min M<\delta$ or the set $\{y\in\mathbb R:M(y)=\delta\}$ contains an interval of positive length.
\item[(iii)] If $M\equiv1$, every solution spreads in both directions. For nonconstant $M$, no solution spreads if $\lambda_L\le0$, while if $\lambda_L>0$, there exist two critical values $\delta_{\rm c}^+(L)$ and $\delta_{\rm c}^-(L)$ satisfying
\[
 \max\{0,\min M\}<\delta_{\rm c}^\pm(L)<\min P_L
\]
such that spreading to the right is possible if and only if $\delta<\delta_{\rm c}^+(L)$, and spreading to the left is possible if and only if $\delta<\delta_{\rm c}^-(L)$. Moreover, if $M$ is nonconstant, then every spreading solution satisfies
\begin{equation}\label{eq:directions}
\begin{aligned}
 &h_\infty=+\infty\ \Longleftrightarrow\ \delta<\delta_{\rm c}^+(L),\\
 &g_\infty=-\infty\ \Longleftrightarrow\ \delta<\delta_{\rm c}^-(L).
\end{aligned}
\end{equation}
\end{enumerate}
\end{theorem}

\begin{remark}
	\begin{enumerate}
		\item[(i)] It follows from Theorems~\ref{intro:bounded-limits} and~\ref{intro:threshold} that every solution spreads in both directions if and only if $M\ge\delta$ and there is no interval of positive length on which $M\equiv\delta$.

		\item[(ii)] Transition may occur even if $g'(t)<0<h'(t)$ for all $t>0$ (see Theorem~\ref{intro:examples}(ii)(a)).

		\item[(iii)] For fixed $M$, $d$, $L$ and $\delta$, whether spreading occurs may depend on the initial data, but whenever spreading occurs, the direction of spreading is independent of the initial data.

		\item[(iv)] Suppose that $M$ is nonconstant and $\lambda_L>0$. To determine $\delta_{\rm c}^\pm(L)$, let $a\in\mathbb R$ and denote by $q_a$ the unique positive solution of
		\begin{equation}\label{intro:q}
			\left\{\begin{aligned}
				&\frac{d}{L^2}q_a''+q_a(M(y)-q_a)=0,\quad -\infty<y<a,\\
				&q_a(a)=\delta,\qquad \lim_{y\to-\infty}|q_a(y)-P_L(Ly)|=0 .
			\end{aligned}\right.
		\end{equation}
		Then $\delta_{\rm c}^+(L)$ is the unique $\delta\in(0,1)$ satisfying
		\begin{equation}\label{intro:critical}
			\min_{0\le a\le1}F(a,L,\delta)=0,\qquad
			F(a,L,\delta):=-\frac{d}{\delta L^2}q_a'(a).
		\end{equation}
		Replacing $M(y)$ by $M(-y)$ in \eqref{intro:q} and \eqref{intro:critical} gives $\delta_{\rm c}^-(L)$ (see Lemmas~\ref{lem:half-line}--\ref{lem:density}). In particular, $\delta_{\rm c}^+(L)=\delta_{\rm c}^-(L)$ if $M$ is symmetric about some point in $\mathbb R$.
	\end{enumerate}
\end{remark}

\subsection{Criteria for one-sided spreading}\label{subsec:criteria}

Theorem~\ref{intro:threshold}(iii) gives the criteria for spreading to the right and to the left for a given spatial period $L$. A natural question is then for which values of $L$ spreading in each direction is possible when $M$, $d$ and $\delta$ are fixed, where the initial data are allowed to depend on $L$.

Throughout Subsection~\ref{subsec:criteria}, $M$ is assumed to be nonconstant. Let $\mathcal L_+$ and $\mathcal L_-$ be the sets of periods $L>0$ for which spreading is possible to the right and to the left, respectively, so that by Theorem~\ref{intro:threshold}(iii),
\[
\mathcal L_\pm=\{L>0:\lambda_L>0,\ \delta<\delta_{\rm c}^\pm(L)\}.
\]
Note that $\delta_{\rm c}^+(L)$ and $\delta_{\rm c}^-(L)$ need not be monotone in $L$. For example, when $\bar m=0$, we have $\delta_{\rm c}^\pm(L)>0$ for all $L>0$, while
$\lim_{L\downarrow0}\delta_{\rm c}^\pm(L)
=\lim_{L\to\infty}\delta_{\rm c}^\pm(L)=0$
(see \eqref{eq:threshold-limits} below).

\begin{theorem}[Structure of $\mathcal L_+$ and $\mathcal L_-$]\label{intro:periods}

	\begin{itemize}
        \item[{\rm (1)}] If $\min M\ge\delta$, then $\mathcal L_+=\mathcal L_-=(0,\infty)$.

	\item[{\rm (2)}] Suppose that $\min M<\delta$ and $\delta$ is a regular value of $M$, i.e., $M'(b)\ne0$ whenever $M(b)=\delta$. Then the following conclusions hold.
	\begin{enumerate}
		\item[{\rm (i)}] Each of the sets $\mathcal L_+$ and $\mathcal L_-$ is either empty or a finite union of bounded open intervals.
		\item[{\rm (ii)}] For all sufficiently small $L>0$, we have $L\in\mathcal L_+\cap\mathcal L_-$ if $\bar m>\delta$, and $L\notin\mathcal L_+\cup\mathcal L_-$ if $\bar m\le\delta$.
		\item[{\rm (iii)}] For each $L>0$ with $\lambda_L>0$, we have
		\begin{equation}\label{intro:regular}
			L\in\mathcal L_+
			\quad\Longleftrightarrow\quad
			\min_{\substack{0\le b<1\\ M(b)=\delta,\ M'(b)>0}}
			F(b,L,\delta)>0 ,
		\end{equation}
		where $F$ is given in \eqref{intro:critical}. The corresponding criterion for $\mathcal L_-$ is obtained by replacing $M(y)$ by $M(-y)$.
	\end{enumerate}
		\end{itemize}
\end{theorem}

In \eqref{intro:regular} only the finitely many points $b\in[0,1)$ at which $M-\delta$ changes sign from negative to positive need to be considered. For example, if $M(y)=\cos(2\pi y)$, the only such point is $b=1-\arccos(\delta)/(2\pi)$. An important observation in the proof of Theorem~\ref{intro:periods}(2)(i) is that, for each $b$ in \eqref{intro:regular}, $F(b,L,\delta)$ is real analytic in $L$ on $\{L>0:\lambda_L>0\}$, although $M$ is only assumed to be smooth. The analyticity in $L$ and the limits of $\delta_{\rm c}^+(L)$ in \eqref{eq:threshold-limits}, together with \eqref{fd-critical-small} when $\bar m=\delta$, imply that $\mathcal L_+$ has only finitely many boundary points.
The case where $\min M<\delta$ and $\delta$ is not a regular value of $M$ is discussed in a separate paper.

The two critical values $\delta_{\rm c}^+(L)$ and $\delta_{\rm c}^-(L)$ may differ for all sufficiently small $L>0$, which makes it possible for spreading to occur in only one direction even when $M$ is positive everywhere. To state the next result, let $\chi$ be the unique solution of
\[
-\chi''=M-\bar m,\qquad \chi(y+1)=\chi(y),\qquad \int_0^1\chi(y)\,dy=0,
\]
and set $A_+=\max_{0\le y\le1}\chi'(y)$ and $A_-=-\min_{0\le y\le1}\chi'(y)$.

\Needspace{11\baselineskip}
\begin{theorem}[Spreading in only one direction]\label{intro:short}
    Fix $M$ and $d>0$. If $\bar m\ge0$, then $\lambda_L>0$ for all $L>0$. The asymptotic behavior of $\delta_{\rm c}^\pm(L)$ depends on the sign of $\bar m$ as follows.
	\begin{enumerate}
		\item[{\rm (i)}] If $\bar m>0$, then, as $L\downarrow0$,
		\begin{equation}\label{fd-critical-small}
			\delta_{\rm c}^{\pm}(L)
			=\bar m-\sqrt{\frac{\bar m}{d}}\,A_\pm L+O(L^2).
		\end{equation}
		Consequently,
		\[
		\delta_{\rm c}^-(L)-\delta_{\rm c}^+(L)
		=\sqrt{\frac{\bar m}{d}}\,(A_+-A_-)L+O(L^2)
		\quad\text{as }L\downarrow0 .
		\]
		\item[{\rm (ii)}] If $\bar m=0$, then
		\begin{equation}\label{fd-zero-sharp}
			\delta_{\rm c}^{\pm}(L)=b(A_\pm)\frac{L^2}{d}+O(L^4)
			\quad\text{as }L\downarrow0 ,
		\end{equation}
where $b(s)$ is a strictly decreasing positive function of $s>0$
uniquely determined by
		\[
		s b(s)=\big(\|\chi'\|_{L^2(0,1)}^2-b(s)\big)
		\sqrt{\frac{2b(s)+\|\chi'\|_{L^2(0,1)}^2}{3}} .
		\]
		\item[{\rm (iii)}] If $\bar m<0$, then there exists a unique $L_{\rm c}>0$ such that $\lambda_{L_{\rm c}}=0$, and $\lambda_L>0$ if and only if $L>L_{\rm c}$. Moreover, there exist constants $C_+,C_->0$ such that
		\[
		\delta_{\rm c}^{\pm}(L)\sim C_\pm(L-L_{\rm c})^{3/2}
		\quad\text{as }L\downarrow L_{\rm c}.
		\]
	\end{enumerate}
\end{theorem}

In each of the three cases in Theorem~\ref{intro:short}, there are examples for which $L$ and $\delta$ can be chosen to satisfy
\[
\delta_{\rm c}^+(L)<\delta<\delta_{\rm c}^-(L),
\]
and then by Theorem~\ref{intro:threshold}(iii) some solutions spread to the left, while no solution spreads to the right. In Examples~\ref{ex:positive} and~\ref{ex:zeromean} we have $A_+>A_-$, with $1/2\le M\le1$ in the first example and $\bar m=0$ in the second, and hence $\delta_{\rm c}^+(L)<\delta_{\rm c}^-(L)$ for all sufficiently small $L>0$, by \eqref{fd-critical-small} in Example~\ref{ex:positive} and by \eqref{fd-zero-sharp} and the strict monotonicity of $b(s)$ in Example~\ref{ex:zeromean}. In Example~\ref{ex:negmean}, $\bar m<0$ and $C_+<C_-$, so $\delta_{\rm c}^+(L)<\delta_{\rm c}^-(L)$ for $L>L_{\rm c}$ sufficiently close to $L_{\rm c}$.

\subsection{Effect of the spatial period \texorpdfstring{$L$}{L}}\label{subsec:effects}

In Subsection~\ref{subsec:criteria} the initial data were allowed to depend on $L$, whereas the question considered here is how the long-time behavior of $(u,g,h)$ changes as $L$ varies with the initial data fixed. Theorem~\ref{intro:examples}(i) below shows that varying $L$ alone can determine whether spreading occurs, while Theorem~\ref{intro:examples}(ii) shows that even with $M$, $d$, $L$ and $\delta$ fixed and $u_0\equiv\delta$, all three alternatives in Theorem~\ref{intro:bounded-limits} can occur as the initial interval varies. The long-time behavior for small and for large $L$ is then considered in Theorem~\ref{intro:small-large}, Corollary~\ref{intro:infinite} and Theorem~\ref{intro:cosine-infinite}.

\Needspace{8\baselineskip}
\begin{theorem}[Effect of the spatial period and the initial interval]\label{intro:examples}
	Fix $d>0$ and suppose that $\bar m=0$.
	\begin{enumerate}
		\item[{\rm (i)}] For any $0<L_1<L_2$ and all sufficiently small
		$\delta>0$ \textup{(}depending on $L_1$ and $L_2$\textup{)}, there exist
		initial data $(g_0,h_0,u_0)$ satisfying \eqref{eq:initial} and
		independent of $L$ such that
		\[
		\text{spreading occurs in both directions for every $L\in[L_1,L_2]$.}
		\]
		For each such $\delta$, there are $L_3,L_4$ with $0<L_3<L_1<L_2<L_4$
		such that, for every solution of~\eqref{eq-model},
		\[
		\text{both free boundaries remain bounded if $0<L<L_3$ or $L>L_4$.}
		\]

        \item[{\rm (ii)}] Let $M(y)=\cos(2\pi y)$ and $u_0\equiv\delta$ on $[g_0,h_0]$. Fix $L>0$ sufficiently small, choose $\delta>0$ sufficiently small depending on $L$ and set $r=L\arccos(\delta)/(2\pi)$.
		\begin{enumerate}
			\item[{\rm (a)}] If $[g_0,h_0]=[-r,r]$, then
			\[
			g'(t)<0<h'(t)\quad\text{for all }t>0,
			\]
			but transition occurs and the limiting population density is
			a nonconstant solution of \eqref{intro:stationary-interval}.

			\item[{\rm (b)}] If $[g_0,h_0]=[L/2-r,L/2+r]$, then vanishing
            occurs with $g(t),h(t)\to L/2$ as $t\to\infty$ and, for some $C_*>0$,
			\[
			h(t)-g(t)\sim C_*e^{-(1+\delta)t}\quad\text{as }t\to\infty.
			\]

			\item[{\rm (c)}] If $h_0-g_0$ is sufficiently large, then spreading
			occurs in both directions, independently of the location of $[g_0,h_0]$.
		\end{enumerate}
	\end{enumerate}
\end{theorem}

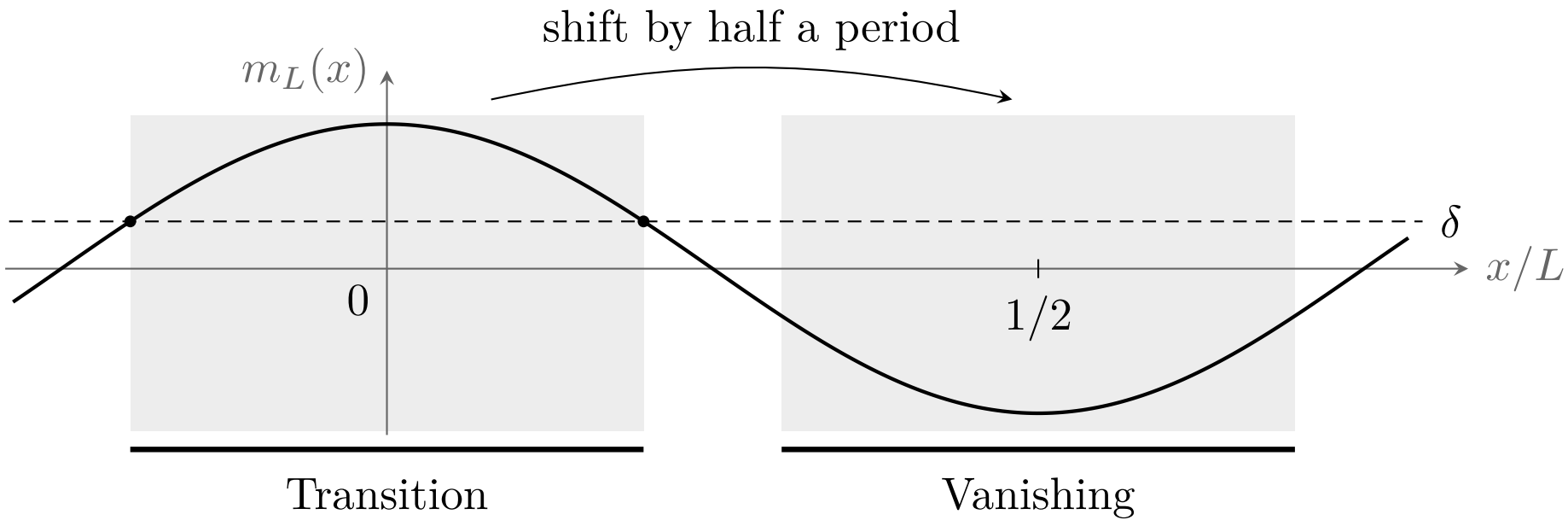
\begin{figure}[htbp]
	\centering
	\begin{tikzpicture}[x=10.1cm,y=1.12cm,>=stealth,font=\small]
		\def\rr{0.197}
		\pgfmathsetmacro{\dd}{cos(360*\rr)}
		\fill[black!7] (-\rr,-1.12) rectangle (\rr,1.06);
		\fill[black!7] ({.5-\rr},-1.12) rectangle ({.5+\rr},1.06);
		\draw[black!60,->] (-.293,0)--(.83,0) node[right] {$x/L$};
		\draw[black!60,->] (0,-1.15)--(0,1.37) node[left] {$m_L(x)$};
		\draw[thick,domain=-.287:.785,samples=140,smooth] plot (\x,{cos(360*\x)});
		\draw[densely dashed] (-.29,\dd)--(.795,\dd) node[right] {$\delta$};
		\foreach \y in {-\rr,\rr}{\fill (\y,\dd) circle (1.3pt);}
		\draw[very thick] (-\rr,-1.25)--(\rr,-1.25) node[midway,below=2pt] {Transition};
		\draw[very thick] ({.5-\rr},-1.25)--({.5+\rr},-1.25) node[midway,below=2pt] {Vanishing};
		\node[below left] at (0,0) {$0$};
		\draw (.5,.065)--(.5,-.065) node[below] {$1/2$};
		\draw[->] (.08,1.17) to[bend left=12] node[above] {shift by half a period} (.48,1.17);
	\end{tikzpicture}
	\caption{The two initial intervals in Theorem~\ref{intro:examples}(ii)(a) and (b).
		Here $m_L(x)>\delta$ on $(-r,r)$ and $m_L(x)<-\delta$ on
		$(L/2-r,L/2+r)$.}\label{fig:shift}
\end{figure}

It will be shown in Corollary~\ref{cor:bothmeans} that the conclusion of Theorem~\ref{intro:examples}(i) also holds for some $M$ with $\bar m>0$ and some $M$ with $\bar m<0$. If $\bar m>0$, spreading can also occur in both directions for all $L>0$ and all initial data satisfying \eqref{eq:initial}, for example when $\min M>\delta$. In Theorem~\ref{intro:examples}(ii), shifting the initial interval by
half a period $L/2$ changes transition into vanishing without changing either
the initial population density or the total initial population
(see Figure~\ref{fig:shift}).

The next theorem shows that, for given initial data, spreading, transition and vanishing occur when $m_L-\delta$ is positive, zero and negative, respectively, near the initial interval, provided in the first case that $m_L\ge\delta$ on $\mathbb R$. The interval $[a,b]$ defined in \eqref{intro:ab} contains $[g_0,h_0]$ and does not depend on $L$, and it will be shown that $[g(t),h(t)]$ stays in $[a,b]$ if $m_L\le\delta$ in a neighborhood of $[a,b]$. If $u_0\le\delta$, then $[a,b]=[g_0,h_0]$.

\Needspace{8\baselineskip}
\begin{theorem}[Spreading, transition and vanishing for given initial data]\label{intro:given-data}
	Fix $d>0$, $0<\delta<1$ and initial data $(g_0,h_0,u_0)$ satisfying
	\eqref{eq:initial}, and define $a$ and $b$ by
	\begin{equation}\label{intro:ab}
		a:=g_0-\frac1\delta\int_{g_0}^{h_0}\max\{u_0(x)-\delta,0\}\,dx,\quad
		b:=h_0+\frac1\delta\int_{g_0}^{h_0}\max\{u_0(x)-\delta,0\}\,dx.
	\end{equation}
	Then the following conclusions hold.
	\begin{enumerate}
		\item[{\rm (i)}] If $m_L\ge\delta$ on $\mathbb R$ and $m_L>\delta$ on $[g_0,h_0]$, then spreading occurs in both directions.

		\item[{\rm (ii)}] If $m_L\equiv\delta$ on an open interval containing
		$[a,b]$, then transition occurs.

		\item[{\rm (iii)}] If $m_L<\delta$ on $[a,b]$, then
		vanishing occurs.
	\end{enumerate}
\end{theorem}

We next consider small and large $L$ for fixed initial data. As $L\downarrow0$, the function $m_L$ oscillates rapidly about its mean $\bar m$, while $m_L\to M(0)$ locally uniformly on $\mathbb R$ as $L\to\infty$. If $m_L$ in \eqref{eq-model} is replaced by a constant $\mu\in(\delta,1]$, then every solution spreads in both directions, which follows from Theorem~\ref{intro:threshold}(iii) with $M\equiv1$ by a change of scale. It turns out that for \eqref{eq-model} the sign of $\bar m-\delta$ determines whether spreading occurs for small $L$, whereas for large $L$ the long-time behavior is determined by the signs of $M(0)-\delta$ and $\min M-\delta$ if $M(0)\ne\delta$.

\Needspace{8\baselineskip}
\begin{theorem}[Small and large spatial periods]\label{intro:small-large}
	Fix $M$, $d>0$, $0<\delta<1$ and initial data satisfying \eqref{eq:initial}. Then the following conclusions hold.
	\begin{enumerate}
		\item[{\rm (i)}] For all sufficiently small $L>0$, spreading occurs in both directions if $\bar m>\delta$, while no solution of \eqref{eq-model} spreads if $\bar m\le\delta$.

		\item[{\rm (ii)}] For all sufficiently large $L$,
		\[
		\begin{aligned}
			&\text{vanishing occurs} &&\text{if }M(0)<\delta,\\
			&\text{transition occurs} &&\text{if }M(0)>\delta>\min M,\\
			&\text{spreading occurs in both directions} &&\text{if }M(0)>\delta\text{ and }\min M\ge\delta .
		\end{aligned}
		\]
	\end{enumerate}
\end{theorem}

When $M(0)>\delta>\min M$, the environment near the initial interval is favorable for large $L$, but the free boundaries then cannot pass through the regions where $m_L<\delta$, whose lengths are of order $L$, and hence transition occurs instead of spreading. Theorem~\ref{intro:small-large} does not determine the long-time behavior for large $L$ if $M(0)=\delta$, nor whether vanishing or transition occurs for small $L$ if $\bar m\le\delta$. The next two results show that in both cases the long-time behavior may change infinitely many times. The first of them follows from Theorem~\ref{intro:given-data} for suitably chosen functions $M$.

\Needspace{8\baselineskip}
\begin{corollary}[Infinitely many changes in the long-time behavior as $L\to\infty$]\label{intro:infinite}
	Fix $d>0$, $0<\delta<1$ and initial data satisfying \eqref{eq:initial}, and suppose that $0\notin[a,b]$, where $a$ and $b$ are given by \eqref{intro:ab}.
	\begin{enumerate}
		\item[{\rm (i)}] There is a smooth function $M$ with $M(0)=\min M=\delta$ such that spreading in both directions and transition occur alternately on a sequence of pairwise disjoint open intervals of $L$ tending to infinity.

		\item[{\rm (ii)}] There is another smooth function $M$ with $0<\min M<\delta=M(0)$ such that vanishing and transition occur alternately on a sequence of pairwise disjoint open intervals of $L$ tending to infinity.
	\end{enumerate}
\end{corollary}

\begin{figure}[htbp]
	\centering
	\begin{tikzpicture}[x=1.24cm,y=0.93cm,>=stealth,font=\small]
		\draw[->,thin] (-.48,0)--(9.42,0) node[right] {$L$};
		\foreach \x/\s in {0.584963/{\frac32},1/2,2.584963/6,4/16,5.584963/48,7/128,8.584963/384}{
			\draw[black!40,densely dotted] (\x,0)--(\x,1.20);
			\draw (\x,.05)--(\x,-.05) node[below=1pt] {$\s$};
		}
		\node[anchor=east] at (-.54,1.2) {Spreading};
		\node[anchor=east] at (-.54,.46) {Transition};
		\draw[very thick,<-] (-.45,1.2)--(.584963,1.2);
		\foreach \x in {1,4,7}{
			\draw[very thick] (\x,1.2)--({\x+1.584963},1.2);
			\draw[fill=white] (\x,1.2) circle[radius=1.75pt];
			\draw[fill=white] ({\x+1.584963},1.2) circle[radius=1.75pt];
		}
		\draw[fill=white] (.584963,1.2) circle[radius=1.75pt];
		\foreach \x/\y in {.584963/1,2.584963/4,5.584963/7}{
			\draw[very thick] (\x,.46)--(\y,.46);
			\fill (\x,.46) circle[radius=1.75pt];
			\fill (\y,.46) circle[radius=1.75pt];
		}
		\draw[very thick] (8.584963,.46)--(9.03,.46);
		\fill (8.584963,.46) circle[radius=1.75pt];
		\node at (9.28,.46) {$\cdots$};
	\end{tikzpicture}
	\caption{Spreading and transition for the function $M$ in Example~\ref{ex:infinite},
		with $L$ on a logarithmic scale. The solution is stationary throughout
		each transition interval, including both ends.}\label{fig:infinite}
\end{figure}
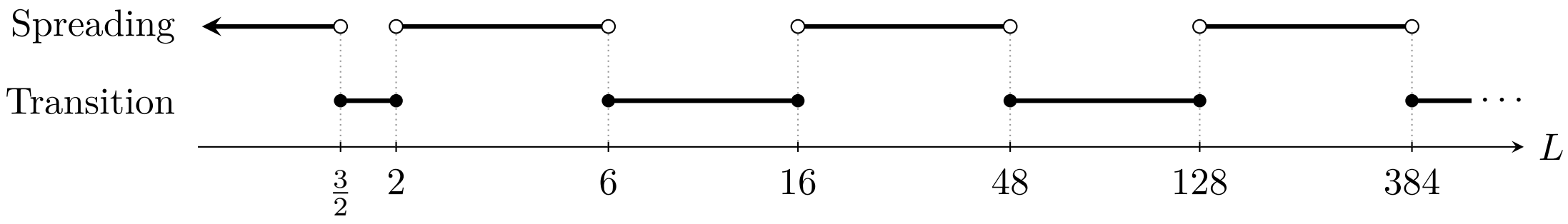

For example, let $u_0\equiv\delta$ on $[g_0,h_0]=[1,3/2]$. Then there is a smooth function $M$ with $M(0)=\min M=\delta$ such that spreading occurs in both directions for
\begin{equation}\label{infinite:set}
	L\in(0,3/2)\,\cup\,\bigcup_{j=0}^{\infty}(2\cdot8^j,\,6\cdot8^j),
\end{equation}
while the solution is stationary for every other $L>0$ (see Figure~\ref{fig:infinite} and Example~\ref{ex:infinite}).

\Needspace{15\baselineskip}
The following theorem shows that vanishing
and transition can also occur alternately on infinitely many open
intervals of $L$ as $L\downarrow0$, even if $M$ is positive everywhere.

\begin{theorem}[Vanishing and transition for small $L$]
	\label{intro:cosine-infinite}
    Fix $d>0$ and let
	\[
	M(y)=a+(1-a)\cos(2\pi y),\quad 0\le a<1,\quad
	a+\frac{1-a}{\pi}<\delta<1.
    \]
	Fix any initial data $(g_0,h_0,u_0)$ satisfying
	\eqref{eq:initial} and suppose that $u_0$ is symmetric about
	the midpoint $c:=(g_0+h_0)/2\ne0$. Then for all sufficiently
	small $L>0$,
	\begin{align*}
		&\text{transition occurs if } m_L(c)=1,\\
		&\text{vanishing occurs if } m_L(c)=2a-1,
	\end{align*}
	and each conclusion holds throughout a neighborhood of the corresponding value of $L$. Since $m_L(c)=a+(1-a)\cos(2\pi c/L)$ and $c\ne0$, transition and vanishing occur alternately on a sequence of pairwise disjoint open intervals of $L$ accumulating at $0$.
\end{theorem}
Here $\bar m=a<\delta$, and hence no solution spreads for small $L$ by Theorem~\ref{intro:small-large}(i). Note that $\min M=2a-1>0$ if $a>1/2$.

\subsection{Organization of the paper}\label{sec:outlook}

The long-time behavior for generic initial data, a more detailed description of the behavior for small $L$ when $\bar m\le\delta$, and the spreading speed will be studied in a separate paper.

The rest of the paper is organized as follows. In Section~\ref{sec:basic}, Theorem~\ref{intro:bounded-limits} is proved by means of a lower bound for $u_t$, and the motion of the free boundaries is estimated when $m_L-\delta$ does not change sign on the population range. In Section~\ref{sec:threshold}, the two critical values $\delta_{\rm c}^\pm(L)$ are obtained from the solutions of \eqref{intro:q}, Theorem~\ref{intro:threshold} is proved, and further criteria for spreading and vanishing are given in terms of the initial data. Section~\ref{sec:period} is devoted to the dependence of $\delta_{\rm c}^\pm(L)$ and of the long-time behavior of $(u,g,h)$ on $L$, and contains the proofs of the results in Subsections~\ref{subsec:criteria} and~\ref{subsec:effects}.
\section{Long-time behavior}\label{sec:basic}
To prove Theorem~\ref{intro:bounded-limits}, we first estimate $h(t)-g(t)$ on finite time intervals and then obtain a lower bound for $u_t/u$, from which the behavior of $g(t)$ and $h(t)$ for large $t$ is determined. Subsection~\ref{sub:displacement} concerns the case where $m_L-\delta$ does not change sign on the population range, and its results will be used in Sections~\ref{sec:threshold} and~\ref{sec:period}.

In integrals and boundary values, $g(t)$ and $h(t)$ are often written as $g$ and $h$, and for each fixed $t$ the supremum norm of a function of $x$, such as $u_x(t,\cdot)$, is taken over $[g(t),h(t)]$. Throughout the paper, $\ell(t)=h(t)-g(t)$, and $s_+=\max\{s,0\}$, $s_-=(-s)_+$ for $s\in\mathbb R$.

\subsection{Bounds for the solution and the free boundaries}\label{sub:bounds}
\begin{lemma}\label{lem:basic-bounds}
	Problem \eqref{eq-model} with initial data satisfying \eqref{eq:initial} has a unique global solution, which is smooth up to the two free boundaries for $t>0$. For each $T>0$, $u$ and $u_x$ are H\"older continuous on $\{(t,x):0\le t\le T,\ g(t)\le x\le h(t)\}$, and $g^\prime,h^\prime$ are H\"older continuous on $[0,T]$. Moreover, for fixed initial data and $T>0$, $h-g$ is bounded above and away from zero on $[0,T]$, and $|g|,|h|,\|u_x\|_\infty,|g'|,|h'|$ are bounded on $[0,T]$, with all the bounds independent of $L>0$.
\end{lemma}
\begin{proof}
	\textit{Step 1.}\enspace Existence and regularity.
	In the coordinate $y=x-(g_0+h_0)/2$, the initial interval is centered at zero, and the reaction term $z[m_L(y+(g_0+h_0)/2)-z]$ is smooth in $(y,z)$, locally Lipschitz in $z$ uniformly in $y$, zero at $z=0$ and negative for $z>1$. By \eqref{eq:initial}, the initial function in the variable $y$ is positive, belongs to $C^2$ and takes the value $\delta$ at $y=\pm(h_0-g_0)/2$. The translated problem thus satisfies (3.2) and (3.3) of~\cite{DLNS} for each fixed $L>0$, and Theorems~3.1 and~3.2 of~\cite{DLNS} give a unique global solution of \eqref{eq-model}, together with the H\"older continuity of $u,u_x,g',h'$ stated in the lemma.

	The change of variables $x=g(t)+\ell(t)y$ transforms $g(t)<x<h(t)$ into $0<y<1$, and on each strip $0<t_0\le t\le T$ the diffusion coefficient $d/\ell^2$ is bounded above and away from zero. Successive applications of the parabolic boundary estimates~\cite{LSU,Lieberman} and the equations for $g',h'$ give smoothness for $t>0$. No second-order compatibility condition is imposed at $t=0$.

	\par\smallskip\noindent\textit{Step 2.}\enspace Bounds for $\ell(t)$. Consider the total population $N(t)=\int_{g(t)}^{h(t)}u(t,x)\,dx$. By the free boundary conditions in \eqref{eq-model},
	\begin{equation}\label{fd-mass}
		\begin{aligned}
			N'(t)&=\delta(h'-g')+d\big[u_x(t,h)-u_x(t,g)\big]
			+\int_g^h u(m_L-u)\,dx\\
			&=\int_g^h u(m_L-u)\,dx .
		\end{aligned}
	\end{equation}
	Let $B=\max\{1,\|u_0\|_\infty\}$ and $C=\|M\|_\infty+B$.
	Since $\min u_0\le\delta\le B$, comparison with $(\min u_0)e^{-Ct}$ and $B$ gives
	$(\min u_0)e^{-Ct}\le u\le B$. Thus \eqref{fd-mass} gives $|N'|\le CN$, and
	\[
	\frac{N(0)}B e^{-Ct}\le\frac{N(t)}B\le\ell(t)
	\le\frac{e^{Ct}N(t)}{\min u_0}\le\frac{N(0)}{\min u_0}e^{2Ct}.
	\]

	\par\smallskip\noindent\textit{Step 3.}\enspace We show that $u_x$ is bounded on finite time intervals by a constant independent of $L$. Since $m_L'(x)=M'(x/L)/L$ need not stay bounded as $L\downarrow0$, the estimate should not involve $m_L'$. Let $z=(\log u)_x$. For $t>0$ and $g(t)<x<h(t)$,
	\[
	(\log u)_t=d z_x+d z^2+m_L-u,\quad
	z_t=d z_{xx}+2d z z_x+m_L'-uz .
	\]
	If $s=g$ or $s=h$, then $s'=-dz(t,s(t))$, and hence differentiating $u(t,s(t))=\delta$ in $t$ gives
	\[
	0=(\log u)_t+s'z=d z_x+m_L-\delta \quad\text{at }x=s(t).
	\]
	Both the term $m_L'$ in the equation for $z$ and the nonzero boundary values of $z_x$ can be removed by subtracting the function $A_L(x)=d^{-1}\int_0^x(\delta-m_L(\xi))\,d\xi$. Indeed, $Z=z-A_L$ satisfies
	\[
	\begin{aligned}
		&Z_t=dZ_{xx}+2d z Z_x+[2(\delta-m_L)-u](Z+A_L),\\
		&Z_x(t,g(t))=Z_x(t,h(t))=0 .
	\end{aligned}
	\]
	Let $R(t)=\max\{|g(t)|,|h(t)|\}$. Since $|A_L(x)|\le(\delta+\|M\|_\infty)|x|/d$, there is a constant $C_1\ge d$ independent of $L$ such that, for $t\ge0$ and $g(t)\le x\le h(t)$,
	\[
	|2(\delta-m_L)-u|\le C_1,\quad |2(\delta-m_L)-u|\,|A_L|\le C_1R(t),\quad d|A_L|\le C_1R(t).
	\]
	Let $\Phi$ be the solution of $\Phi'=C_1(\Phi+R)$ with $\Phi(0)=\|Z(0,\cdot)\|_\infty$. The functions $\Phi\pm Z$ are nonnegative at $t=0$, have zero $x$-derivative at $x=g(t)$ and $x=h(t)$, and satisfy
	\[
	\big(\partial_t-d\partial_{xx}-2dz\partial_x-[2(\delta-m_L)-u]\big)(\Phi\pm Z)\ge0 ,
	\]
	so the maximum principle gives $|Z(t,x)|\le\Phi(t)$. By the free boundary conditions, $|g'|$ and $|h'|$ are at most $d\|z(t,\cdot)\|_\infty\le C_1(\Phi+R)$, and therefore
	\[
	\Phi(t)+R(t)\le\Phi(0)+R(0)+2C_1\int_0^t\big(\Phi(s)+R(s)\big)\,ds .
	\]
	By Gronwall's inequality,
    \[
    \|Z(t,\cdot)\|_\infty+R(t)\le e^{2C_1t}\big(\|Z(0,\cdot)\|_\infty+R(0)\big).
    \]
    Since $Z(0,x)=u_0'(x)/u_0(x)-A_L(x)$ is bounded uniformly in $L$ and $u_x=u(Z+A_L)$, it follows that for fixed initial data and any $T>0$
	\begin{equation}\label{eq:finite-time-bound}
		\sup_{L>0}\,\max_{0\le t\le T}
		\big(R(t)+\|u_x(t,\cdot)\|_\infty+|g'(t)|+|h'(t)|\big)<\infty .
		\qedhere
	\end{equation}
\end{proof}

\begin{lemma}\label{lem:equilibrium}
	A positive $L$-periodic solution $P_L$ of \eqref{eq:periodic} exists if and only if $\lambda_L>0$, in which case $P_L$ is unique and satisfies $\max\{0,\min M\}\le P_L\le1$. If $M$ is nonconstant, $\lambda_L$ is continuous and strictly increasing in $L$, with $\lambda_L>\bar m$ and $\lim_{L\to\infty}\lambda_L=1$.
\end{lemma}
\begin{proof}
	The existence, nonexistence and uniqueness of $P_L$ are contained in Theorems~2.1 and~2.4 of~\cite{BHR}, where the principal eigenvalue is $-\lambda_L$. Evaluating \eqref{eq:periodic} at a minimum and a maximum of $P_L$ gives
	$\max\{0,\min M\}\le\min P_L\le\max P_L\le1$.

	With $y=x/L$, the principal eigenvalue has the variational characterization
	\begin{equation}\label{fd-ray}
		\lambda_L=\max_{0\ne v\in H^1_{\rm per}(0,1)}
		\frac{\int_0^1 Mv^2-(d/L^2)\int_0^1|v'|^2}{\int_0^1 v^2}.
	\end{equation}
	Suppose that $M$ is nonconstant. A constant cannot maximize \eqref{fd-ray}, since a maximizer solves $(d/L^2)v''+Mv=\lambda_L v$, and testing \eqref{fd-ray} with $v\equiv1$ therefore gives $\lambda_L>\bar m$. For $0<L_1<L_2$, take a positive maximizer $v$ for $L_1$ with $\int_0^1 v^2=1$. Testing at $L_2$ with the same $v$ gives
	\[
	\lambda_{L_2}-\lambda_{L_1}\ge d(L_1^{-2}-L_2^{-2})\int_0^1|v'|^2>0 .
	\]
	Thus $\lambda_L$ is strictly increasing in $L$. By \eqref{fd-ray}, $\lambda_L$ is the supremum of a family of affine functions of $d/L^2$, and hence it is convex and continuous in $d/L^2\in(0,\infty)$. For any $\varepsilon>0$, testing with a fixed nonzero function supported where $M>1-\varepsilon$ gives $\liminf_{L\to\infty}\lambda_L\ge1-\varepsilon$, and hence $\lim_{L\to\infty}\lambda_L=1$ since $\lambda_L\le1$.
\end{proof}

If $Q$ and $V$ are positive solutions of $dV''+V(m_L-V)=0$ on the same interval, then multiplying the equation for $V$ by $Q$, subtracting the equation for $Q$ multiplied by $V$, and writing $r=V/Q$, we obtain
\begin{equation}\label{eq:ratio}
	d(Q^2r')'=Q^3r(r-1).
\end{equation}
The same identity holds in the variable $y=x/L$, with $d$ replaced by $d/L^2$ and $m_L$ by $M$. It will be combined with the following maximum principle on a half-line.

\begin{lemma}\label{lem:half-line-decay}
	\begin{enumerate}
		\item[(i)] Let $p\in C^1([0,\infty))$ be bounded above and away from zero, and let $w\in C^2([0,\infty))$ be bounded. If there is a constant $c_0>0$ such that $(p^2w')'\ge c_0w$ wherever $w>0$, then
		\[
		w(y)\le \max\{w(0),0\}\,e^{-\kappa y}\quad\text{for }y\ge0,
		\]
		where $\kappa>0$ depends only on $c_0$, $\inf p$ and $\sup p$.
		\item[(ii)] Suppose that $\lambda_L>0$ and let $U$ be a bounded solution of $dU''+U(m_L-U)=0$ on an unbounded interval $I$ with $\inf_IU>0$. Then $U(x)-P_L(x)\to0$ as $|x|\to\infty$ with $x\in I$. If $I=\mathbb R$, then $U=P_L$.
	\end{enumerate}
\end{lemma}
\begin{proof}
	\textit{(i)}\enspace In the variable $Y=\int_0^yp(s)^{-2}\,ds$ the assumption gives $w_{YY}=p^2(p^2w')'\ge\mu^2w$ wherever $w>0$, with $\mu=\sqrt{c_0}\inf p$. For $\varepsilon>0$, the function
	\[
	w-\max\{w(0),0\}\,e^{-\mu Y}-\varepsilon e^{\mu Y}
	\]
	is negative at $Y=0$ and tends to $-\infty$ as $Y\to\infty$. It has no positive maximum, since at such a point $w>0$ and the second derivative in $Y$ would be positive. Letting $\varepsilon\downarrow0$ and using $Y\ge y/(\sup p)^2$ gives the conclusion with $\kappa=\mu/(\sup p)^2$.

	\textit{(ii)}\enspace By \eqref{eq:ratio} with $Q=P_L$ and $V=U$, the bounded function $w=U/P_L-1$ satisfies $d(P_L^2w')'=P_L^2Uw$, and so does $-w$. Since $P_L^2U$ is bounded away from zero, (i) applied to $\pm w$ on half-lines contained in $I$, with $x$ replaced by $-x$ if necessary, shows that $w(x)\to0$ exponentially as $|x|\to\infty$ with $x\in I$. If $I=\mathbb R$, then (i) on $[-n,\infty)$ gives $|w(x)|\le\sup|w|\,e^{-\kappa(x+n)}$ for $x\ge-n$, with $\kappa$ independent of $n$, and letting $n\to\infty$ gives $w\equiv0$.
\end{proof}

Fix $L>0$. Since a point $x$ may enter and leave $(g(t),h(t))$ repeatedly, $u(t,\cdot)$ is extended by $\delta$ outside $[g(t),h(t)]$ as in Theorem~\ref{intro:bounded-limits}(ii). The decrease of $u(t,x)$ in $t$ at each fixed $x$ will be bounded by means of a positive lower bound for $u$ independent of $t$ and an estimate for $u_t/u$.

\begin{lemma}\label{lem:positive-density}
	Let $B=\max\{1,\|u_0\|_\infty\}$. For each solution $(u,g,h)$ of \eqref{eq-model} there exists $\eta>0$ such that $\eta\le u(t,x)\le B$ for all $t\ge0$ and $g(t)\le x\le h(t)$. If $\lambda_L>0$, one may take $\eta=\min\{\delta,\min u_0\}\min P_L$. If $\lambda_L\le0$, then all the intervals $[g(t),h(t)]$ lie in a fixed bounded interval.
\end{lemma}

\begin{proof}
	Since $B\ge 1$ and $m_L\le 1$, the constant $B$ is an upper solution. If $\lambda_L>0$, let $k=\min\{\delta,\min u_0\}<1$. Then $kP_L\le k\le\min\{\delta,\min u_0\}$ and
	\begin{equation}\label{eq:kP}
	d(kP_L)''+kP_L(m_L-kP_L)=k(1-k)P_L^2>0,
	\end{equation}
	so comparison on $[g(t),h(t)]$ gives $u\ge kP_L\ge k\min P_L>0$.

	Suppose $\lambda_L\le0$. To bound $h$ from above, let $\phi$ be the positive $L$-periodic eigenfunction satisfying $d\phi''+m_L\phi=\lambda_L\phi$ and $\min\phi=1$, and choose $k>0$ with $dk^2+2dk\|\phi'/\phi\|_\infty<\delta$. At a minimum point $b$ of $\phi$, the function
	\[
	V(x)=\delta\phi(x)\cosh(k(b-x)),\quad x\le b,
	\]
	satisfies $V(b)=\delta$ and $V'(b)=0$. Moreover, $V\ge\delta$ and
	\[
	\frac{dV''+V(m_L-V)}{V}
	=\lambda_L+dk^2-2dk\frac{\phi'}{\phi}\tanh(k(b-x))-V<0.
	\]
	By periodicity, $b>h_0$ can be taken so large that $V>u_0$ on $[g_0,h_0]$. As long as $h(t)<b$, the inequality $V\ge\delta=u$ holds at $x=g(t)$ and $x=h(t)$, and comparison gives $V>u$ in $(g(t),h(t))$. If $h$ first reached $b$ at time $T$, the boundary point lemma applied to $V-u$ would give
	\[
	u_x(T,b)>V'(b)=0,\quad h'(T)=-\frac d\delta u_x(T,b)<0,
	\]
	contrary to $h'(T)\ge0$. Applying the same argument to $u(t,-x)$ with coefficient $m_L(-x)$ bounds $-g(t)$ from above.

	Choose $\kappa>0$ with $d\kappa^2\ge\|M\|_\infty+\delta$ and then $\eta>0$ so small that $w(x)=\eta\cosh(\kappa x)\le\min\{\delta,\min u_0\}$ on the bounded union of all $[g(t),h(t)]$. Since $dw''+w(m_L-w)=w(d\kappa^2+m_L-w)\ge0$, comparison gives $u\ge w\ge \eta$.
\end{proof}

\begin{lemma}\label{lem:initial-residual}
	Let $\eta$ and $B$ be as in Lemma~\ref{lem:positive-density} and put
	\[
	R_0=d u_0''+u_0(m_L-u_0),\quad
	C_0=\max_{[g_0,h_0]}(-R_0/u_0)_+ .
	\]
	For $t>0$ and $g(t)\le x\le h(t)$, with $u_t$ extended by continuity to $x=g(t)$ and $x=h(t)$,
	\begin{equation}\label{eq:temporal-bound}
		\frac{u_t(t,x)}{u(t,x)}\ge -C_0e^{-\eta t}.
	\end{equation}
	Consequently, with $C=BC_0$, the extended function $u$ satisfies
	\begin{equation}\label{fi-early}
		u(t,x)\ge u(s,x)-(C/\eta)(e^{-\eta s}-e^{-\eta t})\quad\text{for }t\ge s\ge0,\quad x\in\mathbb R .
	\end{equation}%
	If $R_0\ge0$, then the extended function $u(t,x)$ is nondecreasing in $t$ for every $x\in\mathbb R$, and if in addition $R_0\not\equiv0$, then $u_t(t,x)>0$ for $t>0$ and $g(t)<x<h(t)$.
\end{lemma}

\begin{proof}
	\textit{Step 1.}\enspace We show that $u_t$ has initial value $R_0$ in the sense of $L^2$. Since no compatibility condition is assumed at $(0,g_0)$ or $(0,h_0)$, $u_t$ need not be continuous there.
	For $0\le y\le1$ put $X(t,y)=g(t)+\ell(t)y$, $\tau=\int_0^t d/\ell(s)^2\,ds$ and $\widetilde u(\tau,y)=u(t,X(t,y))-\delta$. Then
	\[
	\begin{aligned}
		&\widetilde u_\tau=\widetilde u_{yy}+f(\tau,y),\quad
		\widetilde u(\tau,0)=\widetilde u(\tau,1)=0,\\
		&f(\tau,y)=\frac{\ell(t)^2}{d}\big[X_t(t,y)u_x+u(m_L-u)\big]_{x=X(t,y)} .
	\end{aligned}
	\]
	By the H\"older continuity of $u,u_x,g^\prime,h^\prime$ in Lemma~\ref{lem:basic-bounds}, $f$ is H\"older continuous in $\tau$ near $\tau=0$ with values in $L^2(0,1)$, while $\widetilde u(0,\cdot)$ belongs to $H^2(0,1)\cap H^1_0(0,1)$, the domain of the Dirichlet Laplacian on $(0,1)$. By the regularity theory for inhomogeneous equations with analytic semigroups~\cite[Section~4.3]{Pazy}, $\widetilde u_\tau(\tau,\cdot)\to\widetilde u_{yy}(0,\cdot)+f(0,\cdot)$ in $L^2(0,1)$ as $\tau\downarrow0$. Since $u_t(t,X)=d\widetilde u_\tau/\ell(t)^2-X_tu_x(t,X)$, the two terms containing $X_t$ cancel in the limit, and
	\begin{equation}\label{eq:initial-ut-trace}
		u_t(t,X(t,\cdot))\longrightarrow R_0(X(0,\cdot))\quad
		\text{in } L^2(0,1)\quad\text{as }t\downarrow0 .
	\end{equation}\par%

	\par\smallskip\noindent\textit{Step 2.}\enspace We prove \eqref{eq:temporal-bound}. Differentiating the first equation in \eqref{eq-model} with respect to $t$ gives $(u_t)_t=d(u_t)_{xx}+(m_L-2u)u_t$, and for $s=g$ or $s=h$, differentiating $u(t,s(t))=\delta$ gives
	\begin{equation}\label{fi-ut}
	u_t(t,s(t))=-s'(t)u_x(t,s(t))=\delta s'(t)^2/d\ge0 .
	\end{equation}
	Therefore $w=u_t+C_0e^{-\eta t}u$ is nonnegative at both boundaries, and
	\[
	w_t-dw_{xx}-(m_L-2u)w=C_0e^{-\eta t}u(u-\eta)\ge0 .
	\]
	Multiplying this inequality by $w_-$ and integrating by parts, where the boundary terms vanish since $w_-(t,g(t))=w_-(t,h(t))=0$, and using $m_L\le1$ yield
	\[
	\frac12\frac{d}{dt}\int_g^h w_-^2\,dx+d\int_g^h |(w_-)_x|^2\,dx
	\le \int_g^h w_-^2\,dx .
	\]
	By \eqref{eq:initial-ut-trace} and $R_0+C_0u_0\ge0$, $\int_g^h w_-^2\,dx\to0$ as $t\downarrow0$. Gronwall's inequality on $[\epsilon,t]$, with $\epsilon\downarrow0$, gives $w\ge0$, which is \eqref{eq:temporal-bound}.

	\par\smallskip\noindent\textit{Step 3.}\enspace It remains to prove \eqref{fi-early} and the monotonicity of $u$. Fix $x\in\mathbb R$. The function $t\mapsto u(t,x)$ is continuous on $[0,\infty)$. On each component of the open set $\{t>0:g(t)<x<h(t)\}$, \eqref{eq:temporal-bound} and $u\le B$ give $u_t(t,x)\ge-Ce^{-\eta t}$, while $u(t,x)=\delta$ for all other $t>0$. If $s$ and $t$ belong to the closure of the same component, or if $x$ lies outside $(g,h)$ at both times $s$ and $t$, then \eqref{fi-early} follows by integration or is trivial, respectively. In general, $[s,t]$ is the union of at most three intervals of these two kinds, and adding the corresponding inequalities gives \eqref{fi-early}. If $R_0\ge0$, then $C_0=0$ and \eqref{fi-early} shows that $u(t,x)$ is nondecreasing in $t$. If also $R_0\not\equiv0$, then \eqref{eq:initial-ut-trace} gives $u_t(t,\cdot)\not\equiv0$ for every sufficiently small $t>0$, and the strong maximum principle for $u_t\ge0$ gives $u_t(t,x)>0$ for $t>0$ and $g(t)<x<h(t)$.
\end{proof}

\subsection{Proof of the trichotomy}\label{sub:proof-trichotomy}
\begin{proof}[Proof of Theorem~\ref{intro:bounded-limits}]
By Lemma~\ref{lem:basic-bounds}, $(u,g,h)$ exists for all $t>0$. As before, $u(t,\cdot)$ is extended by $\delta$ outside $[g(t),h(t)]$. Let $\eta$ and $B$ be as in Lemma~\ref{lem:positive-density} and let $C=BC_0$ be as in Lemma~\ref{lem:initial-residual}.

	\par\smallskip\noindent\textit{Step 1.}\enspace We show that $g(t)$ and $h(t)$ have limits as $t\to\infty$.
	By \eqref{fi-early}, $u(t,x)-(C/\eta)e^{-\eta t}$ is nondecreasing in $t$ and bounded for each $x\in\mathbb R$. In particular,
	\begin{equation}\label{fi-cap}
        U(x):=\lim_{t\to\infty}u(t,x)\ \text{exists},\qquad
        u(t,x)\le U(x)+(C/\eta)e^{-\eta t}.
	\end{equation}\par%

	Suppose that $h(t)$ has no limit as $t\to\infty$, and choose $p<r<s$ such that $\liminf_{t\to\infty}h(t)<p$ and $s<\limsup_{t\to\infty}h(t)$. There are arbitrarily large times $t$ with $h(t)<p$, at which $u(t,x)=\delta$ for all $x\ge p$, and hence $U=\delta$ on $[p,\infty)$. We show that $h$ can no longer cross $[r,s]$ from left to right once $t$ is large.

	By $m_L\le1$ and \eqref{eq:temporal-bound}, $du_{xx}=u_t-u(m_L-u)\ge-C-B$. Taylor's formula at $h(t)$ gives, for $0<z\le\ell(t)$,
	\begin{equation}\label{fi-unbounded-cap}
		\delta zh'(t)=-dz u_x(t,h(t))
		\le d[u(t,h(t)-z)-\delta]+\tfrac12(C+B)z^2 .
	\end{equation}
	For $h(t)\in[r,s]$ and $e^{-\eta t/2}<r-p$, take $z=\min\{e^{-\eta t/2},\ell(t)\}$. If $z=\ell(t)$, then $u(t,h(t)-z)=u(t,g(t))=\delta$. Otherwise $h(t)-z>p$, and \eqref{fi-cap} gives $u(t,h(t)-z)-\delta\le(C/\eta)e^{-\eta t}=(C/\eta)z^2$. In either case,
	\begin{equation}\label{eq:h-upper}
	h'(t)\le\frac1\delta\left(\frac{dC}\eta+\frac{C+B}2\right)e^{-\eta t/2}=:C_1e^{-\eta t/2}.
	\end{equation}%
	By the choice of $r$ and $s$, there are arbitrarily large $t_1$ and corresponding $t_2>t_1$ such that $h(t_1)=r$, $h(t_2)=s$ and $r\le h(t)\le s$ for $t_1\le t\le t_2$. But then
	\[
	s-r=\int_{t_1}^{t_2}h'(t)\,dt\le(2C_1/\eta)e^{-\eta t_1/2},
	\]
	which is impossible for large $t_1$. Thus $h_\infty=\lim_{t\to\infty}h(t)$ exists in $[-\infty,+\infty]$, and the same argument applied to $u(t,-x)$ shows that $g_\infty=\lim_{t\to\infty}g(t)$ exists.

	If $g_\infty=h_\infty=+\infty$, then every fixed point eventually lies to the left of $g(t)$, so $U=\delta$ on $\mathbb R$. In this case the proof of \eqref{eq:h-upper} is valid for every $t>0$, with no restriction on $h(t)$, and integrating \eqref{eq:h-upper} bounds $h$ from above, a contradiction. By reflection, $g_\infty=h_\infty=-\infty$ is also impossible.

    \par\smallskip\noindent\textit{Step 2.}\enspace We show that $u(t,\cdot)\to U$ locally uniformly on $\mathbb R$ as $t\to\infty$, and derive the equation satisfied by $U$.
	For $\varphi\in C_c^\infty(\mathbb R)$, the boundary terms in the derivative of $\int_g^h u\varphi\,dx$ cancel since
\[
 \delta[h'\varphi(h)-g'\varphi(g)]+d[u_x(t,h)\varphi(h)-u_x(t,g)\varphi(g)]=0 .
\]
Integrating $-d u_x\varphi^\prime$ by parts and using $u-\delta=0$ at $x=g(t)$ and $x=h(t)$ give
	\begin{equation}\label{fi-weak}
		\frac{d}{dt}\int_g^h u\varphi\,dx
		=d\int_g^h (u-\delta)\varphi''\,dx+\int_g^h u(m_L-u)\varphi\,dx .
	\end{equation}
Since $u-\delta=0$ outside $[g(t),h(t)]$ and $\int_{\mathbb R}\varphi''\,dx=0$, the first integral on the right equals $\int_{\mathbb R}u\varphi''\,dx$.

To prove the continuity of $U$, let $\overline u(t,x)=\int_t^{t+1}u(s,x)\,ds$. Integrating \eqref{fi-weak} from $t$ to $t+1$ and using $0<u\le B$ gives
\[
 d\left|\int_{\mathbb R}\overline u(t,x)\varphi''(x)\,dx\right|\le\big[2B+B(\|M\|_\infty+B)\big]\int_{\mathbb R}|\varphi|\,dx ,
\]
so $\overline u_{xx}(t,\cdot)$ is bounded on $\mathbb R$ uniformly in $t$. Since $0<\overline u\le B$, $\overline u_x(t,\cdot)$ is also bounded uniformly in $t$. By \eqref{fi-cap} and dominated convergence, $\overline u(t,x)\to U(x)$ for every $x$ as $t\to\infty$, and hence $U$ is Lipschitz continuous. By \eqref{fi-early}, $u(t,\cdot)-(C/\eta)e^{-\eta t}$ is continuous on $\mathbb R$ and nondecreasing in $t$, and its limit $U$ is continuous, so Dini's theorem gives, as $t\to\infty$,
	\[
        u(t,\cdot)\longrightarrow U\quad\text{locally uniformly on $\mathbb R$}.
	\]

    Let $I=(g_\infty,h_\infty)$, with $I=\varnothing$ if $g_\infty=h_\infty$. For $x<g_\infty$ or $x>h_\infty$, $u(t,x)=\delta$ for large $t$, so $U=\delta$ on $\mathbb R\setminus I$ by continuity. By dominated convergence, as $t\to\infty$ the integral $\int_g^hu\varphi\,dx$ tends to $\int_IU\varphi\,dx$, and the right-hand side of \eqref{fi-weak} also has a limit, which must be zero. Thus
    \[
        d\int_{\mathbb R}U\varphi''\,dx+\int_I U(m_L-U)\varphi\,dx=0\quad\text{for every }\varphi\in C_c^\infty(\mathbb R).
    \]%
    Hence $U\in C^{1,1}_{\rm loc}(\mathbb R)$, and if $I\ne\varnothing$, then $\eta\le U\le B$ and $dU''+U(m_L-U)=0$ in $I$. At each finite endpoint $s$ of $I$, $U(s)=\delta$ and $U'(s)=0$ since $U=\delta$ outside $I$ and $U'$ is continuous.

	\par\smallskip\noindent\textit{Step 3.}\enspace Suppose $g_\infty,h_\infty\in\mathbb R$.
    All the intervals $[g(t),h(t)]$ then lie in a common compact interval, outside which $u(t,\cdot)=U=\delta$. Hence $u(t,\cdot)\to U$ uniformly on $\mathbb R$ as $t\to\infty$, and
	\[
	N(t)=\int_{\mathbb R}[u(t,x)-\delta]\,dx+\delta\ell(t)
        \longrightarrow\int_{g_\infty}^{h_\infty}U(x)\,dx\quad\text{as }t\to\infty .
	\]
    If $g_\infty<h_\infty$, then $U$ is uniquely determined on $[g_\infty,h_\infty]$ by the initial values $U(g_\infty)=\delta$ and $U'(g_\infty)=0$ for the differential equation in \eqref{intro:stationary-interval}, and alternative (ii) holds. If $g_\infty=h_\infty=x_*$, then $U\equiv\delta$ and $N(t)\to0$ as $t\to\infty$, while \eqref{fd-mass} gives
	\[
	\left|\frac{N'(t)}{N(t)}-(m_L(x_*)-\delta)\right|
	\le\max_{g(t)\le x\le h(t)}
	\big(|m_L(x)-m_L(x_*)|+|u(t,x)-\delta|\big)\longrightarrow0\quad\text{as }t\to\infty .
	\]
	If $m_L(x_*)>\delta$, then $N^\prime(t)>0$ for all large $t$, contradicting $\lim_{t\to\infty}N(t)=0$ and $N(t)>0$. Thus $m_L(x_*)\le\delta$, and alternative (i) holds.

	\par\smallskip\noindent\textit{Step 4.}\enspace Suppose that $g_\infty$ or $h_\infty$ is infinite.
	By Step~1, neither $g_\infty=h_\infty=+\infty$ nor $g_\infty=h_\infty=-\infty$ is possible. Thus $I$ is unbounded, $\ell(t)\to\infty$ as $t\to\infty$, and Lemma~\ref{lem:positive-density} gives $\lambda_L>0$. Since $\eta\le U\le B$ on $I$, Lemma~\ref{lem:half-line-decay}(ii) shows that $U(x)-P_L(x)\to0$ as $x\to+\infty$ if $h_\infty=+\infty$ and as $x\to-\infty$ if $g_\infty=-\infty$, and that $U=P_L$ if $I=\mathbb R$. Together with the conclusions of Step~2, this proves alternative (iii).
\end{proof}

By Theorem~\ref{intro:bounded-limits}, every time-periodic solution of \eqref{eq-model} is stationary. Indeed, $g(t)$ and $h(t)$ are periodic and have limits as $t\to\infty$, so $g\equiv g_0$ and $h\equiv h_0$, and the same argument applies to $u(t,x)$ for each $x\in[g_0,h_0]$ by \eqref{fi-cap}.

\subsection{Vanishing and estimates for the motion of the free boundaries}\label{sub:displacement}
Theorem~\ref{intro:bounded-limits} gives $m_L(x_*)\le\delta$ at a point of vanishing. When $m_L(x_*)<\delta$, vanishing can be detected at a finite time, and the rate at which $[g(t),h(t)]$ shrinks can be determined.

\begin{proposition}\label{crit:vanishing}
	The interval $[g(t),h(t)]$ shrinks as $t\to\infty$ to a point $x_*$ with $m_L(x_*)<\delta$ if and only if
	there is a finite time $T\ge0$ such that
	\begin{equation}\label{eq:finite-time-vanishing}
	\max_{[g(T),h(T)]}m_L<\delta,\quad
	\max_{[g(T),h(T)]}u(T,\cdot)\le\delta .
	\end{equation}%
	For any such $T$, $g$ is nondecreasing and $h$ is nonincreasing for $t\ge T$.
	Moreover, for some $C_*>0$,
	\begin{equation}\label{eq:strict-vanishing-rate}
		h(t)-g(t)\sim C_*\exp\big((m_L(x_*)-\delta)t\big)
		\quad\text{as }t\to\infty .
	\end{equation}
\end{proposition}

\begin{proof}
    \textit{Step 1.}\enspace We prove the equivalence and the monotonicity of $g$ and $h$. Suppose first that \eqref{eq:finite-time-vanishing} holds at some $T\ge0$, and choose an open interval
	containing $[g(T),h(T)]$ on which $m_L<\delta$. As long as
	$[g(t),h(t)]$ stays in this open interval, comparison with the constant
	$\delta$ gives $u\le\delta$, hence $u_x(t,g(t))\le0\le u_x(t,h(t))$,
	and so $g'\ge0$ and $h'\le0$ by \eqref{eq-model}. Thus $[g(t),h(t)]\subset[g(T),h(T)]$ for all $t\ge T$.
	If $g_\infty<h_\infty$, the solution $U$ of \eqref{intro:stationary-interval} would
	have a maximum of at least $\delta$. At a maximum point, $U''\le0$,
	also when this point is $g_\infty$ or $h_\infty$ since $U'(g_\infty)=U'(h_\infty)=0$, whereas $dU''=U(U-m_L)>0$ there, a contradiction. Thus $g_\infty=h_\infty=x_*\in[g(T),h(T)]$.

	Conversely, if $g_\infty=h_\infty=x_*$ and $m_L(x_*)<\delta$, then there are $T_0$ and $\beta<\delta$ such that $m_L\le\beta$ on $[g(t),h(t)]$ for all $t\ge T_0$. Let $b(t)$ be the solution of $b'=b(\beta-b)$ with
	$b(T_0)>\max\{\delta,\|u(T_0,\cdot)\|_\infty\}$. As long as $b\ge\delta$,
	\[
	b'-b(m_L-b)=b(\beta-m_L)\ge0,\quad
	b'\le-\delta(\delta-\beta).
	\]
	Thus $b$ first reaches $\delta$ at a finite time $T$, and comparison
	gives $u(T,\cdot)\le b(T)=\delta$.

	\par\smallskip\noindent\textit{Step 2.}\enspace We prove \eqref{eq:strict-vanishing-rate}. Let $\gamma=\delta-m_L(x_*)>0$.
	By Theorem~\ref{intro:bounded-limits} and \eqref{fd-mass}, the total
	population $N(t)=\int_{g(t)}^{h(t)}u(t,x)\,dx$ and the width $\ell=h-g$ satisfy, as $t\to\infty$,
	\[
	\frac{N(t)}{\ell(t)}\longrightarrow\delta,\quad
	\frac{N'(t)}{N(t)}
	=\frac{\int_{g(t)}^{h(t)}u(m_L-u)\,dx}{\int_{g(t)}^{h(t)}u\,dx}
	\longrightarrow-\gamma .
	\]
	In particular $N'/N\le-\gamma/2$ for large $t$, so
	$\ell(t)=O(e^{-\gamma t/2})$ as $t\to\infty$.

	It remains to prove that $N'/N+\gamma$ is integrable at infinity.
	Let $t\ge T+1$ and $C=\delta(\delta+\|M\|_\infty)$. Then $0\le\delta-u\le\delta$ and $(\delta-u)_r-d(\delta-u)_{xx}=u(u-m_L)\le C$ for $t-1\le r\le t$ and $g(r)<x<h(r)$.
	Since $[g(r),h(r)]\subset[g(t-1),h(t-1)]$, the function
	\[
	\psi(r,x)=\delta(t-r)+\frac{C+\delta}{2d}(x-g(t-1))(h(t-1)-x)
	\]%
	is nonnegative at $x=g(r)$ and $x=h(r)$ and satisfies $\psi(t-1,\cdot)\ge\delta$ and $\psi_r-d\psi_{xx}=C$. Comparison of $\psi$ with $\delta-u$ on $t-1\le r\le t$
	gives $0\le\delta-u(t,x)\le (C+\delta)\ell(t-1)^2/(8d)$. Since $x_*\in[g(t),h(t)]$, it follows that
	\[
	\left|\frac{N'(t)}{N(t)}+\gamma\right|
	\le\max_{g(t)\le x\le h(t)}
	\big(|m_L(x)-m_L(x_*)|+\delta-u(t,x)\big)
	\le\|m_L'\|_\infty\ell(t)+\frac{C+\delta}{8d}\ell(t-1)^2 .
	\]
    Since $\ell(t)=O(e^{-\gamma t/2})$ as $t\to\infty$, both terms in the last bound are integrable at infinity. Thus $(\log N(t)+\gamma t)'$ is absolutely integrable, so $e^{\gamma t}N(t)$ has a finite positive limit as $t\to\infty$. Since $N(t)/\ell(t)\to\delta$, $e^{\gamma t}\ell(t)$ converges to $C_*:=\delta^{-1}\lim_{t\to\infty}e^{\gamma t}N(t)>0$, which proves \eqref{eq:strict-vanishing-rate}.
\end{proof}

The next lemma estimates the changes in $g(t)$ and $h(t)$ when $m_L-\delta$ has one sign on $[g(t),h(t)]$.
\begin{lemma}\label{lem:displacements}
	Fix $0\le s<t$. If $m_L\ge\delta$ on $[g(r),h(r)]$ for every $r\in[s,t]$, then
	\begin{equation}\label{eq:inward}
		\int_{g(t)}^{h(t)}(\delta-u(t,x))_+\,dx+
		\delta\int_s^t\big[(g'(r))_++(h'(r))_-\big]\,dr\le \int_{g(s)}^{h(s)}(\delta-u(s,x))_+\,dx.
	\end{equation}%
	If instead $m_L\le\delta$ on $[g(r),h(r)]$ for every $r\in[s,t]$, then
	\begin{equation}\label{eq:outward-local}
		\int_{g(t)}^{h(t)}(u(t,x)-\delta)_+\,dx+
		\delta\int_s^t\big[(g'(r))_-+(h'(r))_+\big]\,dr
		\le\int_{g(s)}^{h(s)}(u(s,x)-\delta)_+\,dx .
	\end{equation}
\end{lemma}

\begin{proof}
	By the continuity of $u,g,h,g',h'$ at $t=0$ in Lemma~\ref{lem:basic-bounds}, it suffices to consider $s>0$. Take $z=\delta-u$ in the first case and $z=u-\delta$ in the second. Since $z_r-dz_{xx}$ equals $-u(m_L-u)$ in the first case and $u(m_L-u)$ in the second, the assumption on $m_L$ gives $z_r-dz_{xx}\le0$ wherever $z>0$. Since $z(r,g(r))=z(r,h(r))=0$ and $z_r$ is bounded for $s\le r\le t$,
	\begin{equation}\label{eq:z-plus}
	\begin{aligned}
	\int_{g(t)}^{h(t)} z_+(t,x)\,dx-\int_{g(s)}^{h(s)}z_+(s,x)\,dx
	&=\int_s^t\int_{\{z(r,\cdot)>0\}} z_r(r,x)\,dx\,dr\\
	&\le d\int_s^t\int_{\{z(r,\cdot)>0\}} z_{xx}(r,x)\,dx\,dr .
	\end{aligned}
	\end{equation}
	Indeed, the equality is obtained by first replacing $z_+$ by $\Phi_\epsilon(z)$, where
	$\Phi_\epsilon$ is smooth and convex, $\Phi_\epsilon=0$ on $(-\infty,0]$ and $\Phi_\epsilon'=1$ on $[\epsilon,\infty)$, and then letting $\epsilon\downarrow0$.

	For fixed $r$, each component $(\alpha,\beta)$ of $\{z(r,\cdot)>0\}$
	satisfies
	\[
	\int_\alpha^\beta z_{xx}\,dx=z_x(r,\beta)-z_x(r,\alpha)\le0 .
	\]
	If $z_x(r,g(r))>0$, one component starts at $g(r)$, and if
	$z_x(r,h(r))<0$, one component ends at $h(r)$. Summing over the at most countably many
	components, where the sum converges absolutely since $z_{xx}(r,\cdot)$ is bounded, and keeping only the terms at $g(r)$ and $h(r)$ yield
	\[
	d\int_{\{z(r,\cdot)>0\}}z_{xx}\,dx
	\le -d\big[(z_x(r,g(r)))_++(z_x(r,h(r)))_-\big].
	\]
	By \eqref{eq-model}, $dz_x(r,g(r))=\delta g'(r)$ and $dz_x(r,h(r))=\delta h'(r)$ in the first case, while $dz_x(r,g(r))=-\delta g'(r)$ and $dz_x(r,h(r))=-\delta h'(r)$ in the second. Substituting the last estimate into \eqref{eq:z-plus} therefore gives \eqref{eq:inward} and \eqref{eq:outward-local}, respectively.
\end{proof}

\begin{theorem}\label{thm:neutral}
	Suppose $m_L(x)\ge\delta$ for all $x\in\mathbb R$ and the initial data satisfy \eqref{eq:initial}. Then either spreading occurs
	in both directions, or transition occurs with $U\equiv\delta$
	on $[g_\infty,h_\infty]$, where $m_L\equiv\delta$. In the
	case of transition
	\begin{equation}\label{eq:neutral-length}
		h_\infty-g_\infty\ge\int_{g_0}^{h_0}\min\{1,u_0(x)/\delta\}\,dx>0 .
	\end{equation}
	In particular, if $\{x:m_L(x)=\delta\}$ contains no interval of positive length,
	then all solutions spread in both directions.
\end{theorem}

\begin{proof}
	By \eqref{eq:inward} with $s=0$,
	\[
	\begin{aligned}
		h(t)-g(t)&\ge h_0-g_0-\int_0^t\big[(g')_++(h')_-\big]\,dr\\
		&\ge h_0-g_0-\frac1\delta\int_{g_0}^{h_0}(\delta-u_0)_+\,dx
		=\int_{g_0}^{h_0}\min\{1,u_0(x)/\delta\}\,dx>0 .
	\end{aligned}
	\]
	This lower bound for $h(t)-g(t)$ rules out vanishing and gives \eqref{eq:neutral-length} in the
	case of transition.

	Let $b(t)$ be the solution of $b'=b(\delta-b)$ with $b(0)=\min u_0$. Since $b\le\delta\le m_L$,
	comparison gives $u(t,x)\ge b(t)$, where $b(t)\to\delta$ as $t\to\infty$. If $g_\infty$ or $h_\infty$ is finite, then the limiting function $U$ in
	Theorem~\ref{intro:bounded-limits} therefore satisfies
	\[
    U\ge\delta,\qquad -d(U-\delta)''+U(U-\delta)=U(m_L-\delta)\ge0 .
	\]
    Since $U(s)=\delta$ and $U'(s)=0$ at any finite $s\in\{g_\infty,h_\infty\}$, the strong maximum principle and the boundary point lemma applied to $U-\delta$ imply $U\equiv\delta$ and hence $m_L\equiv\delta$ on $(g_\infty,h_\infty)$. Since $m_L$ is periodic and $\max M=1>\delta$, $m_L\equiv\delta$ is impossible on a half-line. Thus, if either $g_\infty$ or $h_\infty$ is finite, then both are finite and transition occurs. Otherwise $g_\infty=-\infty$ and $h_\infty=+\infty$.
\end{proof}

\section{Spreading}\label{sec:threshold}
This section contains the proof of Theorem~\ref{intro:threshold}. In Subsection~\ref{sub:critical} the two critical values $\delta_{\rm c}^\pm(L)$ are obtained from positive stationary solutions on half-lines, and in Subsection~\ref{sub:directions} they are shown to determine the possible directions of spreading. Subsection~\ref{sub:initial} gives conditions on the initial data which are sufficient for spreading or for vanishing.

\subsection{The two critical values}\label{sub:critical}
In Subsection~\ref{sub:critical}, $M$ is assumed to be nonconstant and $\lambda_L>0$. In the variable $y=x/L$, write $D=d/L^2$ and $P(y)=P_L(Ly)$. Whether spreading to the right is possible will be determined by the derivative $q_a'(a)$ of the solution of \eqref{intro:q}, written in the form
\begin{equation}\label{ct-half}
	\left\{\begin{aligned}
		&Dq_a''+q_a(M-q_a)=0,\quad q_a>0,\quad y<a,\\
		&q_a(a)=\delta,\quad \lim_{y\to-\infty}[q_a(y)-P(y)]=0 .
	\end{aligned}\right.
\end{equation}
As in \eqref{intro:critical}, write
\begin{equation}\label{ct-defF}
	F(a,L,\delta)=-Dq_a'(a)/\delta ,
\end{equation}
where $q_a'(a)$ is the derivative with respect to $y$ at $y=a$. By Theorem~\ref{intro:bounded-limits}(iii), if $g_\infty=-\infty$ and $h_\infty\in\mathbb R$, then the limiting population density $U$ satisfies $U(Ly)=q_a(y)$ with $a=h_\infty/L$ and $q_a'(a)=0$, that is, $F(a,L,\delta)=0$. It will be shown that $\min_{0\le a\le1}F(a,L,\delta)$, which is denoted by $\min_aF$, is strictly decreasing in $\delta$ and vanishes at a unique value $\delta_{\rm c}^+(L)$, that $h(t)$ is bounded above for every solution if $\min_aF\le0$, and that spreading to the right is possible if $\min_a F>0$.

\begin{lemma}\label{lem:half-line}
	For each $a\in\mathbb R$, \eqref{ct-half} has a unique solution $q_a$. Moreover, $\delta P\le q_a\le1$ and $q_{a+1}(y+1)=q_a(y)$ for $y\le a$. In particular, $F$ has period one in $a$.
\end{lemma}
\begin{proof}
	To construct $q_a$, consider first the equation in \eqref{ct-half} on $[a-n,a]$ with boundary values $P(a-n)$ at $y=a-n$ and $\delta$ at $y=a$. Since $0<P\le1$ and
	\[
	D(\delta P)''+\delta P(M-\delta P)=\delta(1-\delta)P^2>0,
	\]
	monotone iteration between $\delta P$ and $1$ gives a solution with values in $[\delta\min P,1]$. The differential equation in \eqref{ct-half} bounds the second derivative, and hence also the first derivative, independently of $n$, so a subsequence converges in $C^2$ on each compact subinterval of $(-\infty,a]$ as $n\to\infty$. The limit $q_a$ satisfies the differential equation in \eqref{ct-half}, $q_a(a)=\delta$ and $\delta P\le q_a\le1$, and Lemma~\ref{lem:half-line-decay}(ii) applied to $U(x)=q_a(x/L)$ gives $q_a(y)-P(y)\to0$ as $y\to-\infty$. If $\widetilde q_a$ is another solution of \eqref{ct-half}, then $\widetilde q_a$ is also bounded above and away from zero, and by \eqref{eq:ratio} both $w=\widetilde q_a/q_a-1$ and $-w$ satisfy $D(q_a^2w')'=q_a^2\widetilde q_aw$ with $w(a)=0$. Hence $w\equiv0$ by Lemma~\ref{lem:half-line-decay}(i), which proves uniqueness. Since $M$ and $P$ have period one, uniqueness yields $q_{a+1}(y+1)=q_a(y)$, so $F$ has period one in $a$.
\end{proof}

\begin{lemma}\label{lem:slope}
	For $j\ge0$, let $C_b^j$ denote the space of $C^j$ functions on the indicated half-line which are bounded together with their derivatives up to order $j$. The functions $q_a(a+\cdot)\in C_b^{2}((-\infty,0])$ and $F$ are smooth in $(a,L,\delta)$ and, for fixed $a$, real analytic in $(L,\delta)$. The problem $DE_a''+(M-2q_a)E_a=0$ on $(-\infty,a)$, $E_a(a)=1$, has a unique bounded solution $E_a$, and
	\[
	E_a>0,\qquad F_a+E_a'(a)F=M(a)-\delta,\qquad \partial_\delta F<0 .
	\]\par%
\end{lemma}
\begin{proof}
	\textit{Step 1.}\enspace We first solve the linearized equation on the half-line.
	If $DV''+(M-2q_a)V=f$, then $w=V/q_a$ satisfies
	\begin{equation}\label{eq:linearized}
	D(q_a^2w')'-q_a^3w=q_af .
	\end{equation}
	In particular, when $f=0$, Lemma~\ref{lem:half-line-decay}(i) applies to both $w$ and $-w$ on $(-\infty,a]$, and shows that a bounded solution $V$ with $V(a)=0$ vanishes identically.

	For $f\in C_b^0((-\infty,a])$, consider $DV''+(M-2q_a)V=f$ on $[a-n,a]$ with $V(a-n)=V(a)=0$. At a maximum point of $|w|$, \eqref{eq:linearized} gives
	\[
	\|V/q_a\|_\infty\le\|f\|_\infty/(\inf q_a)^2 ,
	\]
	which implies uniqueness and hence existence of $V$ by linear ODE theory. The differential equation then bounds $V''$, and hence $V'$, by $C\|f\|_\infty$ with $C$ independent of $n$. As $n\to\infty$, a subsequence converges in $C^2$ on compact subintervals of $(-\infty,a]$ to a solution $V$ of $DV''+(M-2q_a)V=f$ on $(-\infty,a)$ with $V(a)=0$ and $\|V\|_{C_b^2}\le C\|f\|_\infty$, which is the unique bounded solution. The existence and uniqueness of $E_a$ follow by taking $f=2q_a-M$ and $E_a=1+V$. By Lemma~\ref{lem:half-line-decay}(i) applied to $\pm E_a/q_a$, there is $\kappa>0$ such that
	\[
	0\le E_a(y)/q_a(y)\le \delta^{-1}e^{-\kappa(a-y)},\quad y\le a ,
	\]
	and $E_a>0$ by uniqueness for the initial value problem. Since $E_a''=(2q_a-M)E_a/D$, $E_a'(y)$ also decays exponentially as $y\to-\infty$.

	\par\smallskip\noindent\textit{Step 2.}\enspace We prove the regularity of $q_a$ and $F$ by the implicit function theorem.
	In the fixed coordinate $z=y-a\le0$, let $Q(z)=q_a(z+a)$. The map
	\[
	(Q,a,D,\delta)\longmapsto
	\big(DQ''+Q(M(\,\cdot+a)-Q),\,Q(0)-\delta\big)
	\]
	takes values in $C_b^{0}\times\mathbb R$ for $Q\in C_b^{2}$. In the coordinate $y$, its derivative in $Q$ sends $V$ to $(DV''+(M-2q_a)V,\,V(a))$, which by Step~1 is an isomorphism, since the solution for the data $(f,b)$ is the sum of the solution with $V(a)=0$ and $bE_a$. Translates of the smooth periodic function $M$ depend smoothly on $a$ in $C_b^{0}$, and for fixed $a$ the map is polynomial in $(Q,D,\delta)$. Hence, for $(a,D,\delta)$ close to the given values, the implicit function theorem gives a zero $Q$ of this map which has the asserted regularity in $(a,D,\delta)$ and is bounded above and away from zero. Since $D=d/L^2$ and $\lambda_L$ remains positive for nearby periods, $Q(y-a)$ is the solution of \eqref{ct-half} by Lemmas~\ref{lem:half-line-decay}(ii) and~\ref{lem:half-line}. The regularity of $F$ follows since $F(a,L,\delta)=-DQ'(0)/\delta$.

	\par\smallskip\noindent\textit{Step 3.}\enspace Computation of $F_a$ and $\partial_\delta F$.
	For fixed $y<a$, the derivatives $\partial_aq_a(y)$ and $\partial_\delta q_a(y)$ satisfy the linearized equation, since $M(y)$ does not depend on $a$ and $\delta$. Differentiating $q_a(a)=\delta$ with respect to $a$ and $\delta$ gives $(\partial_a q_a)(a)+q_a'(a)=0$ and $(\partial_\delta q_a)(a)=1$. By uniqueness of bounded solutions of the linearized problem,
	\begin{equation}\label{ct-shape}
		\partial_a q_a(y)=-q_a'(a)E_a(y),\quad
		\partial_\delta q_a(y)=E_a(y).
	\end{equation}
	Since the evaluation point also depends on $a$, \eqref{ct-shape} and \eqref{ct-half} give
	\[
	\frac{d}{da}q_a'(a)
	=-q_a'(a)E_a'(a)+q_a''(a)
	=-q_a'(a)E_a'(a)+\frac{\delta}{D}\big(\delta-M(a)\big).
	\]
	Multiplication by $-D/\delta$ yields
	\begin{equation}\label{ct-slope}
		F_a(a,L,\delta)+E_a'(a)F(a,L,\delta)=M(a)-\delta .
	\end{equation}
	For the derivative of $F$ in $\delta$, note that $F=-Dq_a'(a)/q_a(a)$ and hence $\partial_\delta F=-D(E_a/q_a)'(a)$ by \eqref{ct-shape}. Integrating \eqref{eq:linearized} with $f=0$ and $w=E_a/q_a$ over $(-\infty,a)$, where $q_a^2w'=q_aE_a'-q_a'E_a$ tends to zero as $y\to-\infty$, yields
	\begin{equation}\label{ct-density}
		\partial_\delta F(a,L,\delta)=-D(E_a/q_a)'(a)
		=-\delta^{-2}\int_{-\infty}^a q_a(y)^2E_a(y)\,dy<0 .
		\qedhere
	\end{equation}
\end{proof}

\begin{lemma}\label{lem:density}
	There is a unique $\delta_{\rm c}^+(L)$ such that $\min_a F(a,L,\delta_{\rm c}^+(L))=0$. The critical value $\delta_{\rm c}^+(L)$ is continuous in $L$ for $\lambda_L>0$ and satisfies
	\[
	\max\{0,\min M\}<\delta_{\rm c}^+(L)<\min P .
	\]
	Moreover, $\min_aF(a,L,\delta)$ is positive for $\delta<\delta_{\rm c}^+(L)$ and negative for $\delta>\delta_{\rm c}^+(L)$. If $0<\delta\le\delta_{\rm c}^+(L)$, then $q_a(y)\ge\delta$ for all $y\le a$.
\end{lemma}
\begin{proof}
	By continuity and periodicity in $a$, $\min_a F(a,L,\delta)$ depends continuously on $(L,\delta)$, and by \eqref{ct-density} it is strictly decreasing in $\delta$. Hence it suffices to show that $\min_aF(a,L,\delta)$ is positive for some small $\delta$ and negative for $\delta=\min P$, and to improve the lower bound for $\delta_{\rm c}^+(L)$ when $\min M>0$.

	\par\smallskip\noindent\textit{Step 1.}\enspace We show that, for fixed $L$ and all sufficiently small $\delta>0$, $q_a'(a)<0$ for every $a$. Let $r=q_a/P$. By \eqref{eq:ratio},
	\begin{equation}\label{eq:ratio-flux}
		D(P^2r')'=P^3r(r-1),\quad \lim_{y\to-\infty}r(y)=1,\quad r(a)=\delta/P(a).
	\end{equation}
	Suppose that $r(a)<1$. Then $r\le1$ by Lemma~\ref{lem:half-line-decay}(i) applied to $r-1$, and $r<1$ by uniqueness for the initial value problem. Hence $P^2r'$ is strictly decreasing in $y$. Since $r$ and $r''$ are bounded and $r(y)\to1$, $r'(y)\to0$ as $y\to-\infty$, and therefore $r'<0$ on $(-\infty,a]$.

	Multiplying the differential equation in \eqref{eq:ratio-flux} by $2P^2r'$ and integrating yields
	\begin{equation}\label{eq:ratio-energy}
		D[P(a)^2r'(a)]^2=2\int_{-\infty}^{a} P^5 r(r-1)r'\,dy ,
	\end{equation}
	where $r(r-1)r'>0$ and
	\begin{equation}\label{eq:ratio-integral}
	2\int_{-\infty}^{a}r(r-1)r'\,dy
	=2\int_{r(a)}^1s(1-s)\,ds=\frac{(1-r(a))^2(1+2r(a))}{3}.
	\end{equation}
	If $\delta\le\frac12\min P$, then $r(a)\le1/2$, and the right-hand side of \eqref{eq:ratio-integral} is at least $1/6$. Since $P\le1$, \eqref{eq:ratio-energy} gives $P(a)r'(a)\le-(\min P)^{5/2}/\sqrt{6D}$, and hence
	\[
	q_a'(a)=P'(a)r(a)+P(a)r'(a)
	\le\frac{\delta\|P'\|_\infty}{\min P}-\frac{(\min P)^{5/2}}{\sqrt{6D}}<0
	\]
	for all $a$ if $\delta$ is sufficiently small.

    \par\smallskip\noindent\textit{Step 2.}\enspace We show that if $F(b,L,\delta)\ge0$ for all $b\in\mathbb R$, then $\delta<\min P$. For fixed $y\le a$, integrate $\partial_b q_b(y)$ in \eqref{ct-shape} from $b=y$ to $b=a$. Since $q_b(y)=\delta$ at $b=y$, this gives
	\begin{equation}\label{ct-positive}
        q_a(y)=\delta+\frac\delta D\int_y^a F(b,L,\delta)E_b(y)\,db\ge\delta .
	\end{equation}
    By \eqref{ct-shape} and Lemma~\ref{lem:slope}, $E_b(y)>0$ is continuous for $y\le b$, and $E_{b+1}(y+1)=E_b(y)$ by uniqueness. Equation~\eqref{ct-slope} and the nonconstancy of $M$ exclude $F\equiv0$. For $a-y\ge1$, restricting the integral of the nonnegative function in \eqref{ct-positive} to $[y,y+1]$ therefore gives
	\[
        q_a(y)-\delta\ge \frac\delta D\min_{\substack{0\le y'\le1\\y'\le b\le y'+1}} E_b(y')\int_0^1 F(b,L,\delta)\,db>0 .
	\]
	This positive lower bound is independent of $a$ and $y$. Choose $y_0$ such that $P(y_0)=\min P$. Taking $y=y_0-n$ and letting $n\to\infty$ gives $\min P>\delta$ by \eqref{ct-half} and $P(y_0-n)=P(y_0)$. Thus if $\delta\ge\min P$, then $F(a,L,\delta)<0$ for some $a\in[0,1]$.

	\par\smallskip\noindent\textit{Step 3.}\enspace Since $M$ is nonconstant and $P\le1$, $\min P$ is less than $1$. By Steps~1 and~2 and the strict monotonicity in $\delta$, there is a unique critical value $\delta_{\rm c}^+(L)$ satisfying
	\begin{equation}\label{ct-threshold}
		0<\delta_{\rm c}^+(L)<\min P,\quad
		\min_{0\le a\le1}F(a,L,\delta_{\rm c}^+(L))=0 ,
	\end{equation}
	and $\min_a F(a,L,\delta)$ has the sign of $\delta_{\rm c}^+(L)-\delta$. The continuity of $\delta_{\rm c}^+(L)$ in $L$ follows from the continuity of $\min_a F(a,L,\delta)$ in $(L,\delta)$ and its strict monotonicity in $\delta$, and the last assertion of the lemma follows from \eqref{ct-positive}.

	Suppose now that $\min M>0$ and take $\delta=\min M$. For $v=P$ and $v=q_a$,
	\[
	-D(v-\delta)''+v(v-\delta)=v(M-\delta)\ge0 .
	\]
	Since $M$ is nonconstant, the strong maximum principle gives $\min P>\delta$, and hence $q_a(y)>\delta$ for all sufficiently negative $y$ by \eqref{ct-half}. The strong maximum principle on the remaining finite interval and the boundary point lemma at $y=a$ then give $q_a>\delta$ in $(-\infty,a)$ and $q_a'(a)<0$ for every $a$. Consequently $\min_aF(a,L,\min M)>0$, that is, $\delta_{\rm c}^+(L)>\min M$.
\end{proof}

The critical value $\delta_{\rm c}^-(L)$ is defined by replacing $M(y)$ by $M(-y)$ in \eqref{ct-half}--\eqref{ct-defF} and \eqref{intro:critical}. Replacing $M(y)$ by $M(y+b)$ changes $F(a,L,\delta)$ to $F(a+b,L,\delta)$ and hence does not change $\min_a F(a,L,\delta)$. Therefore, if $M$ is symmetric about some point, then $\delta_{\rm c}^+(L)=\delta_{\rm c}^-(L)$.

\subsection{The direction of spreading}\label{sub:directions}
The first lemma below bounds the motion of the right boundary when $\delta\ge\delta_{\rm c}^+(L)$, and initial data for which $h_\infty=+\infty$ will then be constructed when $\delta<\delta_{\rm c}^+(L)$.

\begin{lemma}\label{lem:blocking}
	Suppose $M$ is nonconstant and $\lambda_L>0$. Then $\sup_{t\ge0}h(t)<\infty$ if $\delta\ge\delta_{\rm c}^+(L)$, while $\inf_{t\ge0}g(t)>-\infty$ if $\delta\ge\delta_{\rm c}^-(L)$. For $\delta<\delta_{\rm c}^+(L)$,
	\[
	\limsup_{t\to\infty}h(t)/t\le L\left(\int_0^1 F(a,L,\delta)^{-1}\,da\right)^{-1}.
	\]
\end{lemma}
\begin{proof}
	\textit{Step 1.}\enspace Upper bound for $h'(t)$ in terms of the function $F$ in \eqref{ct-defF}.
	In the coordinate $y=x/L$, let $\widehat g(t)=g(t)/L$, $\widehat h(t)=h(t)/L$ and $v(t,y)=u(t,Ly)$. For $\widehat g(t)<y<\widehat h(t)$ the equation and boundary conditions become
	\[
	\left\{\begin{aligned}
		&v_t=Dv_{yy}+v(M-v),\quad v(t,\widehat g(t))=v(t,\widehat h(t))=\delta,\\
		&\widehat g'=-Dv_y(t,\widehat g(t))/\delta,\quad \widehat h'=-Dv_y(t,\widehat h(t))/\delta .
	\end{aligned}\right.
	\]

	To apply \eqref{ct-positive} even when $\delta>\delta_{\rm c}^+(L)$, let
	\[
	\theta=\min\{\delta,\delta_{\rm c}^+(L)\}.
	\]
	Fix $t>0$ and set $a=\widehat h(t)$. In this proof, $q_a$ denotes the solution of \eqref{ct-half} with the boundary value $\delta$ replaced by $\theta$. Since $q_a\ge\theta$ by Lemma~\ref{lem:density}, the ratio
	\[
	r(y)=\frac{\theta\,v(t,y)}{\delta\,q_a(y)}
	\]
	satisfies $r(\widehat g(t))\le1$ and $r(a)=1$. Since $v(t,y)=(\delta/\theta)q_a(y)r(y)$, the free boundary condition at $y=a$ gives
	\[
	\widehat h'(t)=-\frac{D}{\theta}\big[q_a'(a)+\theta r'(a)\big]=F(a,L,\theta)-D r'(a),
	\]
	so an upper bound for $\widehat h'(t)$ follows from a lower bound for $r'(a)$. Keeping $t$ and $a$ fixed, substitute $v(t,y)=(\delta/\theta)q_a(y)r(y)$ into $Dv_{yy}/v+M-v$ and use \eqref{ct-half} to obtain
	\[
	\frac{v_t}{v}
	=D\frac{r''}{r}+2D\frac{q_a'}{q_a}\frac{r'}r+q_a\Big(1-\frac{\delta}{\theta}r\Big).
	\]
	Set $\mathcal A w=-Dw''-2D(q_a'/q_a)w'+q_a rw$. Since $\delta\ge\theta$ and $v_t/v\ge-C_0e^{-\eta t}$ by \eqref{eq:temporal-bound},
	\[
	\mathcal A(r-1)=-r\frac{v_t}{v}
	-\Big(\frac{\delta}{\theta}-1\Big)q_a r^2
	\le C_0e^{-\eta t}r .
	\]
	Let $B=\max\{1,\|u_0\|_\infty\}$ as in Lemma~\ref{lem:positive-density}, and choose $k>0$ so large that $Dk^2-2Dk\|q_a'/q_a\|_\infty\ge B$, where $k$ can be taken independent of $a$ by the periodicity in Lemma~\ref{lem:half-line} and the continuity in Lemma~\ref{lem:slope}. Since $q_a r=(\theta/\delta)v\le B$, the function $z(y)=1-e^{-k(a-y)}$ satisfies
	\[
	\mathcal A z=(Dk^2+2Dkq_a'/q_a)(1-z)+q_a r z\ge q_a r\ge\theta r .
	\]
	The maximum principle on $[\widehat g(t),a]$ yields $r-1\le(C_0/\theta)e^{-\eta t}z$. Both $r-1$ and $z$ vanish at $a$, so $r'(a)\ge-(kC_0/\theta)e^{-\eta t}$. Thus, with $C=DkC_0/\theta$,
	\begin{equation}\label{ct-speed}
		\widehat h'(t)\le F(\widehat h(t),L,\theta)+Ce^{-\eta t}.
	\end{equation}

	\par\smallskip\noindent\textit{Step 2.}\enspace Completion of the proof. Suppose first that $\delta\ge\delta_{\rm c}^+(L)$. Then $\theta=\delta_{\rm c}^+(L)$, so $F(\cdot,L,\theta)\ge0$ and $F(b,L,\theta)=0$ for some $b\in[0,1]$. Since $F_a(b,L,\theta)=0$, Taylor's formula gives $F(b-s,L,\theta)\le C_1s^2$ for small $s$. For each integer $n$ let $a_n(t)=b+n-e^{-\eta t/2}$. By periodicity, for $t\ge t_0$ with $t_0$ sufficiently large and independent of $n$,
	\[
	F(a_n(t),L,\theta)+Ce^{-\eta t}
	\le (C_1+C)e^{-\eta t}<\frac{\eta}{2}e^{-\eta t/2}=a_n'(t).
	\]
	Choose $n$ with $a_n(t_0)>\widehat h(t_0)$. If $\widehat h$ first reached $a_n$ at some time $t>t_0$, then $\widehat h'(t)\ge a_n'(t)$, contrary to \eqref{ct-speed}. Thus $\widehat h(t)<a_n(t)<b+n$ for $t\ge t_0$, and $h(t)=L\widehat h(t)$ is bounded above. Applying the same argument to $u(t,-x)$, for which the coefficient is $m_L(-x)$ and the right boundary is $-g(t)$, gives the corresponding bound for $g(t)$. Thus
	\begin{equation}\label{eq:direction-block}
		\begin{aligned}
			&\delta\ge\delta_{\rm c}^+(L)\ \Longrightarrow\ \sup_{t\ge0}h(t)<\infty,\\
			&\delta\ge\delta_{\rm c}^-(L)\ \Longrightarrow\ \inf_{t\ge0}g(t)>-\infty .
		\end{aligned}
	\end{equation}

	Suppose now that $\delta<\delta_{\rm c}^+(L)$. Then $\theta=\delta$ and $\min_a F(a,L,\delta)>0$. By \eqref{ct-speed},
	\[
	\frac{d}{dt}\int_0^{\widehat h(t)}\frac{da}{F(a,L,\delta)}
	\le 1+\frac{Ce^{-\eta t}}{\min_a F(a,L,\delta)} .
	\]
	Since $1/F$ has period one in $a$, $\int_0^z F(a,L,\delta)^{-1}\,da-z\int_0^1F(a,L,\delta)^{-1}\,da$ is a periodic and hence bounded function of $z\in\mathbb R$. Integrating from $0$ to $t$, dividing by $t$ and letting $t\to\infty$ therefore gives the upper bound for $\limsup_{t\to\infty}h(t)/t$ in the lemma, since $h(t)=L\widehat h(t)$.
\end{proof}

\begin{corollary}\label{intro:trich-directions}
	Let $M$ be nonconstant. If a solution spreads, then $\lambda_L>0$ and
	\[
	h_\infty=+\infty\ \Longleftrightarrow\ \delta<\delta_{\rm c}^+(L),
	\quad
	g_\infty=-\infty\ \Longleftrightarrow\ \delta<\delta_{\rm c}^-(L).
	\]
	In particular, if $M$ is symmetric about a point, then every spreading solution spreads in both directions, even if $u_0$ is not symmetric.
\end{corollary}

\begin{proof}
	Theorem~\ref{intro:bounded-limits} gives $\lambda_L>0$. By \eqref{eq:direction-block}, $h_\infty=+\infty$ implies $\delta<\delta_{\rm c}^+(L)$. Conversely, assume that $\delta<\delta_{\rm c}^+(L)$ and $h_\infty\ne+\infty$. Since the solution spreads, $g_\infty=-\infty$ and $h_\infty\in\mathbb R$, and by Theorem~\ref{intro:bounded-limits}(iii) the limit $U$ on $(-\infty,h_\infty]$ satisfies $U(h_\infty)=\delta$, $U'(h_\infty)=0$ and $U(x)-P_L(x)\to0$ as $x\to-\infty$. By uniqueness in \eqref{ct-half},
	\[
	U(Ly)=q_{h_\infty/L}(y),\quad
	F(h_\infty/L,L,\delta)=-DLU'(h_\infty)/\delta=0,
	\]
	contradicting $\min_a F(a,L,\delta)>0$. Replacing $x$ by $-x$ proves the assertion for $g_\infty$. If $M$ is symmetric about a point, then $\delta_{\rm c}^+(L)=\delta_{\rm c}^-(L)$, and the last assertion follows.
\end{proof}

The next lemma concerns the stationary problem \eqref{intro:stationary-interval} on finite intervals. Its first part will be used to show that solutions whose population range is sufficiently wide for all large times must spread, and its second part gives the existence of transition when $\min M<\delta\le\min P_L$.

\begin{lemma}\label{threshold:interval-existence}
	Suppose that $M$ is nonconstant and $\lambda_L>0$, and consider problem \eqref{intro:stationary-interval} with $(g_\infty,h_\infty)$ replaced by a finite interval $(G,H)$.
	\begin{enumerate}
	\item[(i)] If $\delta<\delta_{\rm c}^+(L)$ and this problem has a positive solution, then
	\begin{equation}\label{short:threshold-width}
		H-G<\frac{DL}{\delta^2\min_a F(a,L,\delta)} .
	\end{equation}
	If $\delta<\delta_{\rm c}^-(L)$, then \eqref{short:threshold-width} holds with $F$ calculated for $M(-y)$.
	\item[(ii)] If $\min M<\delta\le\min P_L$, then there is an interval $(G,H)$ of length at most $L$ for which this problem has a nonconstant positive solution.
	\end{enumerate}
\end{lemma}
\begin{proof}
	\textit{(i)}\enspace By reflection it suffices to consider $\delta<\delta_{\rm c}^+(L)$. Let $U$ be a positive solution on $[G,H]$, and let $a=H/L$ and $r(y)=U(Ly)/q_a(y)$ for $G/L\le y\le a$. By \eqref{eq:ratio} and Lemma~\ref{lem:density},
	\[
	D(q_a^2 r')'=q_a^3r(r-1),\quad r(G/L)=\delta/q_a(G/L)\le1,\quad r(a)=1 .
	\]
	The maximum principle gives $r\le1$, so $q_a^2 r'$ is nonincreasing and $r'(a)\ge0$. Since $q_a\le1$ and $q_a(a)=\delta$, it follows that $r'\ge q_a^2r'\ge\delta^2r'(a)$ on $[G/L,a]$, and integration gives $\delta^2r'(a)(H-G)/L\le1-r(G/L)<1$. On the other hand, $U'(H)=0$ implies $q_a'(a)+\delta r'(a)=0$, that is, $Dr'(a)=F(a,L,\delta)$. Combining these two relations proves \eqref{short:threshold-width}.

	\par\smallskip\noindent\textit{(ii)}\enspace The solution will be obtained by minimizing the energy of \eqref{eq:periodic} among periodic functions which do not exceed $\delta$. Let
	\[
	\mathcal E(Q)=\int_0^L\Big(\frac d2|Q'|^2-\frac{m_L}2Q_+^2+\frac13Q_+^3\Big)\,dx,\quad
	\mathcal K=\{Q\in H^1_{\rm per}(0,L):Q\le\delta\}.
	\]
	Since $\mathcal E(Q_+)\le\mathcal E(Q)$, the minimization can be restricted to $0\le Q\le\delta$, and $\mathcal E$ has a minimizer $Q\ge0$ in $\mathcal K$ by weak lower semicontinuity. Let $f=Q(m_L-Q)$. Comparing $Q$ with $Q-\varepsilon\varphi\in\mathcal K$ for smooth $L$-periodic $\varphi\ge0$ and $\varepsilon\downarrow0$ gives
	\begin{equation}\label{eq:obstacle}
	dQ''+f\ge0\ \text{ in distributions on }\mathbb R,\qquad
	dQ''+f=0\ \text{ on the open set }\{x:Q(x)<\delta\},
	\end{equation}
	where the equality holds since $\varphi$ may have either sign if it is supported where $Q<\delta$.

	The minimizer satisfies $Q\not\equiv0$, since for the positive $L$-periodic eigenfunction $\phi$ corresponding to $\lambda_L$, $\mathcal E(\varepsilon\phi)=-\frac12\lambda_L\varepsilon^2\int_0^L\phi^2\,dx+O(\varepsilon^3)<0$ for small $\varepsilon>0$. Consequently $Q>0$, since at a zero of $Q$ the derivative $Q'$ would also vanish, and $Q$ would vanish identically by \eqref{eq:obstacle} and uniqueness for the initial value problem. Moreover, $Q\not\equiv\delta$, since otherwise \eqref{eq:obstacle} would give $m_L\ge\delta$ on $\mathbb R$, contrary to $\min M<\delta$. Finally, $Q=\delta$ at some point, since otherwise $Q$ would be a positive $L$-periodic solution of \eqref{eq:periodic} with $Q<\delta\le\min P_L$, contrary to the uniqueness of $P_L$.

	Therefore $\{x:Q(x)<\delta\}$ has a component $(G,H)$ with $0<H-G\le L$, on which $Q$ is a nonconstant positive solution of the differential equation in \eqref{intro:stationary-interval} with $Q(G)=Q(H)=\delta$. By \eqref{eq:obstacle}, $Q(x)+\|f\|_\infty x^2/(2d)$ is convex, so $Q$ has one-sided derivatives with $Q'(x-)\le Q'(x+)$ at every $x$. Since $Q$ attains its maximum at $G$ and $H$, the opposite inequalities $Q'(x-)\ge0\ge Q'(x+)$ hold for $x=G$ and $x=H$, and hence $Q'(G)=Q'(H)=0$.
\end{proof}

The next theorem shows that spreading to the right is possible if $\delta<\delta_{\rm c}^+(L)$.

\begin{theorem}\label{thm:finite-spread}
	Suppose $M$ is nonconstant and $\lambda_L>0$. If $\delta<\delta_{\rm c}^+(L)$, then there are initial data $(g_0,h_0,u_0)$ satisfying \eqref{eq:initial}, with $u_0$ smooth, for which $u_t\ge0$ and
	\[
	\liminf_{t\to\infty}\frac{h(t)}{t}>0 .
	\]
	If $\delta<\delta_{\rm c}^-(L)$, then there are initial data with $\liminf_{t\to\infty}(-g(t))/t>0$. If both conditions hold, a single set of initial data can be chosen for the two estimates, and if $M$ is even, one may further take $g_0=-h_0$ and $u_0$ even.
\end{theorem}

\begin{proof}
	\textit{Step 1.}\enspace We choose the initial data and show that spreading occurs. Suppose that $\delta<\delta_{\rm c}^+(L)$. Then $k:=\delta/\min P_L<1$ by Lemma~\ref{lem:density}. By periodicity there are $g_0<h_0$ such that
	\[
	P_L(g_0)=P_L(h_0)=\min P_L
	\]
	and $h_0-g_0$ is larger than the right-hand side of \eqref{short:threshold-width}. Let $u_0=kP_L$ on $[g_0,h_0]$. Then $u_0\ge\delta$, $u_0(g_0)=u_0(h_0)=\delta$, and \eqref{eq:kP}, which holds for every $0<k<1$, gives $R_0=k(1-k)P_L^2>0$. By Lemma~\ref{lem:initial-residual}, $u_t(t,x)>0$ for $t>0$ and $g(t)<x<h(t)$, and $u(t,x)\ge u(0,x)\ge\delta$ for all $x\in\mathbb R$. Hence $u_x(t,g(t))\ge0\ge u_x(t,h(t))$, that is, $g'\le0\le h'$, so $h(t)-g(t)\ge h_0-g_0$ for all $t>0$. This excludes vanishing, and by the choice of $h_0-g_0$ and Lemma~\ref{threshold:interval-existence}(i) it also excludes transition. By Theorem~\ref{intro:bounded-limits} the solution spreads, and Corollary~\ref{intro:trich-directions} gives $h_\infty=+\infty$.

	\par\smallskip\noindent\textit{Step 2.}\enspace We show that after some time $T$ the solution lies above the translate of the initial function by $L$. Let $U$ be the limit of $u(t,\cdot)$ on $[g_0,\infty)$ as $t\to\infty$. By \eqref{eq:ratio}, $w=k-U/P_L$ satisfies
	\[
	d(P_L^2w')'=P_L^2U(1-U/P_L)=P_L^2U(1-k+w)\ge P_L^2Uw ,
	\]
	and $w(g_0)=k-U(g_0)/\min P_L\le0$ since $U(g_0)\ge\delta$. By Lemma~\ref{lem:half-line-decay}(i), $w\le0$ on $[g_0,\infty)$, and the strong maximum principle gives $U>kP_L$ on $(g_0,\infty)$. Since $u(t,\cdot)\to U$ locally uniformly and $h(t)\to\infty$ as $t\to\infty$, there is $T>0$ such that $[g_0+L,h_0+L]\subset(g(T),h(T))$ and
	\[
	u(T,x)>kP_L(x)=u_0(x-L)\quad\text{for }g_0+L\le x\le h_0+L .
	\]\par%

	\par\smallskip\noindent\textit{Step 3.}\enspace We estimate $h(t)$ by comparing $u(T+t,x)$ with $u(t,x-L)$. Since $m_L$ is $L$-periodic, $u(t,x-L)$ is the solution of \eqref{eq-model} with free boundaries $g(t)+L$ and $h(t)+L$, and $g(T+t)\le g(t)<g(t)+L$ for all $t\ge0$. As long as $h(t)+L<h(T+t)$, the inequality $u(T+t,x)\ge\delta=u(t,x-L)$ holds at $x=g(t)+L$ and $x=h(t)+L$, and the comparison principle gives $u(T+t,x)>u(t,x-L)$ for $g(t)+L<x<h(t)+L$. If $h(t)+L=h(T+t)$ for the first time at $t=t_1$, then the boundary point lemma would give $h'(T+t_1)>h'(t_1)$, contrary to the choice of $t_1$. Therefore $h(T+t)>h(t)+L$ for all $t\ge0$, and hence $h(nT)\ge h_0+nL$ for every integer $n\ge1$. Since $h$ is nondecreasing, $\liminf_{t\to\infty}h(t)/t\ge L/T>0$.

	The assertion for $g(t)$ follows by replacing $x$ by $-x$, which changes $P_L(x)$ into $P_L(-x)$. If $\delta<\min\{\delta_{\rm c}^+(L),\delta_{\rm c}^-(L)\}$, then the initial data chosen in Step~1 satisfy both $h_\infty=+\infty$ and $g_\infty=-\infty$ by Corollary~\ref{intro:trich-directions}, and the argument above gives both estimates. If $M$ is even, then $P_L$ is even and $g_0=-h_0$ is an admissible choice, for which $u_0$ is even.
\end{proof}

\begin{proof}[Proof of Theorem~\ref{intro:threshold}]
	Consider (iii) first. For $M\equiv1$, Theorem~\ref{thm:neutral} gives spreading in both directions for all initial data since $1>\delta$. Suppose now that $M$ is nonconstant.
	If $\lambda_L\le0$, Theorem~\ref{intro:bounded-limits} rules out spreading. If $\lambda_L>0$, then Lemma~\ref{lem:density} gives the two critical values, Lemma~\ref{lem:blocking} and Theorem~\ref{thm:finite-spread} give the necessary and sufficient conditions for spreading to the right and to the left to be possible, and Corollary~\ref{intro:trich-directions} determines the directions for each spreading solution.

	The proof of (i) and (ii) is divided into two cases.

	\par\smallskip\noindent\textit{Case 1.}\enspace Suppose $\min M\ge\delta$. Theorem~\ref{thm:neutral} excludes vanishing and shows that transition requires an interval of positive length on which $m_L\equiv\delta$. Conversely, on any such interval the constant density $\delta$ gives a stationary solution, and hence transition occurs for some initial data.

	\par\smallskip\noindent\textit{Case 2.}\enspace Suppose $\min M<\delta$. Then vanishing occurs by Proposition~\ref{crit:vanishing} if $u_0\equiv\delta$ on a closed interval of positive length contained in $\{x:m_L(x)<\delta\}$. To obtain transition, note first that $M$ is nonconstant. If $\lambda_L>0$ and $\delta\le\min P_L$, then the solution $U$ on $[G,H]$ in Lemma~\ref{threshold:interval-existence}(ii) gives the stationary solution $u\equiv U$, $g\equiv G$, $h\equiv H$ of \eqref{eq-model}. Otherwise, no solution spreads by (iii), since $\delta_{\rm c}^\pm(L)<\min P_L$ when $\lambda_L>0$. In this case, let $u_0\equiv\delta$ on a closed interval $[g_0,h_0]$ of positive length contained in $\{x:m_L(x)>\delta\}$, which exists since $\max M=1>\delta$. Then $R_0=\delta(m_L-\delta)>0$, and Lemma~\ref{lem:initial-residual} yields
	\[
	u(t,x)\ge u(0,x)=\delta,\quad g'(t)\le0\le h'(t),\quad h(t)-g(t)\ge h_0-g_0>0 .
	\]
	Thus vanishing does not occur either, and Theorem~\ref{intro:bounded-limits} gives transition.
\end{proof}

\subsection{Criteria in terms of the initial data}\label{sub:initial}
Whenever spreading is possible, a lower bound on the average of $\min\{u_0,1\}$ determines an initial width which is sufficient for spreading. In contrast, if the same initial interval contains a point where $m_L<\delta$, a small population concentrated near this point can vanish.

\begin{theorem}[A sufficient width for spreading]\label{crit:width}
	Suppose $M$ is nonconstant, $\lambda_L>0$ and
	$\delta<\max\{\delta_{\rm c}^+(L),\delta_{\rm c}^-(L)\}$.
	For each $0<c\le1$ there exists $R(c)>0$, depending only on $c,M,L,d,\delta$,
	such that spreading occurs whenever
	\begin{equation}\label{crit:width-average}
		h_0-g_0\ge R(c),\quad
		\frac{1}{h_0-g_0}\int_{g_0}^{h_0}\min\{u_0(x),1\}\,dx\ge c .
	\end{equation}
	In particular, it suffices that $h_0-g_0\ge R(c)$ and $u_0\ge c$.
	For any initial data satisfying \eqref{eq:initial}, set
	\[
	c=\frac{\min P_L}{2\max P_L}\min\{\delta,\min u_0\}.
	\]
	Then spreading occurs if and only if $h(t)-g(t)\ge R(c)$ at some finite time $t\ge0$.
\end{theorem}

\begin{proof}
	\textit{Step 1.}\enspace We construct a lower solution with compact support which ensures spreading.
	By Lemma~\ref{lem:density}, $p:=\min P_L>\delta$.
	By Lemma~\ref{threshold:interval-existence}(i), there is a constant $\ell_*$, depending only on $M,L,d,\delta$, such that \eqref{intro:stationary-interval} with $(g_\infty,h_\infty)$ replaced by any interval of length greater than $\ell_*$ has no positive solution. By Theorem~\ref{intro:bounded-limits}, a solution spreads if $[g(t),h(t)]$ contains a fixed interval of length greater than $\ell_*$ for all large times, since then neither vanishing nor transition is possible.

	Choose $\delta/p<\kappa<1$ and set
	\begin{equation}\label{eq:Y}
	Y(x)=\int_0^x P_L(s)^{-2}\,ds,\quad\text{so that}\quad 2P_L'Y'+P_LY''=0 .
	\end{equation}
	For $\varepsilon>0$, let $W(x)=\kappa P_L(x)\cos(\varepsilon Y(x))$ if $|\varepsilon Y(x)|\le\pi/2$ and $W(x)=0$ otherwise, so that $\operatorname{supp}W$ is a compact interval. By \eqref{eq:Y}, the terms containing $\sin(\varepsilon Y)$ in $W''$ cancel, and \eqref{eq:periodic} gives, wherever $W>0$,
	\[
	\frac{dW''+W(m_L-W)}{W}
	=P_L\big(1-\kappa\cos(\varepsilon Y)\big)-d\varepsilon^2 P_L^{-4}
	\ge p(1-\kappa)-d\varepsilon^2p^{-4}.
	\]
	As $\varepsilon\downarrow0$, $W\to\kappa P_L>\delta$ uniformly on every compact interval. Therefore $\varepsilon>0$ can be fixed so small that $W>\delta$ on some interval of length greater than $\ell_*$ and
	\begin{equation}\label{eq:W-lower}
	dW''+W(m_L-W)\ge\gamma W\ \text{ wherever }W>0,\quad\text{with }\gamma=p(1-\kappa)/2 .
	\end{equation}
	Let $x_1$ and $x_2$ be the leftmost and rightmost points where $W=\delta$. Then
	\[
	x_2-x_1>\ell_*,\quad W'(x_1)\ge0\ge W'(x_2),\quad W\le\delta\ \text{on }\mathbb R\setminus[x_1,x_2].
	\]\par%

	Suppose that $\operatorname{supp}W\subset[g(T),h(T)]$ and $u(T,\cdot)\ge W$ on $\operatorname{supp}W$ at some time $T\ge0$. As long as $g(t)<x_1$ and $h(t)>x_2$ for $t\ge T$, the inequality $W\le\delta=u$ holds at $x=g(t)$ and $x=h(t)$, and by \eqref{eq:W-lower} and comparison, $u>W$ at all points of $(g(t),h(t))$ where $W>0$ for $t>T$. If $g(t)=x_1$ for the first time at $t=t_1$, the boundary point lemma would give $u_x(t_1,x_1)>W'(x_1)\ge0$ and hence $g'(t_1)<0$, contradicting $g'(t_1)\ge0$. Similarly, $h$ cannot reach $x_2$. Thus $[x_1,x_2]\subset[g(t),h(t)]$ for all $t\ge T$, and the solution spreads. Since $m_L$ is $L$-periodic, the same conclusion holds if $W$ is translated by an integer multiple of $L$.

	\par\smallskip\noindent\textit{Step 2.}\enspace We show that for each $T>0$, the middle part of $[g_0,h_0]$ remains in $[g(t),h(t)]$ for $0\le t\le T$, provided that $\ell(0)=h_0-g_0$ is sufficiently large depending only on $c,T,M,d$.
	Put $v=\min\{u,1\}$ and choose $s_1<s_2$ so that
	\[
	\int_{g_0}^{s_1}v(0,x)\,dx
	=\int_{s_1}^{s_2}v(0,x)\,dx
	=\int_{s_2}^{h_0}v(0,x)\,dx\ge c\ell(0)/3 .
	\]
	Since $v\le1$, each of the three intervals has length at least $c\ell(0)/3$. For nonnegative $\psi\in C_c^\infty(\mathbb R)$ let $N_\psi(t)=\int_g^h v\psi\,dx$. Note that $v=u$ near $x=g(t)$ and $x=h(t)$ since $\delta<1$, and $v_t-dv_{xx}\ge v(m_L-v)$ in distributions, since $v$ is the minimum of $u$ and the upper solution $1$. Hence the calculation leading to \eqref{fi-weak} gives, in distributions,
	\begin{equation}\label{eq:truncated-mass}
		N_\psi'\ge d\int_g^h(v-\delta)\psi''\,dx+\int_g^h v(m_L-v)\psi\,dx .
	\end{equation}\par%

	Suppose that $c\ell(0)/3>2$ and let $(\alpha,\beta)$ be either $(g_0,s_1)$ or $(s_2,h_0)$. Choose $0\le\psi\le1$ supported in $(\alpha,\beta)$ with $\psi=1$ on $[\alpha+1,\beta-1]$ and $\int_{\mathbb R}|\psi''|\,dx\le C$, where $C$ is independent of $\ell(0)$. Then $N_\psi(0)\ge c\ell(0)/3-2$ and, with $K=\|M\|_\infty+1$, \eqref{eq:truncated-mass} gives $N_\psi'\ge-KN_\psi-Cd$ since $|v-\delta|\le1$. Therefore
	\[
	N_\psi(t)\ge e^{-KT}\big(c\ell(0)/3-2\big)-CdT>0\quad\text{for }0\le t\le T
	\]
	if $c\ell(0)>3(2+CdTe^{KT})$. In this case $[g(t),h(t)]$ intersects both $(g_0,s_1)$ and $(s_2,h_0)$, and hence contains $[s_1,s_2]$ for $0\le t\le T$.

	\par\smallskip\noindent\textit{Step 3.}\enspace We find $T>0$, depending only on $c,M,L,d,\delta$, and an integer $j$ such that $u(T,jL+x)\ge W(x)$ for $x\in\operatorname{supp}W$. Fix $\rho>0$ with $\operatorname{supp}W\cup[0,L]\subset(-\rho,\rho)$. If $c\ell(0)>12(2\rho+2L)$, then there is an integer $j$ such that
	\[
	[jL-\rho,jL+\rho]\subset[s_1,s_2],\quad
	\int_{jL}^{(j+1)L}v(0,x)\,dx\ge cL/4 .
	\]
	Indeed, the intervals $[jL,(j+1)L]$ contained in $[s_1+\rho,s_2-\rho]$ cover $[s_1,s_2]$ except for a set of length at most $2\rho+2L$. If the integral of $v(0,\cdot)$ over each of these intervals were less than $cL/4$, then
	\[
	\int_{s_1}^{s_2}v(0,x)\,dx\le \frac{c\ell(0)}4+2\rho+2L<\frac{c\ell(0)}3 ,
	\]
	contradicting the choice of $s_1$ and $s_2$.

	Let $G(x,y)$ be the Dirichlet heat kernel of $d\partial_{xx}$ on $(-\rho,\rho)$ at time $1$, and choose $\zeta\in C_c^\infty((-\rho,\rho))$ with $0\le\zeta\le1$ and $\zeta=1$ on $[0,L]$. The solution $z$ of $z_t=dz_{xx}-Kz$ on $(-\rho,\rho)$ with zero boundary values and $z(0,x)=\zeta(x)v(0,jL+x)$ satisfies $0\le z\le1$ and hence $-Kz\le z(m_L-z)$. If $T\ge1$ and $\ell(0)$ is as large as required in Step~2, then comparison on $[jL-\rho,jL+\rho]$ gives, for $x\in\operatorname{supp}W$,
	\[
		u(1,jL+x)\ge z(1,x)\ge e^{-K}\int_0^L G(x,y)v(0,jL+y)\,dy
		\ge e^{-K}\frac{cL}{4}\min_{\operatorname{supp}W\times[0,L]} G=:c_1>0 .
	\]
	Now fix $T>1$ such that $e^{-\gamma(T-1)}\max W\le c_1$. For $1\le t\le T$ let $k(t)=e^{\gamma(t-T)}\le1$. By \eqref{eq:W-lower}, wherever $W>0$,
	\[
	d(kW)_{xx}+kW(m_L-kW)
	=k[dW''+W(m_L-W)]+k(1-k)W^2
	\ge\gamma kW=(kW)_t ,
	\]
	while $k(1)W(x)\le c_1\le u(1,jL+x)$ on $\operatorname{supp}W$. Comparison for $1\le t\le T$ yields $u(T,jL+x)\ge W(x)$ on $\operatorname{supp}W$. Since $T$ is independent of $j$ and of the initial data, Steps~1 and~2 show that spreading occurs if \eqref{crit:width-average} holds with
	\[
	R(c)>\frac1c\max\{12(2\rho+2L),\,3(2+CdT e^{KT})\}.
	\]\par%

	Finally, let $c$ be as in the last assertion of the theorem and put $k=c/p$. Then $c\le kP_L\le\frac12\min\{\delta,\min u_0\}$, and \eqref{eq:kP} and comparison give $u\ge kP_L\ge c$ at all times. If $h(t)-g(t)\ge R(c)$ at some time $t$, then \eqref{crit:width-average} holds with $u(t,\cdot)$ on $[g(t),h(t)]$ as the initial data, and spreading occurs. Conversely, spreading implies $h(t)-g(t)\to\infty$ as $t\to\infty$.
\end{proof}

To obtain vanishing, the second central moment of $u(t,\cdot)$ is used to find a time at which $[g(t),h(t)]$ lies in $\{x:m_L(x)<\delta\}$, after which \eqref{eq:outward-local} bounds the outward motion of $g(t)$ and $h(t)$.

\begin{proposition}[A moment criterion for vanishing]\label{crit:small-mass}
	Assume \eqref{eq:initial} and $0<u_0\le\delta$. Define the total population at $t=0$, its center and its second central moment by
	\[
	N_0=\int_{g_0}^{h_0}u_0\,dx,\quad
	X_0=N_0^{-1}\int_{g_0}^{h_0}xu_0\,dx,\quad
	V_0=\int_{g_0}^{h_0}(x-X_0)^2u_0\,dx .
	\]
	Suppose that $m_L\le\beta<\delta$ on $[X_0-3r,X_0+3r]$ for some $r>0$, and that there exists $\tau>0$ such that
	\begin{equation}\label{crit:moment-test}
		\frac{e^\tau(V_0+2d\tau N_0)}{2d\delta}
		<\min\left\{r\tau,\frac{r}{\|M\|_\infty+1}\right\}.
	\end{equation}
	Then vanishing occurs at a point in $[X_0-3r,X_0+3r]$.

	Every finite initial interval whose interior meets $\{x:m_L(x)<\delta\}$ admits initial data with $0<u_0\le\delta$ and $N_0$ arbitrarily small which satisfy \eqref{eq:initial} and the above conditions for some $\beta,r,\tau$. If $m_L$ and the interval are symmetric about $x_0$ and $m_L(x_0)<\delta$, then $u_0$ can be chosen symmetric about $x_0$, and vanishing occurs at $x_0$.
\end{proposition}

\begin{proof}
	\textit{Step 1.}\enspace Estimates for the center and the second central moment.
    With $N(t)$ as in \eqref{fd-mass}, let
\[
 X(t)=\frac1{N(t)}\int_{g(t)}^{h(t)}xu(t,x)\,dx,\qquad
 V(t)=\int_{g(t)}^{h(t)}(x-X(t))^2u(t,x)\,dx ,
\]
so that $N(0)=N_0$, $X(0)=X_0$ and $V(0)=V_0$. Comparison with $1$ gives $u\le1$, and \eqref{fd-mass} and $m_L\le1$ give $N'\le N$. Taking $\varphi=x$ and $\varphi=x^2$ in \eqref{fi-weak}, each multiplied by a cutoff function equal to $1$ on a neighborhood of $\bigcup_{0\le t\le\tau}[g(t),h(t)]$, and using $g<X<h$ give
	\[
	X'=\frac{(NX)'-XN'}{N}=\frac1N\int_g^h(x-X)u(m_L-u)\,dx,\quad
	|X'|\le(\|M\|_\infty+1)\ell .
	\]
	Since $\int_g^h(x-X)u\,dx=0$, the term containing $X'$ in the derivative of $V$ vanishes, and
	\[
	V'=2d(N-\delta\ell)+\int_g^h(x-X)^2u(m_L-u)\,dx
	\le 2d(N-\delta\ell)+V .
	\]
	Multiplying by $e^{-t}$, integrating over $[0,\tau]$ and using $e^{-t}N(t)\le N_0$ and $V(\tau)\ge0$ yield
	\[
	2d\delta e^{-\tau}\int_0^\tau\ell(t)\,dt
	\le 2d\delta\int_0^\tau e^{-t}\ell(t)\,dt
	\le V_0+2d\tau N_0 .
	\]
	\par\smallskip\noindent\textit{Step 2.}\enspace We show that $[g(t),h(t)]$ stays in $[X_0-3r,X_0+3r]$ after some time. By the last inequality and \eqref{crit:moment-test},
    \[
    |X(t)-X_0|\le(\|M\|_\infty+1)\int_0^\tau\ell(s)\,ds<r\quad\text{for }0\le t\le\tau .
    \]
    Moreover, $\int_0^\tau\ell(s)\,ds<r\tau$, so $\ell(t_*)<r$ for some $0<t_*\le\tau$. As $g(t_*)<X(t_*)<h(t_*)$, it follows that $[g(t_*),h(t_*)]\subset(X_0-2r,X_0+2r)$. The left-hand side of \eqref{crit:moment-test} is at least $e^\tau\tau N_0/\delta$, and hence $N(t_*)\le e^\tau N_0<\delta r$. As long as $[g,h]\subset[X_0-3r,X_0+3r]$ on $[t_*,t]$, \eqref{eq:outward-local} yields
	\[
	\delta\int_{t_*}^t\big[(g')_-+(h')_+\big]\,ds
	\le\int_{g(t_*)}^{h(t_*)}(u(t_*,x)-\delta)_+\,dx
	\le N(t_*)<\delta r .
	\]
	If $g$ reached $X_0-3r$ or $h$ reached $X_0+3r$, the integral of $(g')_-$ or $(h')_+$ would be larger than $r$. Thus neither occurs, and $m_L\le\beta<\delta$ on $[g(t),h(t)]$ for all $t\ge t_*$. The comparison with the solution of $b'=b(\beta-b)$ in Step~1 of the proof of Proposition~\ref{crit:vanishing} then gives $u(T,\cdot)\le\delta$ at some finite $T\ge t_*$, and vanishing follows from Proposition~\ref{crit:vanishing}.

	\par\smallskip\noindent\textit{Step 3.}\enspace Construction of initial data satisfying the moment condition.
	Take $x_0\in(g_0,h_0)$ with $m_L(x_0)<\delta$, and fix $r>0$ and $\beta<\delta$ such that $m_L\le\beta$ on $[x_0-4r,x_0+4r]$. Let $\phi$ be a nonnegative smooth function supported in $(g_0,h_0)$, symmetric about $x_0$ and with integral one. Choose a smooth function $0\le\zeta\le1$ on $[0,\infty)$ with $\zeta(0)=1$ and $\zeta=0$ on $[1,\infty)$, and set
	\[
	u_0(x)=\epsilon\phi(x)+\epsilon^2+
	(\delta-\epsilon^2)\left[
	\zeta\left(\frac{x-g_0}{\epsilon^2}\right)
	+\zeta\left(\frac{h_0-x}{\epsilon^2}\right)\right].
	\]
	For small $\epsilon$, the supports of $\phi$ and of the two functions involving $\zeta$ are pairwise disjoint, so $u_0$ satisfies \eqref{eq:initial} and $0<u_0\le\delta$. The two terms involving $\zeta$ contribute $O(\epsilon^2)$ to both $\int_{g_0}^{h_0}u_0\,dx$ and $\int_{g_0}^{h_0}xu_0\,dx$. Hence, as $\epsilon\downarrow0$,
	\[
	N_0=\epsilon+O(\epsilon^2),\quad X_0=x_0+O(\epsilon),\quad
	V_0\le(h_0-g_0)^2N_0 .
	\]
	For any fixed $\tau>0$, both $|X_0-x_0|<r$ and \eqref{crit:moment-test} hold for small $\epsilon$. If $m_L$ and $[g_0,h_0]$ are symmetric about $x_0$, then $u_0$ is also symmetric about $x_0$, so $g(t)+h(t)=2x_0$ by uniqueness, and vanishing occurs at $x_0$.
\end{proof}

\begin{corollary}[Spreading and vanishing on the same initial interval]\label{cor:same-wide-interval}
	Suppose $\min M<\delta$ and spreading is possible in at least one direction.
	On every initial interval of length at least $\max\{L,R(\delta)\}$,
	the constant initial function $u_0\equiv\delta$ gives spreading.
	On the same interval there exist initial functions $0<u_0\le\delta$ satisfying \eqref{eq:initial}, with $\int_{g_0}^{h_0}u_0(x)\,dx$ arbitrarily small, for which vanishing occurs.
\end{corollary}

\begin{proof}
	Theorem~\ref{crit:width} applies to $u_0\equiv\delta$ with $c=\delta$. The interior of every interval of length at least $L$ meets the nonempty periodic open set $\{x:m_L(x)<\delta\}$, so Proposition~\ref{crit:small-mass} gives the initial functions for which vanishing occurs.
\end{proof}

\section{The spatial period}\label{sec:period}
In this section, Theorems~\ref{intro:periods} and~\ref{intro:short} are proved in Subsections~\ref{sub:short} and~\ref{sub:sets}, Theorem~\ref{intro:examples} is proved in Subsection~\ref{sub:interval}, and the results for fixed initial data, namely Theorems~\ref{intro:given-data}, \ref{intro:small-large} and~\ref{intro:cosine-infinite} and Corollary~\ref{intro:infinite}, are proved in Subsection~\ref{sub:fixed}.

\subsection{The critical values for small periods}\label{sub:short}
To study the dependence of $\delta_{\rm c}^\pm(L)$ on $L$ for nonconstant $M$, we first estimate $\lambda_L$ and $P_L$ as $L\downarrow0$ and the minimum and maximum of $P_L$ as $L\to\infty$. The mean of a function $f$ over $[0,1]$ is denoted by $\langle f\rangle=\int_0^1f(y)\,dy$.

\begin{lemma}\label{lem:equilibrium-limits}
	Let $\chi$ be the $1$-periodic solution of $-\chi''=M-\bar m$ with mean zero, and let $K=\int_0^1|\chi'|^2\,dy$. With $M$ and $d$ fixed, as $L\downarrow0$,
	\begin{equation}\label{fd-small}
		\begin{aligned}
			&\lambda_L=\bar m+\frac{K}{d}L^2+O(L^4),\\
			&P_L(Ly)=\bar m+\frac{L^2}d\big(K+\bar m\chi(y)\big)+O(L^4)\quad\text{if }\bar m\ge0 ,
		\end{aligned}
	\end{equation}
	where the second remainder is estimated in $C^2([0,1])$.
	For large periods,
	\begin{equation}\label{fd-large}
		\lim_{L\to\infty}\min P_L=\max\{0,\min M\},\quad
		\lim_{L\to\infty}\max P_L=1 .
	\end{equation}
\end{lemma}
\begin{proof}
	\textit{(i)}\enspace Proof of \eqref{fd-small}. To include the case $\bar m=0$, in which $P_L\to0$ as $L\downarrow0$, the function $P_L(Ly)$ is divided by its mean. For any $\bar m$, let $\psi$ be the positive maximizer in \eqref{fd-ray} with $\langle\psi\rangle=1$. If $\bar m\ge0$, then $\lambda_L>0$ by Lemma~\ref{lem:equilibrium}, and we also set $P(y)=P_L(Ly)$, $A=\langle P\rangle$ and $v=P/A$. Integrating the equations for $\psi$ and $v$ over $[0,1]$ gives
	\[
	\begin{aligned}
		&-\psi''=\frac{L^2}d\psi(M-\lambda_L),&\quad &\lambda_L=\langle M\psi\rangle,\\
		&-v''=\frac{L^2}dv(M-Av),& &A=\frac{\langle Mv\rangle}{\langle v^2\rangle}.
	\end{aligned}
	\]
	Since $|\lambda_L|\le\|M\|_\infty$ and $0<Av\le1$, both $w=\psi$ and $w=v$ satisfy
	\[
	\|w-1\|_\infty\le\|w'\|_\infty\le\int_0^1 |w''|\,dy
	\le \frac{2L^2}d\|M\|_\infty\int_0^1 w\,dy=\frac{2L^2}d\|M\|_\infty ,
	\]
	and hence $\lambda_L=\bar m+O(L^2)$, $A=\bar m+O(L^2)$ and $Av=\bar m+O(L^2)$ uniformly. Subtracting $-(L^2/d)\chi''=(L^2/d)(M-\bar m)$ from the equation for $v$ gives
	\[
	-\Big(v-1-\frac{L^2}d\chi\Big)''=\frac{L^2}d\big[(v-1)(M-\bar m)+v(\bar m-Av)\big]=O(L^4)
	\]
	uniformly on $[0,1]$, and the same estimate holds with $v$ and $Av$ replaced by $\psi$ and $\lambda_L$. Since $v-1-(L^2/d)\chi$ is periodic with mean zero, it follows that $v=1+(L^2/d)\chi+O(L^4)$ in $C^2([0,1])$, and similarly for $\psi$. Now $\langle M\chi\rangle=\langle-\chi''\chi\rangle=K$, so $\lambda_L=\langle M\psi\rangle=\bar m+(K/d)L^2+O(L^4)$. If $\bar m\ge0$, then $\langle v^2\rangle=1+\langle(v-1)^2\rangle=1+O(L^4)$ gives
	\begin{equation}\label{fd-normalized}
		A=\bar m+\frac Kd L^2+O(L^4),\quad v=1+\frac{L^2}d\chi+O(L^4)\quad\text{in }C^2([0,1]),
	\end{equation}
	and the second formula in \eqref{fd-small} follows by multiplying $v$ by $A$.

	\par\smallskip\noindent\textit{(ii)}\enspace Proof of \eqref{fd-large}. Since $P_L\equiv1$ for $M\equiv1$, it can be assumed that $M$ is nonconstant. By Lemma~\ref{lem:equilibrium}, $\max\{0,\min M\}\le P_L\le1$. Let $\max\{0,\min M\}<r<s<1$. There is $b>0$ independent of $L$ such that $m_L\le r$ on an interval of length $bL$. If $P_L\ge s$ on this interval, then $dP_L''=P_L(P_L-m_L)\ge s(s-r)$ there, and at the midpoint
	\[
	P_L\le 1-\frac{s(s-r)}{8d}(bL)^2 ,
	\]
	which is negative for large $L$, contradicting $P_L>0$. Thus $\min P_L<s$ for all large $L$, and letting $s\downarrow\max\{0,\min M\}$ gives the first limit in \eqref{fd-large}.

	Let $0<\varepsilon<1/2$. There is $b>0$ independent of $L$ such that $m_L\ge1-\varepsilon$ on an interval of length $bL$. If $P_L\le1-2\varepsilon$ on this interval, then $dP_L''+q(x)P_L=0$ with $q(x)=m_L-P_L\ge\varepsilon$ there, and by Sturm's comparison theorem $P_L$ would vanish at some point of the interval if $bL>\pi\sqrt{d/\varepsilon}$, which is impossible. Therefore $1-2\varepsilon<\max P_L\le1$ for all large $L$, and the second limit in \eqref{fd-large} follows by letting $\varepsilon\downarrow0$.
\end{proof}

If $M$ is nonconstant, then by Lemma~\ref{lem:equilibrium} and \eqref{fd-small}, $\lambda_L$ increases strictly in $L$ from $\bar m$ to $1$. Hence, if $\bar m<0$, there is a unique $L_{\rm c}>0$ with $\lambda_{L_{\rm c}}=0$, and $\lambda_L>0$ if and only if $L>L_{\rm c}$, which is the first assertion of Theorem~\ref{intro:short}(iii).

The next lemma relates $q_a'(a)$ at $\delta=\delta_{\rm c}^+(L)$ to $P_L$, and will be used both as $L\downarrow0$ and, when $\bar m<0$, as $L\downarrow L_{\rm c}$. Suppose that $M$ is nonconstant and $\lambda_L>0$, and as before write
\[
D=d/L^2,\quad P(y)=P_L(Ly),\quad A=\langle P\rangle,\quad v=P/A .
\]
Take $\delta=\delta_{\rm c}^+(L)$ in \eqref{ct-half} and set $\theta=\delta/A$. By \eqref{ct-threshold},
\[
0<\theta<\min v\le1,\quad \max_{0\le a\le1} q_a'(a)=0 .
\]
For each $a$ let $r(y)=q_a(y)/P(y)$ and $J(y)=v(y)^2r'(y)$ for $y\le a$, where the dependence of $r$ and $J$ on $a$ is not indicated and primes denote derivatives in $y$ with $a$ fixed.
\begin{lemma}\label{lem:energy}
	For $\delta=\delta_{\rm c}^+(L)$,
	\begin{equation}\label{eq:period-slope}
		\max_{0\le a\le1}\{\theta v'(a)+J(a)\}=0 .
	\end{equation}%
	Moreover,
	\begin{equation}\label{eq:period-energy}
		J'=\frac AD v^3r(r-1),\quad
		\frac DA J(a)^2=2\int_{-\infty}^a v^5 r(r-1)r'\,dy .
	\end{equation}
	In particular, $J(a)<0$ and
	\begin{equation}\label{eq:period-bounds}
	(\min v)^5\frac{(1-r(a))^2(1+2r(a))}{3}
	\le\frac DA J(a)^2\le
	(\max v)^5\frac{(1-r(a))^2(1+2r(a))}{3}.
	\end{equation}\par%
\end{lemma}
\begin{proof}
    Differentiating $q_a=Avr$ in $y$ and using $v(a)r(a)=\theta$ give
    \[
      \frac{v(a)}{A}q_a'(a)=v(a)v'(a)r(a)+v(a)^2r'(a)=\theta v'(a)+J(a).
    \]
    Since $q_a'(a)\le0$ for every $a$, with equality for some $a$, this proves \eqref{eq:period-slope}. As $r(a)=\theta/v(a)<1$, Step~1 of the proof of Lemma~\ref{lem:density} gives $r'<0$ and $J(y)\to0$ as $y\to-\infty$. Substituting $P=Av$ and $P^2r'=A^2J$ into \eqref{eq:ratio-flux} and \eqref{eq:ratio-energy} gives \eqref{eq:period-energy}. Since $r(r-1)r'>0$, \eqref{eq:period-bounds} follows by replacing $v^5$ in \eqref{eq:period-energy} by its minimum and maximum and using \eqref{eq:ratio-integral}.
\end{proof}

\begin{proof}[Proof of Theorem~\ref{intro:short}(i) and (ii)]
	By Lemma~\ref{lem:equilibrium}, $\bar m\ge0$ implies $\lambda_L>0$ for every $L>0$. Fix $M$ and $d$, and let $L\downarrow0$. All the estimates below are uniform in $0\le a\le1$. By \eqref{fd-normalized}, $v=1+O(L^2)$, so $r(a)=\theta/v(a)=\theta+O(L^2)$. Since $D=d/L^2$, $J(a)<0$ and the function $t\mapsto(1-t)\sqrt{(1+2t)/3}$ has bounded derivative on $[0,1]$, \eqref{eq:period-bounds} gives
	\[
	J(a)=-L\sqrt{\frac Ad}\left[(1-\theta)\sqrt{\frac{1+2\theta}3}+O(L^2)\right].
	\]
	Since $v'=(L^2/d)\chi'+O(L^4)$ by \eqref{fd-normalized}, it follows that
	\[
	\theta v'(a)+J(a)=\frac{L^2}d\theta\chi'(a)
	-L\sqrt{\frac Ad}\,(1-\theta)\sqrt{\frac{1+2\theta}3}+O(L^4+L^3\sqrt A).
	\]
	Only $\chi'(a)$ depends on $a$ in the two leading terms. Taking the maximum over $a$, using \eqref{eq:period-slope} and $A_+=\max\chi'$, and dividing by $L/\sqrt d$ yield
	\begin{equation}\label{eq:period-short}
		\sqrt A\,(1-\theta)\sqrt{\frac{1+2\theta}3}
		=\frac{L}{\sqrt d}\,\theta A_+ + O(L^3+L^2\sqrt A).
	\end{equation}\par%

	\par\smallskip\noindent\textit{Case 1.}\enspace Suppose $\bar m>0$.
	Since $A=\bar m+O(L^2)$ and $0<\theta<1$, \eqref{eq:period-short} first gives $1-\theta=O(L)$, and then $\sqrt{(1+2\theta)/3}=1+O(L)$ yields
	\[
	1-\theta=\frac{A_+}{\sqrt{\bar md}}L+O(L^2),\quad
	\delta_{\rm c}^+(L)=A\theta=\bar m-\sqrt{\frac{\bar m}d}\,A_+L+O(L^2)\quad\text{as } L\downarrow0.
	\]\par%

	\par\smallskip\noindent\textit{Case 2.}\enspace Suppose $\bar m=0$.
	Since $M$ is nonconstant, $K>0$ and $\sqrt A=\sqrt{K/d}\,L+O(L^3)$ as $L\downarrow0$. Multiplying \eqref{eq:period-short} by $K\sqrt d/L$ gives
	\[
	A_+ K\theta-(K-K\theta)\sqrt{\frac{2K\theta+K}3}=O(L^2)\quad\text{as } L\downarrow0.
	\]%
    For $s>0$, the function $t\mapsto st-(K-t)\sqrt{(2t+K)/3}$ is negative at $0$ and positive at $K$, and its derivative $s+3t/\sqrt{3(2t+K)}$ is at least $s$ on $[0,K]$. Hence it has a unique zero $b(s)\in(0,K)$, and $b(s)$ is strictly decreasing in $s$ since the function is strictly increasing in $s$ for each $t>0$. With $s=A_+$, the mean value theorem between $K\theta$ and $b(A_+)$ gives $K\theta=b(A_+)+O(L^2)$ and
	\[
	\delta_{\rm c}^+(L)=A\theta=b(A_+)\frac{L^2}d+O(L^4)\quad\text{as } L\downarrow0.
	\]%
	Replacing $M(y)$ by $M(-y)$ replaces $\chi'(y)$ by $-\chi'(-y)$ and leaves $K$ unchanged, which proves the formulas for $\delta_{\rm c}^-(L)$ in \eqref{fd-critical-small} and \eqref{fd-zero-sharp}.
\end{proof}

The next two examples show how $A_+>A_-$ can lead to spreading in only one direction.

\begin{example}[A strictly positive intrinsic growth rate]\label{ex:positive}
	Take
	\[
	M(y)=\frac34+\frac{2\sin(2\pi y)+\sin(4\pi y)}{6\sqrt3}.
	\]
	Since
	\[
	[2\sin(2\pi y)+\sin(4\pi y)]'
	=4\pi(2\cos(2\pi y)-1)(\cos(2\pi y)+1)
	\]%
	and $2\sin(2\pi y)+\sin(4\pi y)=2\sin(2\pi y)(1+\cos(2\pi y))$, the maximum of the odd function $2\sin(2\pi y)+\sin(4\pi y)$ is $3\sqrt3/2$, attained at $y=1/6$, and its minimum is $-3\sqrt3/2$. Thus $\bar m=3/4$, $\min M=1/2$ and $\max M=1$. Integrating $-\chi''=M-3/4$ gives
	\[
	\chi'(y)=\frac{\cos(2\pi y)+\tfrac14\cos(4\pi y)}{6\sqrt3\pi},\quad
	A_+=\frac{5}{24\sqrt3\pi},\quad A_-=\frac{1}{8\sqrt3\pi},
	\]
	since $\cos(2\pi y)+\tfrac14\cos(4\pi y)=\tfrac12(1+\cos(2\pi y))^2-3/4$ has maximum $5/4$ and minimum $-3/4$. Fix $d>0$. For $\delta<3/4$ close to $3/4$, choose $L=12\pi\sqrt d\,(3/4-\delta)$. Then \eqref{fd-critical-small} gives, as $\delta\uparrow3/4$,
	\[
	\begin{aligned}
		\delta-\delta_{\rm c}^+(L)&=\frac14(3/4-\delta)+O((3/4-\delta)^2),\\
		\delta_{\rm c}^-(L)-\delta&=\frac14(3/4-\delta)+O((3/4-\delta)^2).
	\end{aligned}
	\]
	Hence $\delta_{\rm c}^+(L)<\delta<\delta_{\rm c}^-(L)$ if $3/4-\delta>0$ is sufficiently small. By Lemma~\ref{lem:blocking} and Theorem~\ref{intro:threshold}, every solution of \eqref{eq-model} satisfies $\sup_{t\ge0}h(t)<\infty$, and every spreading solution spreads only to the left, while Theorem~\ref{thm:finite-spread} gives initial data for which $\liminf_{t\to\infty}(-g(t))/t>0$. Here $M>0$ everywhere, although $M-\delta$ changes sign.
\end{example}

\begin{example}[Zero mean]\label{ex:zeromean}
	For $0<\beta<1/4$ let $M(y)=C[\sin(2\pi y)+2\beta\sin(4\pi y)]$, with $C>0$ chosen so that $\max M=1$. Since $M$ is odd, $\min M=-1$ and $\bar m=0$. Moreover,
	\[
	\chi'(y)=\frac{C}{2\pi}[\cos(2\pi y)+\beta\cos(4\pi y)],\quad
	A_+=\frac{C(1+\beta)}{2\pi},\quad A_-=\frac{C(1-\beta)}{2\pi},
	\]
	since $\cos(2\pi y)+\beta\cos(4\pi y)=t+\beta(2t^2-1)$ with $t=\cos(2\pi y)$, and $t+\beta(2t^2-1)$ is strictly increasing for $-1\le t\le1$. As $A_+>A_-$ and $b(s)$ is strictly decreasing by Theorem~\ref{intro:short}(ii), there is $b_0$ with $b(A_+)<b_0<b(A_-)$. By \eqref{fd-zero-sharp}, for all sufficiently small $L>0$ the choice $\delta=b_0L^2/d$ gives
	\begin{equation}\label{fd-one-sided-example}
		\delta_{\rm c}^+(L)<\delta<\delta_{\rm c}^-(L).
	\end{equation}
	Equivalently, \eqref{fd-one-sided-example} holds for any given sufficiently small $\delta>0$ with $L=\sqrt{d\delta/b_0}$. As in Example~\ref{ex:positive}, it follows that $\sup_{t\ge0}h(t)<\infty$ for every solution and $\liminf_{t\to\infty}(-g(t))/t>0$ for some initial data. Replacing $M(y)$ by $M(-y)$ interchanges the two directions.
\end{example}

\subsection{\texorpdfstring{The sets $\mathcal L_{\pm}$ and the case $\bar m<0$}{The sets of periods and the case of negative mean}}\label{sub:sets}
\begin{proof}[Proof of Theorem~\ref{intro:periods}]
\textit{(1)}\enspace If $\min M\ge\delta$, then $\lambda_L\ge\bar m\ge\delta>0$ for every $L>0$ by \eqref{fd-ray}. Since $M$ is nonconstant, Theorem~\ref{intro:threshold}(iii) gives $\delta_{\rm c}^{\pm}(L)>\min M\ge\delta$ and hence $\mathcal L_+=\mathcal L_-=(0,\infty)$.

    \par\smallskip\noindent\textit{(2)}\enspace Suppose that $\min M<\delta$ and $\delta$ is a regular value of $M$. We first prove (iii), then (ii), and finally (i).

    \par\smallskip\noindent
	\textit{Step 1.}\enspace Proof of (iii). For $\lambda_L>0$, let $E_s'(s)$ be the derivative of $E_s(y)$ in \eqref{ct-shape} with respect to $y$ at $y=s$. Multiplying \eqref{ct-slope} by an integrating factor gives
	\[
	\frac{d}{da}\big[\omega(a)F(a,L,\delta)\big]=\omega(a)(M(a)-\delta),\quad
	\omega(a)=\exp\!\left(\int_0^a E_s'(s)\,ds\right).
	\]%
	Since $\delta$ is a regular value, $M-\delta$ has only finitely many zeros in one period. If $b_1<b_2$ are two consecutive zeros in $\mathbb R$ with $M'>0$, then $\omega(a)F(a,L,\delta)$ first increases and then decreases in $a$ on $[b_1,b_2]$, and hence its minimum on $[b_1,b_2]$ is attained at $b_1$ or $b_2$. As $\omega>0$ and $F$ is periodic in $a$, \eqref{intro:regular} follows from the criterion $\min_a F(a,L,\delta)>0$, even though $\omega$ need not be periodic.

	\par\smallskip\noindent\textit{Step 2.}\enspace Proof of (ii) and the location of the boundary points of $\mathcal L_+$ in $(0,\infty)$. Put $L_{\min}=0$ if $\bar m\ge0$ and $L_{\min}=L_{\rm c}$ if $\bar m<0$, so that $\lambda_L>0$ if and only if $L>L_{\min}$. We claim that
	\begin{equation}\label{eq:threshold-limits}
		\lim_{L\downarrow L_{\min}}\delta_{\rm c}^{\pm}(L)=\max\{0,\bar m\},
		\quad
		\lim_{L\to\infty}\delta_{\rm c}^{\pm}(L)=\max\{0,\min M\}.
	\end{equation}
	For $\bar m\ge0$ the first limit follows from Theorem~\ref{intro:short}(i) and (ii). For $\bar m<0$, the bounds $0<P\le1$ and the equation $DP''=P(P-M)$ show that every sequence $L_j\downarrow L_{\rm c}$ has a subsequence along which $P_{L_j}(L_j\,\cdot)$ converges in $C^1([0,1])$ to a nonnegative periodic solution at $L=L_{\rm c}$. If the limit were not identically zero, it would be positive by uniqueness for the initial value problem, contrary to Lemma~\ref{lem:equilibrium} since $\lambda_{L_{\rm c}}=0$. Thus $P\to0$ uniformly as $L\downarrow L_{\rm c}$. The bounds
	\[
	\max\{0,\min M\}<\delta_{\rm c}^{\pm}(L)<\min P
	\]
	in Theorem~\ref{intro:threshold} now give the first limit in \eqref{eq:threshold-limits} for $\bar m<0$ and, together with \eqref{fd-large}, the second limit for all $\bar m$.

	Since $\delta>\max\{0,\min M\}$, all sufficiently large periods lie outside $\mathcal L_+$. For $L>L_{\min}$ sufficiently close to $L_{\min}$, \eqref{eq:threshold-limits} gives $\delta<\delta_{\rm c}^+(L)$ if $\bar m>\delta$ and $\delta>\delta_{\rm c}^+(L)$ if $\bar m<\delta$. In the remaining case $\bar m=\delta>0$, \eqref{fd-critical-small} gives
	\[
	\delta-\delta_{\rm c}^+(L)=\sqrt{\delta/d}\,A_+L+O(L^2)>0
	\]
	for all small $L>0$, since $A_+>0$. For $0<L\le L_{\min}$ spreading is impossible since $\lambda_L\le0$. The same argument applied to $M(-y)$ gives the corresponding conclusions for $\mathcal L_-$, which proves (ii). In particular, all positive boundary points of $\mathcal L_+$ lie in a compact subinterval of $(0,\infty)$ on which $\lambda_L>0$.

	\par\smallskip\noindent\textit{Step 3.}\enspace Proof of (i). Let $\mathcal L_+\ne\varnothing$ and choose $L_0\in\mathcal L_+$. For each of the finitely many $b$ in \eqref{intro:regular}, the function $L\mapsto F(b,L,\delta)$ is positive at $L_0$ and real analytic on $(L_{\min},\infty)$ by Lemma~\ref{lem:slope}, so it has only finitely many zeros in the compact interval in Step~2. By \eqref{intro:regular}, $\mathcal L_+$ is open and each of its positive boundary points is a zero of $L\mapsto F(b,L,\delta)$ for at least one of these $b$. Hence $\mathcal L_+$ is a finite union of bounded open intervals, and the assertion for $\mathcal L_-$ follows by replacing $M(y)$ by $M(-y)$.
\end{proof}

Neither limit in \eqref{eq:threshold-limits} requires $\delta$ to be a regular value of $M$. To prove the second part of Theorem~\ref{intro:short}(iii), we determine the leading terms of $\delta_{\rm c}^\pm(L)$ as $L\downarrow L_{\rm c}$. In this case $v=P/\langle P\rangle$ converges to a nonconstant eigenfunction, so the estimate $v=1+O(L^2)$ used for $\bar m\ge0$ is not available.

\begin{theorem}\label{thm:negative}
	Suppose $\bar m<0$. Let $L_{\rm c}$ be the unique zero of $\lambda_L$ and set $D_{\rm c}=d/L_{\rm c}^2$. Let $\phi$ be the positive $1$-periodic solution of $D_{\rm c}\phi''+M\phi=0$ with $\langle\phi\rangle=1$, and let $A=\int_0^1 P_L(Ly)\,dy$. As $L\downarrow L_{\rm c}$,
	\begin{equation}\label{fd-neg}
		\frac{\sqrt{D_{\rm c}}\,\delta_{\rm c}^{+}(L)}{A^{3/2}}\longrightarrow
		\frac{1}{\max\phi'}\sqrt{\frac{\langle\phi^3\rangle}{3\langle\phi^{-2}\rangle}},
		\quad
		\frac{\sqrt{D_{\rm c}}\,\delta_{\rm c}^{-}(L)}{A^{3/2}}\longrightarrow
		\frac{1}{-\min\phi'}\sqrt{\frac{\langle\phi^3\rangle}{3\langle\phi^{-2}\rangle}} .
	\end{equation}
	In particular, $\delta_{\rm c}^{\pm}(L)\sim C_\pm(L-L_{\rm c})^{3/2}$ as $L\downarrow L_{\rm c}$ for some $C_\pm>0$.
\end{theorem}
\begin{proof}
	\textit{Step 1.}\enspace Comparison of $A$ with $L-L_{\rm c}$. Throughout the proof $M$ and $d$ are fixed and $L\downarrow L_{\rm c}$, so $D\to D_{\rm c}$ and $A\to0$, since $P\to0$ uniformly by Step~2 in the proof of Theorem~\ref{intro:periods}(2). Recall that $v=P/A$ and
	\[
	 -Dv''=(M-P)v,\qquad \langle v\rangle=1,\qquad v>0 .
	\]
	Hence $\int_0^1|v''|\,dy\le(\|M\|_\infty+1)/D$. By periodicity, $\|v'\|_\infty\le\int_0^1|v''|\,dy$ and $\|v\|_\infty\le1+\|v'\|_\infty$, and the equation for $v$ then bounds $\|v''\|_\infty$ uniformly for $L$ near $L_{\rm c}$. Every limit of $v$ in $C^1([0,1])$ along a sequence $L_j\downarrow L_{\rm c}$ is therefore a nonnegative periodic solution of $D_{\rm c}\phi''+M\phi=0$ with mean one, which is positive by uniqueness for the initial value problem and hence equals $\phi$. Thus $v\to\phi$ in $C^1([0,1])$ as $L\downarrow L_{\rm c}$.

	Multiplying $Dv''+Mv=Av^2$ by $\phi$ and $D_{\rm c}\phi''+M\phi=0$ by $v$, subtracting and integrating by parts over one period give
	\[
	 A\langle v^2\phi\rangle
	 =D\langle v''\phi\rangle-D_{\rm c}\langle\phi''v\rangle
	 =(D_{\rm c}-D)\langle v'\phi'\rangle .
	\]
	Since $\phi$ is nonconstant, it follows that
	\[
	\frac A{L-L_{\rm c}}
	=\frac{d(L+L_{\rm c})}{L^2L_{\rm c}^2}
	  \frac{\langle v'\phi'\rangle}{\langle v^2\phi\rangle}
	\longrightarrow\frac{2d}{L_{\rm c}^3}
	\frac{\langle|\phi'|^2\rangle}{\langle\phi^3\rangle}>0
	\quad\text{as }L\downarrow L_{\rm c}.
	\]\par%

	\par\smallskip\noindent\textit{Step 2.}\enspace Estimates for $\theta$ and $r(a)$ at $\delta=\delta_{\rm c}^+(L)$. By \eqref{eq:period-bounds} and the monotonicity of $J$,
	\[
	\sup_{y\le a}|J(y)|=|J(a)|\le
	\sqrt{\frac{A}{3D}}\,\|v\|_\infty^{5/2}.
	\]
	At a point $a$ where $v'$ attains its maximum, \eqref{eq:period-slope} gives $\theta\max v'\le|J(a)|\le C\sqrt A$. Since $\max v'\to\max\phi'>0$ and $\min v\to\min\phi>0$ as $L\downarrow L_{\rm c}$, it follows that
	\[
	\theta=O(\sqrt A),\quad r(a)=\theta/v(a)=O(\sqrt A)
	\]
	uniformly for $0\le a\le1$ as $L\downarrow L_{\rm c}$.

	\par\smallskip\noindent\textit{Step 3.}\enspace To evaluate the integral in \eqref{eq:period-energy}, we replace $v^5r'=v^3J$ by a constant multiple of $r'=v^{-2}J$. Let $\kappa=\langle v^3\rangle/\langle v^{-2}\rangle$. Then
	\[
	\frac D{2A}J(a)^2
	=\kappa\int_{-\infty}^a r(r-1)r'\,dy
	+\int_{-\infty}^a(v^3-\kappa v^{-2})Jr(r-1)\,dy .
	\]
	By the choice of $\kappa$, the function $B(y)=\int_0^y[v(t)^3-\kappa v(t)^{-2}]\,dt$ is periodic, and $\|B\|_\infty$ is bounded as $L\downarrow L_{\rm c}$ since $v\to\phi>0$ uniformly. Since $J$ and $r$ are decreasing in $y$, $J(y)\to0$ as $y\to-\infty$ and $0<r<1$,
	\[
	\int_{-\infty}^a |(Jr(r-1))'|\,dy
	\le \frac14\int_{-\infty}^a |J'|\,dy
	+|J(a)|\int_{-\infty}^a |r'|\,dy
	\le \frac54 |J(a)|,
	\]
	and integration by parts gives
	\[
	\left|\int_{-\infty}^a B'Jr(r-1)\,dy\right|
	\le \|B\|_\infty\left(\tfrac14|J(a)|+\tfrac54|J(a)|\right)
	=O(\sqrt A).
	\]
    Together with $r(a)=O(\sqrt A)$ and \eqref{eq:ratio-integral} this yields, uniformly in $a$ as $L\downarrow L_{\rm c}$,
	\[
	\frac DA J(a)^2
	=\kappa\,\frac{(1-r(a))^2(1+2r(a))}3+O(\sqrt A)=\frac{\kappa}3+O(\sqrt A).
	\]
	Since $J(a)<0$ and $v\to\phi$ as $L\downarrow L_{\rm c}$, this gives, uniformly in $a$,
	\[
	\sqrt{D/A}\,J(a)=-\sqrt{\frac{\langle\phi^3\rangle}{3\langle\phi^{-2}\rangle}}+o(1).
	\]
	Multiplying \eqref{eq:period-slope} by $\sqrt{D/A}$ and using $\theta=\delta_{\rm c}^+(L)/A$ yields
	\[
	\frac{\sqrt D\,\delta_{\rm c}^+(L)}{A^{3/2}}\max v'
	=\sqrt{\frac{\langle\phi^3\rangle}{3\langle\phi^{-2}\rangle}}+o(1)\quad\text{as }L\downarrow L_{\rm c},
	\]%
	and the first limit in \eqref{fd-neg} follows since $D\to D_{\rm c}$ and $\max v'\to\max\phi'$. Replacing $M(y)$ by $M(-y)$ replaces $\phi(y)$ by $\phi(-y)$ and gives the second limit. By Step~1, $A/(L-L_{\rm c})$ has a finite positive limit as $L\downarrow L_{\rm c}$, which together with \eqref{fd-neg} gives $\delta_{\rm c}^{\pm}(L)\sim C_\pm(L-L_{\rm c})^{3/2}$ and completes the proof of Theorem~\ref{intro:short}(iii).
\end{proof}

\begin{example}[Negative mean]\label{ex:negmean}
	Let $\phi$ be as in Theorem~\ref{thm:negative}. By \eqref{fd-neg}, the constants $C_+$ and $C_-$ in Theorem~\ref{intro:short}(iii) satisfy
	\[
	\frac{C_+}{C_-}
	=\lim_{L\downarrow L_{\rm c}}\frac{\delta_{\rm c}^+(L)}{\delta_{\rm c}^-(L)}
	=\frac{-\min\phi'}{\max\phi'} .
	\]
	To give an example with $C_+<C_-$, take
	\[
	\phi(y)=1+\frac12\sin(2\pi y)+\frac1{16}\sin(4\pi y).
	\]
	Then $\phi>0$ and $\int_0^1\phi(y)\,dy=1$. Since $\phi''$ changes sign, $D_{\rm c}>0$ can be chosen so that
	\[
	M(y)=-D_{\rm c}\frac{\phi''(y)}{\phi(y)}\quad\text{satisfies}\quad \max M=1 .
	\]%
	By periodicity and integration by parts,
	\[
	\bar m=-D_{\rm c}\int_0^1\frac{\phi''(y)}{\phi(y)}\,dy
	=-D_{\rm c}\int_0^1\left(\frac{\phi'(y)}{\phi(y)}\right)^2\,dy<0 .
	\]
	Since $D_{\rm c}\phi''+M\phi=0$ and $\phi>0$, $\lambda_L$ vanishes at $L=\sqrt{d/D_{\rm c}}$, that is, $L_{\rm c}=\sqrt{d/D_{\rm c}}$. Moreover,
	\[
	\phi'(y)=\pi\left(\cos(2\pi y)+\frac14\cos(4\pi y)\right)
	=\pi\left[\frac12(1+\cos(2\pi y))^2-\frac34\right].
	\]
	Thus $\max\phi'=5\pi/4$ and $\min\phi'=-3\pi/4$, so $C_+/C_-=3/5$. Consequently, $\delta_{\rm c}^+(L)<\delta_{\rm c}^-(L)$ for $L>L_{\rm c}$ sufficiently close to $L_{\rm c}$.
\end{example}

\subsection{Spreading for a range of periods}\label{sub:interval}
This subsection concerns initial data, independent of $L$, for which spreading occurs for every $L$ in a given compact set. For this purpose, bounds for $P_L$ which are uniform in $L$ are needed.

\begin{lemma}\label{lem:uniform-equilibrium}
	Let $\mathcal K\subset(0,\infty)$ be a nonempty compact set such that $\lambda_L>0$ for every $L\in\mathcal K$. Then there are constants $p>0$ and $C>0$ such that $p\le P_L\le1$ and $\|P_L'\|_\infty\le C$ for all $L\in\mathcal K$.
\end{lemma}
\begin{proof}
	By Lemma~\ref{lem:equilibrium} and \eqref{eq:periodic}, $P_L\le1$ and $\|P_L''\|_\infty\le(1+\|M\|_\infty)/d$, and since $P_L'$ vanishes at some point of each period, $\|P_L'\|_\infty\le L\|P_L''\|_\infty$. For the lower bound, let $\phi$ be the positive $L$-periodic eigenfunction corresponding to $\lambda_L$. Multiplying \eqref{eq:periodic} by $\phi$ and integrating over one period give
	\[
	\lambda_L\int_0^LP_L\phi\,dx=\int_0^LP_L^2\phi\,dx\le\max P_L\int_0^LP_L\phi\,dx ,
	\]
	so $\max P_L\ge\lambda_L\ge\min_{\mathcal K}\lambda_L>0$. If the lower bound were false, there would be $L_j\in\mathcal K$ with $L_j\to L_\infty\in\mathcal K$ and $\min P_{L_j}\to0$ as $j\to\infty$. Along a subsequence, $P_{L_j}(L_j\,\cdot)$ would converge in $C^1([0,1])$ to a nonnegative periodic solution $V\not\equiv0$ of $(d/L_\infty^2)V''+V(M-V)=0$ with $\min V=0$, contradicting uniqueness for the initial value problem at a minimum point of $V$.
\end{proof}

\begin{lemma}\label{sw-seed}
	Let $\mathcal K$ be as in Lemma~\ref{lem:uniform-equilibrium}. There exist
	$\delta_*>0$, $R_*>0$ and $c>0$ such that for all $L\in\mathcal K$
	and $0<\delta<\delta_*$, every solution of \eqref{eq-model} with initial data satisfying \eqref{eq:initial},
	$[g_0,h_0]\supset[-R_*,R_*]$ and $u_0\ge1$ on $[-R_*,R_*]$ satisfies
	\begin{equation}\label{sw-linear}
		\liminf_{t\to\infty}\frac{h(t)}{t}\ge c,\quad
		\liminf_{t\to\infty}\frac{-g(t)}{t}\ge c .
	\end{equation}
	In particular, \eqref{sw-linear} holds for each $R\ge R_*$ with
	\begin{equation}\label{eq:seed-data}
		[g_0,h_0]=[-R-1,R+1],\quad
		u_0(x)=\delta+(1-\delta)\zeta(|x|-R),
	\end{equation}
	where $\zeta$ is any smooth function with values in $[0,1]$ equal
	to $1$ on $(-\infty,0]$ and to $0$ on $[1,\infty)$.
\end{lemma}

\begin{proof}
	Let $p$ and $C$ be as in Lemma~\ref{lem:uniform-equilibrium}. The constants $k,\nu,\delta_*,R_*$ below are independent of $L\in\mathcal K$ and $\delta\in(0,\delta_*)$.

	\textit{Step 1.}\enspace We construct a lower solution moving to the right and one moving to the left. Let $Y(x)=\int_0^xP_L(s)^{-2}\,ds$ as in \eqref{eq:Y}, so that $1\le Y'\le p^{-2}$. For $\nu>0$ and $k>0$ let
	\[
	W(t,x)=P_L(x)Q(Y(x)\mp\nu t),\quad
	Q(z)=\begin{cases}\frac14(1+\cos(kz)),&|z|\le\pi/k,\\0,&|z|>\pi/k,\end{cases}
	\]
	where the sign $-$ is used to estimate $h(t)$ and the sign $+$ to estimate $g(t)$. By \eqref{eq:Y}, the terms containing $Q'$ in $W_{xx}$ cancel. Since $Q''=k^2(1/4-Q)$ wherever $Q>0$, $|Q'|\le k/4$ and $Q\le1/2$, it follows that, wherever $W>0$,
	\begin{equation}\label{sw-resid}
		\begin{aligned}
			\frac{dW_{xx}+W(m_L-W)-W_t}{P_L}
			&=d(Y')^2Q''\pm\nu Q'+P_LQ(1-Q)\\
			&\ge \frac{dk^2-\nu k}{4}
			+\bigg(\frac p2-\frac{dk^2}{p^4}\bigg)Q
			\ge\frac{dk^2}8 ,
		\end{aligned}
	\end{equation}
	if $k$ and $\nu$ are chosen such that $dk^2\le p^5/2$ and $\nu\le dk/2$.

	\par\smallskip\noindent\textit{Step 2.}\enspace We show that for each $t$ the equation $W(t,x)=\delta$ has exactly two roots $b_-(t)<b_+(t)$, and that
	\begin{equation}\label{sw-boundary}
	b_-' >-\frac d\delta W_x(t,b_-),\quad
	b_+' <-\frac d\delta W_x(t,b_+).
	\end{equation}
	At a point where $W=\delta$, we have $Q=\delta/P_L$ and hence
	\[
	W_x=\delta\frac{P_L'}{P_L}+P_LY'Q',\quad
	P_L|Q'|=k\sqrt{\delta(P_L/2-\delta)} .
	\]
	Choose $0<\delta_*<p/4$ so small that for $0<\delta<\delta_*$,
	\[
	\frac{\delta C}p\le\frac{k\sqrt{p\delta}}4 ,\quad
	\frac{dk\sqrt p}{4\sqrt\delta}>2\nu .
	\]
	Then $P_LY'|Q'|\ge k\sqrt{p\delta}/2$, and therefore $W_x$ has the sign of $Q'$ and $|W_x|\ge P_LY'|Q'|/2\ge k\sqrt{p\delta}/4$. At the point where $Y(x)=\pm\nu t$, $W=P_L/2>\delta$, while $W$ vanishes outside a bounded interval. Since $W_x>0$ at every root of $W=\delta$ to the left of this point and $W_x<0$ at every root to the right, there is exactly one root on each side. Differentiating $W(t,b_\pm(t))=\delta$ in $t$ gives
	\[
	|b_\pm'|=\left|\frac{\nu P_L Q'}{W_x}\right|\le2\nu
	<\frac{dk\sqrt p}{4\sqrt\delta}\le\frac d\delta|W_x(t,b_\pm)| ,
	\]
	which implies \eqref{sw-boundary}.

	\par\smallskip\noindent\textit{Step 3.}\enspace We complete the proof by comparing $[b_-(t),b_+(t)]$ with $[g(t),h(t)]$.
	Choose $R_*>\pi/k$. Since $Y'\ge1$, $W(0,\cdot)$ vanishes outside $(-R_*,R_*)$, and $u_0\ge1>W(0,\cdot)$ on $[-R_*,R_*]$.
	As long as $g<b_-<b_+<h$, the inequality $W\le\delta=u$ holds at $x=g(t)$ and $x=h(t)$, and \eqref{sw-resid} and the comparison principle on the set where $W>0$ give $u\ge W$ for $g(t)\le x\le h(t)$. If $h=b_+$ for the first time at some $t$, then \eqref{sw-boundary} gives
	\[
	h'(t)=-\frac d\delta u_x(t,h(t))\ge-\frac d\delta W_x(t,b_+(t))>b_+'(t) ,
	\]
	contrary to $(h-b_+)'(t)\le0$. Similarly, $g$ cannot reach $b_-$. Hence $g(t)<b_-(t)<b_+(t)<h(t)$ for all $t\ge0$.

	Finally, let $\kappa=L^{-1}\int_0^LP_L^{-2}\,dx\in[1,p^{-2}]$. Then $Y(x)-\kappa x$ is periodic. For $W=P_L(x)Q(Y(x)-\nu t)$, the inequality $|Y(b_+(t))-\nu t|<\pi/k$ gives $h(t)>b_+(t)=\nu t/\kappa+O(1)$ as $t\to\infty$, while for $W=P_L(x)Q(Y(x)+\nu t)$, the inequality $|Y(b_-(t))+\nu t|<\pi/k$ gives $g(t)<b_-(t)=-\nu t/\kappa+O(1)$. This proves \eqref{sw-linear} with $c=\nu p^2$.
\end{proof}

\begin{proof}[Proof of Theorem~\ref{intro:examples}]
	\textit{(i)}\enspace Suppose $\bar m=0$. Since $\max M=1$, $M$ is nonconstant, and Lemma~\ref{lem:equilibrium} gives $\lambda_L>\bar m=0$ for every $L>0$. Lemma~\ref{sw-seed} can therefore be applied with $\mathcal K=[L_1,L_2]$. For each $0<\delta<\delta_*$ and $R\ge R_*$, the initial data in \eqref{eq:seed-data} are independent of $L$, and \eqref{sw-linear} gives spreading in both directions for every $L\in[L_1,L_2]$.

	Since $\bar m=0$ and $\min M<0$, \eqref{eq:threshold-limits} gives $\delta_{\rm c}^{\pm}(L)\to0$ both as $L\downarrow0$ and as $L\to\infty$. For the same $\delta$, there are therefore $L_3\in(0,L_1)$ and $L_4>L_2$ such that $\delta>\max\{\delta_{\rm c}^+(L),\delta_{\rm c}^-(L)\}$ if $L<L_3$ or $L>L_4$. By Theorems~\ref{intro:bounded-limits} and~\ref{intro:threshold}(iii), $g(t)$ and $h(t)$ then remain bounded for every solution.

	\par\smallskip\noindent\textit{(ii)}\enspace Let $M(y)=\cos(2\pi y)$, so that $\{x\in[-L/2,L/2]:m_L(x)\ge\delta\}=[-r,r]$.

	\par\smallskip\noindent\textit{(a)}\enspace We first prove that $g'(t)<0<h'(t)$ for all $t>0$. Since $R_0=\delta(m_L-\delta)>0$ in $(-r,r)$, Lemma~\ref{lem:initial-residual} gives $u_t(t,x)>0$ for $t>0$ and $g(t)<x<h(t)$, and $u(t,x)\ge u(0,x)=\delta$ for every $x$. Thus $g'\le0\le h'$. Suppose that $h'(t)=0$ at some $t>0$. Then $h'$ has a minimum at $t$, so $h''(t)=0$. On the other hand, $u_t(t,h(t))=0$ by \eqref{fi-ut}, and the boundary point lemma applied to $u_t$ gives $u_{tx}(t,h(t))<0$. Hence
	\[
	h''(t)=-\frac d\delta\big[u_{tx}(t,h(t))+h'(t)u_{xx}(t,h(t))\big]>0 ,
	\]
	a contradiction. Therefore $h'(t)>0$, and by symmetry $g'(t)=-h'(t)<0$ for all $t>0$.

	The bounds for $h(t)$ from above and $g(t)$ from below follow from a stationary upper solution on $[-5L/8,5L/8]$. Let $\lambda$ be the principal
	Neumann eigenvalue on $[0,5L/8]$ and $\phi$ the corresponding eigenfunction, so that
	\[
	d\phi''=(\lambda-m_L)\phi,\quad
	\phi'(0)=\phi'(5L/8)=0,\quad 0<\phi\le\max\phi=1.
	\]
	Integration gives $\lambda=\int_0^{5L/8}m_L\phi\,dx/\int_0^{5L/8}\phi\,dx$,
	so $|\lambda|\le1$ and $|\phi''|\le2/d$. Integrating twice from a maximum point of $\phi$ gives $0\le1-\phi\le 25L^2/(64d)$, and hence, as $L\downarrow0$ with $d$ fixed,
	\[
	\lambda=\frac85\int_0^{5/8} M(y)\,dy+O(L^2)
	=-\frac{2\sqrt2}{5\pi}+O(L^2).
	\]
	For all sufficiently small $L$ this gives $m_L(5L/8)=-\sqrt2/2<\lambda<0$.
	Since $m_L$ decreases on $[0,L/2]$ and then increases to $m_L(5L/8)$ on $[L/2,5L/8]$,
	$\phi''$ changes sign exactly once in $(0,5L/8)$, from negative to positive, and
	the two Neumann conditions imply $\phi'<0$ in $(0,5L/8)$.
	Thus $V(x)=\delta\phi(|x|)/\phi(5L/8)$ satisfies
	\[
	V\ge\delta,\quad V(\pm 5L/8)=\delta,\quad V'(\pm 5L/8)=0,\quad
	dV''+V(m_L-V)=V(\lambda-V)<0.
	\]
	Since $r<5L/8$, comparison gives $u<V$ in $(g(t),h(t))$ as long as $h(t)<5L/8$. If $h$ reached $5L/8$ at some time $t$, the boundary point lemma would give $u_x(t,5L/8)>V'(5L/8)=0$, contradicting $h'(t)>0$.
	By symmetry, $-5L/8<g(t)<-r<r<h(t)<5L/8$ for all $t>0$, and
	Theorem~\ref{intro:bounded-limits} gives transition. The limiting density is not constant, since a constant solution of \eqref{intro:stationary-interval} would require $m_L\equiv\delta$ on $[-r,r]$.

	\par\smallskip\noindent\textit{(b)}\enspace Since $m_L(x+L/2)=-m_L(x)\le-\delta<\delta$ for $|x|\le r$,
    Proposition~\ref{crit:vanishing} with $T=0$ gives vanishing, and by symmetry about $L/2$, $g(t)+h(t)=L$ for all $t>0$, so $g_\infty=h_\infty=L/2$. Since $m_L(L/2)=-1$, \eqref{eq:strict-vanishing-rate} gives $h(t)-g(t)\sim C_*e^{-(1+\delta)t}$ as $t\to\infty$ for some $C_*>0$.

	\par\smallskip\noindent\textit{(c)}\enspace Since $\lambda_L>\bar m=0$, Lemma~\ref{lem:density} shows that $\delta_{\rm c}^\pm(L)>0$ for the given $L$, and hence $\delta<\min\{\delta_{\rm c}^+(L),\delta_{\rm c}^-(L)\}$ for all sufficiently small $\delta>0$. For $u_0\equiv\delta$, Theorem~\ref{crit:width} with $c=\delta$ gives spreading whenever $h_0-g_0\ge R(\delta)$, independently of the location of $[g_0,h_0]$, and spreading occurs in both directions by \eqref{eq:directions}.
\end{proof}

The following corollary shows that the conclusion of Theorem~\ref{intro:examples}(i) can also hold for positive and for negative values of $\bar m$, with the same initial data and the same ranges of $L$ for all the functions $M_\rho$ below.

\begin{corollary}\label{cor:bothmeans}
	Let $M_0$ be smooth and $1$-periodic, with mean zero, minimum $-1$ and maximum $1$. Set
	\[
	M_\rho(y)=M_0(y)+\rho\big(1-M_0(y)^2\big),\quad |\rho|<1/2 .
	\]
	For any compact interval $\mathcal K\subset(0,\infty)$ and every sufficiently small $\delta>0$, there are $\rho_0>0$, $0<L_1<\min\mathcal K\le\max\mathcal K<L_2$, and initial data $(g_0,h_0,u_0)$ independent of $\rho$ and $L$ for which spreading occurs in both directions for all $|\rho|\le\rho_0$ and $L\in\mathcal K$. For $|\rho|\le\rho_0$ and $L\in(0,L_1)\cup(L_2,\infty)$, $g(t)$ and $h(t)$ remain bounded for all initial data satisfying \eqref{eq:initial}.
\end{corollary}

\begin{proof}
	The map $s\mapsto s+\rho(1-s^2)$ is strictly increasing on $[-1,1]$ and leaves $-1$ and $1$ fixed. Thus $M_\rho$ and $M_0$ have the same minimum, maximum and periods. The mean of $M_\rho$ is $\rho\int_0^1(1-M_0(y)^2)\,dy$, which has the sign of $\rho$ since $M_0^2\not\equiv1$.

    Let $P_L$ be the positive $L$-periodic solution of \eqref{eq:periodic} for $M_0$, and for $L\in\mathcal K$ let $W=P_L(x)Q(Y(x)\mp\nu t)$ be the two lower solutions in the proof of Lemma~\ref{sw-seed} for $M_0$. By \eqref{sw-resid}, wherever $W>0$,
	\[
	\frac{dW_{xx}+W(M_\rho(x/L)-W)-W_t}{P_L}
	\ge\frac{dk^2}{8}+\rho Q\big[1-M_0(x/L)^2\big]
	\ge\frac{dk^2}{8}-\frac{|\rho|}{2}.
	\]%
	Choose $0<\rho_0<1/2$ so small that the last expression is positive
	for $|\rho|\le\rho_0$ and $0<\int_0^1 M_{\rho_0}(y)\,dy<\delta$.
	Since $W$ does not depend on $\rho$, \eqref{sw-boundary} remains valid. Thus the initial data in \eqref{eq:seed-data} with $R\ge R_*$ give spreading in both directions for
	all $L\in\mathcal K$ and $|\rho|\le\rho_0$.

	Write $P_L^{\rho}$ for the positive $L$-periodic solution of \eqref{eq:periodic} for $M_\rho$
	when it exists. Since $M_{\rho_0}$ has positive mean and minimum $-1$,
	$P_L^{\rho_0}$ exists for all $L>0$, and \eqref{fd-small} and
	\eqref{fd-large} give
	\[
	\lim_{L\downarrow0}\min P_L^{\rho_0}=\int_0^1 M_{\rho_0}(y)\,dy<\delta,
	\quad \lim_{L\to\infty}\min P_L^{\rho_0}=0.
	\]
	Choose $L_1<\min\mathcal K$ and $L_2>\max\mathcal K$ such that $\min P_L^{\rho_0}<\delta$
	for $L<L_1$ and $L>L_2$. If $P_L^{\rho}$ exists for some $|\rho|\le\rho_0$, then
	$P_L^\rho\le P_L^{\rho_0}$. Indeed, if $r=\max(P_L^\rho/P_L^{\rho_0})>1$, then, since $M_{\rho_0}\ge M_\rho$, it would follow that, at a point $x$ where $P_L^\rho=rP_L^{\rho_0}$,
	\[
	0\ge d(P_L^\rho-rP_L^{\rho_0})''
	=P_L^\rho\big[(r-1)P_L^{\rho_0}+M_{\rho_0}(x/L)-M_\rho(x/L)\big]>0 .
	\]
	Consequently, for $L<L_1$ and $L>L_2$, either $P_L^\rho$ does not
	exist, which means $\lambda_L\le0$ for $M_\rho$ by Lemma~\ref{lem:equilibrium}, or $\min P_L^\rho<\delta$. Spreading is excluded in both cases by Theorem~\ref{intro:threshold}(iii), and $g(t)$ and $h(t)$ remain bounded by Theorem~\ref{intro:bounded-limits}.
\end{proof}

\subsection{Changes in the long-time behavior for fixed initial data}\label{sub:fixed}
\begin{proof}[Proof of Theorem~\ref{intro:given-data}]
    \textit{(i)}\enspace Suppose that $m_L\ge\delta$ on $\mathbb R$ and $m_L>\delta$ on $[g_0,h_0]$. The set $[g_0,h_0]\setminus[g(t),h(t)]$ has length at most $(g(t)-g_0)_++(h_0-h(t))_+$, and hence \eqref{eq:inward} with $s=0$ gives
	\[
	|[g_0,h_0]\cap[g(t),h(t)]|
	\ge h_0-g_0-\int_0^t\big[(g'(s))_++(h'(s))_-\big]\,ds
	\ge\int_{g_0}^{h_0}\min\{1,u_0/\delta\}\,dx>0 .
	\]
    If transition occurred, letting $t\to\infty$ would give $|[g_0,h_0]\cap[g_\infty,h_\infty]|>0$, whereas Theorem~\ref{thm:neutral} requires $m_L\equiv\delta$ on $[g_\infty,h_\infty]$. Therefore spreading occurs in both directions by Theorem~\ref{thm:neutral}.
\par\smallskip\noindent\textit{(ii) and (iii)}\enspace In both cases $m_L\le\delta$ on an open interval containing $[a,b]$, where in (iii) this follows from the continuity of $m_L$. By \eqref{intro:ab},
	\[
	\delta(g_0-a)=\delta(b-h_0)=\int_{g_0}^{h_0}(u_0(x)-\delta)_+\,dx .
	\]
    As long as $[g(t),h(t)]$ stays in this open interval, \eqref{eq:outward-local} with $s=0$ gives
	\begin{equation}\label{eq:outward}
		\int_{g(t)}^{h(t)}(u(t,x)-\delta)_+\,dx+
		\delta\int_0^t\big[(g'(s))_-+(h'(s))_+\big]\,ds\le\delta(g_0-a) ,
	\end{equation}
	so $g_0-g(t)\le g_0-a$ and $h(t)-h_0\le b-h_0$, that is, $[g(t),h(t)]\subset[a,b]$. Since $[a,b]$ is contained in the open interval, it follows that $[g(t),h(t)]\subset[a,b]$ for all $t\ge0$.

    In (ii), $m_L\equiv\delta$ on $[a,b]$, so \eqref{eq:inward} with $s=0$ gives
	\[
	h(t)-g(t)\ge h_0-g_0-\frac1\delta\int_{g_0}^{h_0}(\delta-u_0)_+\,dx
	=\int_{g_0}^{h_0}\min\{1,u_0/\delta\}\,dx>0 .
	\]
    Since both free boundaries remain in $[a,b]$, Theorem~\ref{intro:bounded-limits} gives transition.

    In (iii), let $\beta=\max_{[a,b]}m_L<\delta$ and let $w$ be the solution of $w'=w(\beta-w)$ with $w(0)=\max_{[g_0,h_0]}u_0\ge\delta$. As long as $w\ge\delta$, comparison gives $u\le w$, and $w'\le-\delta(\delta-\beta)$, so $w(T)=\delta$ at some finite $T\ge0$. Since $u(T,\cdot)\le\delta$ and $\max_{[g(T),h(T)]}m_L\le\beta<\delta$, Proposition~\ref{crit:vanishing} gives vanishing.
\end{proof}

To prove Theorem~\ref{intro:small-large}, we compare \eqref{eq-model} for small and for large $L$ with the problem in which $m_L$ is replaced by the constants $\bar m$ and $M(0)$, respectively. Lemma~\ref{lem:basic-bounds} and its proof remain valid if $m_L$ is replaced by a constant $\mu\le1$. Let $\delta<\mu\le1$ and let $(u,g,h)$ be the solution of \eqref{eq-model} with $m_L$ replaced by $\mu$. Then $u/\mu$, $g$ and $h$, as functions of $\mu t$ and $x$, form a solution of \eqref{eq-model} with $m_L\equiv1$ and with $d$ and $\delta$ replaced by $d/\mu$ and $\delta/\mu<1$. Hence Theorems~\ref{intro:bounded-limits} and~\ref{intro:threshold}(iii) with $M\equiv1$ give, as $t\to\infty$,
\begin{equation}\label{eq:constant-rate}
	g(t)\to-\infty,\quad h(t)\to+\infty,\quad
	u(t,x)\to\mu\ \text{ locally uniformly for }x\in\mathbb R .
\end{equation}

\begin{lemma}\label{lem:finite-time-L}
	Fix $M$, $d$, $\delta$ and initial data satisfying \eqref{eq:initial}. Denote the solution of \eqref{eq-model} by $(u_L,g_L,h_L)$, with $u_L(t,\cdot)$ extended by $\delta$ outside $[g_L(t),h_L(t)]$. Then for each $T>0$, as $L\to L_*\in(0,\infty)$,
	\begin{equation}\label{eq:finite-time-L}
	g_L(T)\to g_{L_*}(T),\quad h_L(T)\to h_{L_*}(T),\quad
	u_L(T,\cdot)\to u_{L_*}(T,\cdot)\ \text{uniformly on }\mathbb R .
	\end{equation}
	Moreover, \eqref{eq:finite-time-L} remains true as $L\downarrow0$ and as $L\to\infty$ if $(u_{L_*},g_{L_*},h_{L_*})$ is replaced by the solution of \eqref{eq-model} with $m_L$ replaced by $\bar m$ and by $M(0)$, respectively.
\end{lemma}

\begin{proof}
	Let $\ell_L=h_L-g_L$. For $0<t\le T$ and $0<y<1$, the function $v(t,y)=u_L(t,g_L(t)+\ell_L(t)y)$ satisfies
	\[
	\left\{\begin{aligned}
		&v_t=\frac d{\ell_L^2}v_{yy}+\frac{(1-y)g_L'+yh_L'}{\ell_L}v_y+v\big(m_L(g_L+\ell_Ly)-v\big),\quad v(t,0)=v(t,1)=\delta,\\
		&g_L'=-\frac{d}{\delta\ell_L}v_y(t,0),\quad h_L'=-\frac d{\delta\ell_L}v_y(t,1).
	\end{aligned}\right.
	\]
	By Lemma~\ref{lem:basic-bounds} and \eqref{eq:finite-time-bound}, $v$, $v_y$, $g_L'$, $h_L'$, $\ell_L$ and $1/\ell_L$ are bounded on $[0,T]$ uniformly in $L>0$. The parabolic $L^p$ estimates~\cite{LSU,Lieberman} then bound $v$ in $W^{1,2}_p((0,T)\times(0,1))$ for every $p>1$, and by the Sobolev embedding and the free boundary conditions $v$, $v_y$, $g_L'$ and $h_L'$ are bounded in a H\"older space, uniformly in $L>0$. Hence every sequence $L_j$ tending to $L_*$, to $0$ or to $\infty$ has a subsequence along which $v,v_y,g_L,h_L,g_L',h_L'$ converge uniformly, and $v_t$ and $v_{yy}$ converge weakly in $L^p((0,T)\times(0,1))$.

	It remains to find the limit of the reaction term. If $L_j\to L_*$ or $L_j\to\infty$, then $m_{L_j}$ converges locally uniformly to $m_{L_*}$ or to $M(0)$, respectively. For $0\le y_1<y_2\le1$, the periodicity of $M$ gives, uniformly for $0\le t\le T$,
	\[
	\int_{y_1}^{y_2}m_L(g_L+\ell_Ly)\,dy
	=\frac1{\ell_L}\int_{g_L+\ell_Ly_1}^{g_L+\ell_Ly_2}m_L(x)\,dx
	=\bar m(y_2-y_1)+O(L)\quad\text{as }L\downarrow0 ,
	\]
	and since $|m_L|\le\|M\|_\infty$, it follows that $m_L(g_L+\ell_Ly)$ converges to $\bar m$ weakly in $L^2((0,T)\times(0,1))$ if $L=L_j\downarrow0$. As $v$ converges uniformly, the limit gives in each case a solution of \eqref{eq-model} with the same initial data and with $m_L$ replaced by $m_{L_*}$, $M(0)$ or $\bar m$, respectively, where the first equation holds a.e.\ and hence, by the parabolic regularity theory, in the classical sense. By the uniqueness in Lemma~\ref{lem:basic-bounds} this is the solution stated in the lemma, and hence the convergence holds as $L\to L_*$, $L\downarrow0$ and $L\to\infty$.
\end{proof}

\begin{proof}[Proof of Theorem~\ref{intro:small-large}]
	\textit{(i), Step 1.}\enspace We show that no solution spreads for small $L$ if $\bar m\le\delta$. In this case $M$ is nonconstant since $\max M=1>\delta$. If $\bar m<0$, then \eqref{fd-small} gives $\lambda_L<0$ for small $L$. If $0\le\bar m<\delta$, then \eqref{fd-small} gives $\delta_{\rm c}^\pm(L)<\min P_L<\delta$ for small $L$, and if $\bar m=\delta$, then \eqref{fd-critical-small} gives $\delta_{\rm c}^\pm(L)<\delta$ for small $L$ since $A_\pm>0$. In all these cases Theorem~\ref{intro:threshold}(iii) shows that no solution spreads.

	\par\smallskip\noindent\textit{Step 2.}\enspace From now on let $\bar m>\delta$. We show that there is $\ell_*>0$ independent of $L$ such that, for all sufficiently small $L>0$, $\delta<\min\{\delta_{\rm c}^+(L),\delta_{\rm c}^-(L)\}$ and problem \eqref{intro:stationary-interval} with $(g_\infty,h_\infty)$ replaced by an interval of length at least $\ell_*$ has no positive solution. Here $M$ may be assumed to be nonconstant, since for $M\equiv1$ every solution spreads in both directions by Theorem~\ref{intro:threshold}(iii).

	Let $p=(\bar m+\delta)/2$ and, as in Subsection~\ref{sub:critical}, $D=d/L^2$ and $P(y)=P_L(Ly)$. By \eqref{fd-small}, $P\ge p$ and $\|P'\|_\infty\le CL^2$ for small $L$, where $C$ is independent of $L$. For $a\in\mathbb R$ let $q_a$ be the solution of \eqref{ct-half} and $r=q_a/P$. Since $r(a)=\delta/P(a)\le\delta/p<1$, Step~1 in the proof of Lemma~\ref{lem:density} gives $r'(a)<0$, and by \eqref{eq:ratio-energy} and \eqref{eq:ratio-integral},
	\[
	\frac d{L^2}\,[P(a)^2r'(a)]^2\ge\frac{p^5}3\Big(1-\frac\delta p\Big)^2 .
	\]
	Since $P\le1$, it follows that $P(a)r'(a)\le P(a)^2r'(a)\le-2c_1L$ with $c_1=p^{3/2}(p-\delta)/\sqrt{12d}$. Therefore, for small $L$ and all $a\in\mathbb R$,
	\[
	q_a'(a)=P'(a)r(a)+P(a)r'(a)\le CL^2-2c_1L\le-c_1L,\qquad
	F(a,L,\delta)=-\frac D\delta q_a'(a)\ge\frac{c_1DL}\delta .
	\]
	Lemma~\ref{lem:density} now gives $\delta<\delta_{\rm c}^+(L)$, and by \eqref{short:threshold-width} every interval on which \eqref{intro:stationary-interval} has a positive solution is shorter than $\ell_*:=1/(c_1\delta)$. The same argument with $M(y)$ replaced by $M(-y)$ gives $\delta<\delta_{\rm c}^-(L)$.

	\par\smallskip\noindent\textit{Step 3.}\enspace We show that spreading occurs in both directions for small $L$. Choose $\delta/p<\kappa<1$, and let $W(x)=\kappa P_L(x)\cos(\varepsilon Y(x))$ if $|\varepsilon Y(x)|\le\pi/2$ and $W(x)=0$ otherwise, where $Y$ is given by \eqref{eq:Y}. Since $p\le P_L\le1$, we have $|x|\le|Y(x)|\le p^{-2}|x|$ and, as in Step~1 of the proof of Theorem~\ref{crit:width},
	\[
	\frac{dW''+W(m_L-W)}W\ge p(1-\kappa)-d\varepsilon^2p^{-4}\quad\text{wherever }W>0 .
	\]
	Hence $\varepsilon>0$ can be chosen independently of $L$ such that, for all small $L$, \eqref{eq:W-lower} holds with $\gamma=p(1-\kappa)/2$, $W>\delta$ on $[-\ell_*,\ell_*]$ and $\operatorname{supp}W\subset[-\rho,\rho]$ with $\rho=\pi/(2\varepsilon)$. Moreover, \eqref{fd-small} gives $W\le\kappa\max P_L<(1+\kappa)\bar m/2$ for small $L$.

	By \eqref{eq:constant-rate} with $\mu=\bar m$ and Lemma~\ref{lem:finite-time-L}, there is $T>0$ such that, for all small $L$, the solution of \eqref{eq-model} satisfies $[-\rho,\rho]\subset(g(T),h(T))$ and $u(T,\cdot)>(1+\kappa)\bar m/2$ on $[-\rho,\rho]$. Hence $\operatorname{supp}W\subset[g(T),h(T)]$ and $u(T,\cdot)>W$ on $\operatorname{supp}W$. The comparison argument at the end of Step~1 of the proof of Theorem~\ref{crit:width} then shows that $[-\ell_*,\ell_*]\subset[g(t),h(t)]$ for all $t\ge T$. This excludes vanishing, and by Step~2 it also excludes transition. Therefore the solution spreads by Theorem~\ref{intro:bounded-limits}, and spreading occurs in both directions by \eqref{eq:directions} and Step~2.

	\par\smallskip\noindent\textit{(ii)}\enspace Suppose first that $M(0)<\delta$. Since the interval $[a,b]$ in \eqref{intro:ab} does not depend on $L$, we have $m_L<\delta$ on $[a,b]$ for large $L$, and vanishing occurs by Theorem~\ref{intro:given-data}(iii). If $M(0)>\delta$ and $\min M\ge\delta$, then $m_L>\delta$ on $[g_0,h_0]$ for large $L$, and spreading occurs in both directions by Theorem~\ref{intro:given-data}(i).

	Suppose now that $M(0)>\delta>\min M$. Then $M$ is nonconstant, and by Lemma~\ref{lem:equilibrium} and \eqref{fd-large}, $\lambda_L>0$ and $\delta_{\rm c}^\pm(L)<\min P_L<\delta$ for large $L$, so no solution spreads by Theorem~\ref{intro:threshold}(iii). It remains to show that vanishing does not occur for large $L$. Choose $\delta<\beta<M(0)$, $\delta/\beta<\kappa<1$ and $\varepsilon>0$ with $d\varepsilon^2\le\beta(1-\kappa)/2$, and let $W(x)=\kappa\beta\cos(\varepsilon x)$ if $|x|\le\rho:=\pi/(2\varepsilon)$ and $W(x)=0$ otherwise. For large $L$ we have $m_L\ge\beta$ on $[-\rho,\rho]$, and hence, wherever $W>0$,
	\[
	dW''+W(m_L-W)\ge\big(\beta-d\varepsilon^2-\kappa\beta\big)W\ge\frac{\beta(1-\kappa)}2\,W .
	\]
	Since $W\le\kappa\beta<M(0)$, it follows from \eqref{eq:constant-rate} with $\mu=M(0)$ and Lemma~\ref{lem:finite-time-L} that there is $T>0$ such that, for all large $L$, $\operatorname{supp}W\subset[g(T),h(T)]$ and $u(T,\cdot)>W$ on $\operatorname{supp}W$. As in (i), the comparison argument in the proof of Theorem~\ref{crit:width} shows that $[g(t),h(t)]$ contains the interval $\{x:W(x)\ge\delta\}$, which has positive length, for all $t\ge T$. Thus vanishing does not occur, and Theorem~\ref{intro:bounded-limits} gives transition.
\end{proof}

The next lemma concerns initial data with $u_0\equiv\delta$, for which the condition in Theorem~\ref{intro:given-data}(i) can be weakened.

\begin{lemma}\label{lem:constant-data}
	Suppose that $m_L\ge\delta$ on $\mathbb R$ and $u_0\equiv\delta$ on $[g_0,h_0]$. Then
	\begin{equation}\label{intro:intersection}
		\text{spreading occurs in both directions}
		\Longleftrightarrow
		(g_0,h_0)\cap\{x:m_L(x)>\delta\}\ne\varnothing.
	\end{equation}
	If the intersection in \eqref{intro:intersection} is empty,
	the solution is stationary, with $u\equiv\delta$, $g\equiv g_0$
	and $h\equiv h_0$.
\end{lemma}
\begin{proof}
	Comparison with $\delta$ gives $u\ge\delta$, and hence $g'\le0\le h'$ and $[g_0,h_0]\subset[g(t),h(t)]$ for $t>0$. If $m_L(x)>\delta$ at some $x\in(g_0,h_0)$, then transition is impossible by Theorem~\ref{thm:neutral}, since $m_L$ would have to be identically $\delta$ on $[g_\infty,h_\infty]\supset[g_0,h_0]$, and spreading occurs in both directions. If the intersection in \eqref{intro:intersection} is empty, then $m_L\equiv\delta$ on $[g_0,h_0]$ by continuity, and $u\equiv\delta$, $g\equiv g_0$, $h\equiv h_0$ is the unique solution.
\end{proof}

For $\min M\ge\delta$ and $u_0\equiv\delta$ on $[1,h_0]$ with $h_0>1$, writing $y=x/L$ in \eqref{intro:intersection} gives
\begin{equation}\label{eq:period-intersection}
    \text{spreading in both directions}
	\quad\Longleftrightarrow\quad
    (1/L,h_0/L)\cap\{y:M(y)>\delta\}\ne\varnothing .
\end{equation}
The next example shows that for a single function $M$ the set of periods for which spreading occurs can have arbitrarily many connected components as $h_0$ varies.

\begin{example}\label{ex:plateau}
	Fix $d>0$ and $0<\delta<1$. Let $M=\delta+(1-\delta)\phi$, where $\phi$ is a smooth $1$-periodic function with $0\le\phi\le1=\max\phi$ and
	\[
	\{y:\phi(y)>0\}=\{y:M(y)>\delta\}=\bigcup_{n\in\mathbb Z}(n+1/3,n+2/3).
	\]
	Then the least period of $M$ is one. Take $u_0\equiv\delta$ on $[1,3/2]$. Then
	\[
	\begin{aligned}
		&\text{spreading in both directions} &&\text{for } L\in(0,9/8)\cup(3/2,9/2),\\
		&u(t,\cdot)\equiv\delta,\ g(t)=1,\ h(t)=3/2 &&\text{for } L\in[9/8,3/2]\cup[9/2,\infty).
	\end{aligned}
	\]

    More generally, for $h_0>1$ the intersection in \eqref{eq:period-intersection} is nonempty if and only if $1/L<n+2/3$ and $h_0/L>n+1/3$ for some integer $n\ge0$. Thus spreading occurs if and only if
    \[
      L\in\bigcup_{n\ge0}I_n,\qquad I_n=\left(\frac{1}{n+2/3},\frac{h_0}{n+1/3}\right).
    \]
    Since both endpoints of $I_n$ decrease with $n$,
    \[
    I_n\cap I_{n+1}\ne\varnothing
    \iff\frac{h_0}{n+4/3}>\frac1{n+2/3}
    \iff(h_0-1)(n+2/3)>2/3 .
	\]
	For $h_0=3/2$, this holds if and only if $n\ge1$, and hence $\bigcup_{n\ge1} I_n=(0,9/8)$ and $I_0=(3/2,9/2)$.

    For the same $M$ and any integer $N\ge1$, take $h_0=1+1/(3N)$. Then $(h_0-1)(n+2/3)<2/3$ for $0\le n<N$, so $\sup I_{n+1}<\inf I_n$ for these $n$. Since both endpoints of $I_n$ decrease with $n$, no other interval intersects these $N$ gaps, and $\bigcup_{n\ge0} I_n$ has at least $N+1$ components.
\end{example}

\begin{example}\label{ex:infinite}
	Fix $d>0$ and $0<\delta<1$, and let $u_0\equiv\delta$ on $[g_0,h_0]=[1,3/2]$. We construct a smooth function $M$ with $M(0)=\min M=\delta$ such that spreading occurs in both directions if and only if $L$ belongs to the set in \eqref{infinite:set}. Take a smooth function $\phi$ supported on $[1/4,1/2]$ and positive in $(1/4,1/2)$, with a unique maximum equal to one. On $[0,1]$ define
	\[
	M(y)=\delta+(1-\delta)\sum_{j=0}^\infty
	e^{1-8^{2j}}\phi(8^j y).
	\]
	The supports of $\phi(8^j\,\cdot)$ are pairwise disjoint, and the series and all its derivatives converge uniformly on $[0,1]$, since $\sum_{j\ge0}8^{kj}e^{-8^{2j}}<\infty$ for every integer $k\ge0$. As all derivatives of positive order vanish at $y=0$ and $y=1$, the $1$-periodic extension of $M$ is smooth, and it has least period one since $M$ has a unique maximum point in $[0,1)$.

	By \eqref{eq:period-intersection} with $h_0=3/2$, spreading occurs in both directions if and only if $(1/L,3/(2L))$ intersects $(n+8^{-j}/4,n+8^{-j}/2)$ for some integers $n,j\ge0$, that is,
	\[
	L\in\bigcup_{n,j\ge0}
	\left(\frac{1}{n+8^{-j}/2},\frac{3}{2(n+8^{-j}/4)}\right).
	\]
	The terms with $n=0$ are the pairwise disjoint intervals $(2\cdot8^j,6\cdot8^j)$. For fixed $n\ge1$, all the intervals with $j\ge0$ contain $1/n$, since $8^{-j}/4<n/2$. Their left endpoints have the minimum $1/(n+1/2)$, attained at $j=0$, and their right endpoints increase to $3/(2n)$ as $j\to\infty$, so their union is $(1/(n+1/2),3/(2n))$. These unions overlap for successive $n\ge1$, since $3/(2(n+1))>1/(n+1/2)$, and together they give $(0,3/2)$. Thus spreading occurs in both directions if and only if $L$ belongs to the set in \eqref{infinite:set}. For every other $L>0$, $m_L\equiv\delta$ on $[1,3/2]$, and the solution is $u\equiv\delta$, $g\equiv1$, $h\equiv3/2$.
\end{example}

\begin{proof}[Proof of Corollary~\ref{intro:infinite}]
    Suppose first that $a>0$, where $a$ and $b$ are given by \eqref{intro:ab}. Choose $0<a'<a<b<b'$ and a geometric sequence $(L_j)_{j\ge0}$ with $L_0>4b'$ and common ratio greater than $b'/a'$. The intervals $[a'/L_j,b'/L_j]$ are pairwise disjoint and contained in $(0,1/4)$, since
    \[
        0<\frac{b'}{L_{j+1}}<\frac{a'}{L_j}<\frac{b'}{L_j}\le\frac{b'}{L_0}<\frac14 .
    \]
    To obtain the same sets of periods in (i) and (ii), put
    \[
        I_j=\left(\frac b{b'}L_j,\frac a{a'}L_j\right),\qquad
        V=\bigcup_{j\ge0} I_{2j},\qquad W=\bigcup_{j\ge0} I_{2j+1}.
    \]
    Then $L_j\in I_j$, and
    \[
        L\in I_j\quad\Longleftrightarrow\quad
        [a/L,b/L]\subset(a'/L_j,b'/L_j).
    \]
    Since the intervals on the right are pairwise disjoint, so are the intervals $I_j$, which tend to infinity as $j\to\infty$ and lie alternately in $V$ and $W$.

    Let $\phi$ be a smooth function supported on $[a',b']$, positive in $(a',b')$ and with maximum one, and let $\Theta$ be a smooth function supported in $(1/2,1)$ with a unique maximum equal to $1-\delta$. On $[0,1]$ set
    \[
        M(y)=\delta+\Theta(y)\pm\frac14\min\{\delta,1-\delta\}
        \sum_{j=0}^\infty e^{-L_{2j}^2}\phi(L_{2j}y),
    \]
    with the plus sign and $\Theta\ge0$ in (i), and with the minus sign and $-\delta/2<\min\Theta<0$ in (ii). As in Example~\ref{ex:infinite}, the $1$-periodic extension of $M$ is smooth, since $\sum_{j\ge0}L_j^ke^{-L_j^2}<\infty$ for every integer $k\ge0$. The supports of $\Theta$ and the functions $\phi(L_{2j}\,\cdot)$ are pairwise disjoint, so $M(0)=\delta$, $\min M=\delta$ in (i) and $0<\min M<\delta$ in (ii). Moreover, $M=1$ only at the maximum point of $\Theta$ in $[0,1)$, so $M$ has least period one.

    For $L\in I_j$, the open interval $(a'L/L_j,b'L/L_j)$ contains $[a,b]$, and for $x$ in this open interval $\Theta(x/L)=0$, $\phi(L_jx/L)>0$ and $\phi(L_ix/L)=0$ for $i\ne j$. If $j$ is odd, then $m_L\equiv\delta$ on $(a^\prime L/L_j,b^\prime L/L_j)$, so Theorem~\ref{intro:given-data}(ii) gives transition for every $L\in W$ in both (i) and (ii). If $j$ is even, then for $x\in[a,b]$,
    \[
        m_L(x)-\delta=\pm\frac14\min\{\delta,1-\delta\}e^{-L_j^2}\phi(L_jx/L).
    \]%
    For every $L\in V$, Theorem~\ref{intro:given-data}(i) therefore gives spreading in both directions in (i), while Theorem~\ref{intro:given-data}(iii) gives vanishing in (ii). Thus the conclusions hold on the intervals $I_j$.

    If $b<0$, replacing $x$ by $-x$ in the initial data replaces $[a,b]$ by $[-b,-a]\subset(0,\infty)$. Applying the above construction to these data and replacing the resulting $M(y)$ by $M(-y)$ gives the conclusions for the original data.
\end{proof}

The following lemma gives sufficient conditions under which, for fixed initial data, vanishing persists or remains excluded under small changes in $L$. It will be used to prove that the conclusions in Theorem~\ref{intro:cosine-infinite} hold throughout a neighborhood of the corresponding value of $L$.

\begin{lemma}\label{lem:period-persistence}
	Fix $M$, $d$, $\delta$ and initial data satisfying \eqref{eq:initial}, and let $L_*>0$.
	\begin{enumerate}
		\item[(i)] If for $L=L_*$ vanishing occurs at a point $x_*$ with $m_{L_*}(x_*)<\delta$, then vanishing occurs for all $L$ sufficiently close to $L_*$.
		\item[(ii)] If $\lambda_{L_*}>0$ and for $L=L_*$ transition occurs with a limiting density $U$ satisfying $\max U>\delta$, then vanishing does not occur for any $L$ sufficiently close to $L_*$.
	\end{enumerate}
\end{lemma}

\begin{proof}
	We use the notation in Lemma~\ref{lem:finite-time-L}.

	\par\smallskip\noindent\textit{(i)}\enspace By Proposition~\ref{crit:vanishing}, there is $T>0$ such that $u_{L_*}(T,\cdot)\le\delta$ and $m_{L_*}<\delta$ on $[g_{L_*}(T),h_{L_*}(T)]$. Hence, for $L=L_*$, the interval $[a,b]$ in \eqref{intro:ab} calculated with $u_{L_*}(T,\cdot)$ on $[g_{L_*}(T),h_{L_*}(T)]$ as the initial data is $[g_{L_*}(T),h_{L_*}(T)]$. By \eqref{eq:finite-time-L} and the locally uniform convergence $m_L\to m_{L_*}$, $m_L<\delta$ also holds on the corresponding interval calculated with $u_L(T,\cdot)$ for all $L$ sufficiently close to $L_*$, and Theorem~\ref{intro:given-data}(iii) gives vanishing for these $L$.

	\par\smallskip\noindent\textit{(ii)}\enspace By assumption, there are $x_1\in\mathbb R$ and $\varepsilon>0$ such that $U(x_1)>\delta+3\varepsilon$. Since $\lambda_L$ is continuous in $L$, Lemma~\ref{lem:uniform-equilibrium} gives $p>0$ with $P_L\ge p$ for all $L$ close to $L_*$, and by Lemma~\ref{lem:positive-density} one may take $\eta=p\min\{\delta,\min u_0\}$ for all these $L$. The constant $C=BC_0$ in \eqref{fi-early} is also bounded independently of $L$. Therefore $T$ can be chosen independently of $L$ such that
	\[
	(C/\eta)e^{-\eta T}<\varepsilon\quad\text{and}\quad u_{L_*}(T,x_1)>\delta+2\varepsilon .
	\]
	By \eqref{eq:finite-time-L} and \eqref{fi-early} with $s=T$, for all $L$ sufficiently close to $L_*$ and all $t\ge T$,
	\[
	u_L(t,x_1)\ge u_L(T,x_1)-(C/\eta)e^{-\eta T}>\delta+\varepsilon .
	\]
	This excludes vanishing, in which case $u_L(t,x_1)\to\delta$ as $t\to\infty$ by Theorem~\ref{intro:bounded-limits}(i).
\end{proof}

\begin{proof}[Proof of Theorem~\ref{intro:cosine-infinite}]
    Since $\bar m=a<\delta$, no solution spreads for small $L$ by Theorem~\ref{intro:small-large}(i). Moreover, $\lambda_L>a\ge0$ for every $L>0$ by Lemma~\ref{lem:equilibrium}.

    \par\smallskip\noindent\textit{Step 1.}\enspace We first consider the values of $L$ for which $m_L(c)=1$ or $m_L(c)=2a-1$. Since $m_L(c)=a+(1-a)\cos(2\pi c/L)$, for $0<L\le |c|$,
	\[
        \begin{aligned}
        m_L(c)=1&\iff L=L_n:=\frac{|c|}{n},\\
        m_L(c)=2a-1&\iff L=\widehat L_n:=\frac{|c|}{n+1/2},
        \end{aligned}
        \qquad\text{for some integer } n\ge1 .
	\]
	Let $\sigma=1$ for $L=L_n$ and $\sigma=-1$ for $L=\widehat L_n$. In both cases
	\[
	m_L(x)=a+\sigma(1-a)\cos\big(2\pi(x-c)/L\big),
	\]
	so $m_L$ and the initial data are symmetric about $c$, and uniqueness gives $g(t)+h(t)=2c$ and $u(t,2c-x)=u(t,x)$. In particular, vanishing can occur only at $c$. For $L=L_n$, $m_L(c)=1>\delta$, so vanishing is excluded by Theorem~\ref{intro:bounded-limits}(i), and transition occurs for all sufficiently large $n$ since spreading does not occur.

	\par\smallskip\noindent\textit{Step 2.}\enspace We show that transition does not occur for $L=\widehat L_n$ if $n$ is sufficiently large. Suppose that transition occurs for $L=L_n$ or $L=\widehat L_n$. By the symmetry in Step~1, the limiting interval has the form $[c-R,c+R]$ and $U(2c-x)=U(x)$ on it. We claim that $R<L$ for all sufficiently small $L$.

	Choose $x_0\in[c,c+R]$ where $U$ attains its maximum. Then $U'(x_0)=0$ and $U''(x_0)\le0$, also when $x_0=c+R$ since $U'(c+R)=0$. Hence $\delta\le U(x_0)\le m_L(x_0)\le1$, and \eqref{intro:stationary-interval} gives $|U''|\le2/d$ on $[c-R,c+R]$. Suppose that $R\ge L$. Then $[x_0-L,x_0]\subset[c-R,c+R]$ and $0\le U(x_0)-U(x)\le L^2/d$ on $[x_0-L,x_0]$, so
	\begin{equation}\label{eq:cos-max-local}
		\begin{aligned}
			dU''&=U(x_0)\big(U(x_0)-m_L\big)+\big(U-U(x_0)\big)\big(U+U(x_0)-m_L\big)\\
			&\ge U(x_0)(\delta-m_L)-3L^2/d .
		\end{aligned}
	\end{equation}
	Multiply \eqref{eq:cos-max-local} by $2(x-x_0+L)/L^2$, which has integral one over $[x_0-L,x_0]$ and vanishes at $x_0-L$, and integrate over $[x_0-L,x_0]$. Since $U'(x_0)=0$, integration by parts gives $2d[U(x_0-L)-U(x_0)]/L^2\le0$ on the left-hand side, while
	\[
	\frac{2}{L^2}\int_{x_0-L}^{x_0}(x-x_0+L)\cos\big(2\pi(x-c)/L\big)\,dx
	=\frac{\sin\big(2\pi(x_0-c)/L\big)}{\pi}.
	\]
	Therefore
	\[
	0\ge U(x_0)\left[\delta-a-\sigma(1-a)\frac{\sin\big(2\pi(x_0-c)/L\big)}{\pi}\right]
	-\frac{3L^2}{d}
	\ge\delta\left(\delta-a-\frac{1-a}{\pi}\right)-\frac{3L^2}{d}.
	\]%
	Since $\delta>a+(1-a)/\pi$, the last expression is positive for all sufficiently small $L$, a contradiction. This proves $R<L$.

	Put $s=R/L\in(0,1)$. Since $U(c+R)=\delta$, $U'(c+R)=0$ and $|U''|\le2/d$, Taylor's formula and symmetry give $|U-\delta|\le R^2/d\le L^2/d$ on $[c-R,c+R]$. Moreover, $U'(c)=0=U'(c+R)$, and hence integrating \eqref{intro:stationary-interval} over $[c,c+R]$ yields
	\begin{equation}\label{eq:cos-average}
	0=\frac1{\delta R}\int_c^{c+R}U(m_L-U)\,dx
	=a-\delta+\sigma(1-a)\frac{\sin(2\pi s)}{2\pi s}+O(L^2)\quad\text{as }L\downarrow0,
	\end{equation}
	where $U(m_L-U)-\delta(m_L-\delta)=(U-\delta)(m_L-U-\delta)$ shows that the error is at most $3L^2/(d\delta)$, uniformly in $s$. For $\sigma=-1$, since $\sin z/z\ge0$ for $0<z\le\pi$ and $\sin z/z\ge-1/\pi$ for $z>\pi$, the right-hand side of \eqref{eq:cos-average} is at most
	\[
	a-\delta+\frac{1-a}\pi+O(L^2)<0
	\]
	for small $L$. Hence transition does not occur for $L=\widehat L_n$ if $n$ is sufficiently large. Since spreading does not occur either, vanishing then occurs at $c$ by Step~1, where $m_{\widehat L_n}(c)=2a-1<\delta$.

    \par\smallskip\noindent\textit{Step 3.}\enspace We show that the same conclusions hold for $L$ close to $L_n$ and $\widehat L_n$, respectively, if $n$ is sufficiently large. For $L=\widehat L_n$, Lemma~\ref{lem:period-persistence}(i) gives an open interval $J_n$ containing $\widehat L_n$ such that vanishing occurs for all $L\in J_n$.

    For $L=L_n$, Step~1 gives transition, and \eqref{eq:cos-average} with $\sigma=1$ and $\delta>a$ gives $\sin(2\pi s)>0$, that is, $0<s<1/2$, for all large $n$. We claim that $\max U>\delta$. Otherwise $U$ attains its maximum $\delta$ at $x=c+R$, where $U'(c+R)=0$, so $U''(c+R)\le0$ and hence $m_L(c+R)\ge\delta$ by \eqref{intro:stationary-interval}. Since $R<L/2$, $m_L$ is strictly decreasing on $[c,c+R]$, and it follows that $m_L>\delta\ge U$ and $U''<0$ on $(c,c+R)$, contradicting $U'(c)=U'(c+R)=0$. Since $\lambda_{L_n}>0$, Lemma~\ref{lem:period-persistence}(ii) and Theorem~\ref{intro:small-large}(i) give an open interval $I_n$ containing $L_n$ such that transition occurs for all $L\in I_n$.

	Since $L_{n+1}<\widehat L_n<L_n$, $I_n$ and $J_n$ can be chosen so small that $\sup I_{n+1}<\inf J_n$ and $\sup J_n<\inf I_n$ for all large $n$. The intervals $I_n$ and $J_n$ are then pairwise disjoint and accumulate at $0$, and transition and vanishing occur alternately on them.
\end{proof}

\phantomsection\addcontentsline{toc}{section}{Use of AI tools}
\section*{Use of AI tools}
During the preparation of this work, the author consulted a generative AI tool for preliminary exploration. After using this tool, the author independently verified all mathematical arguments and takes full responsibility for the content of the publication.

\begingroup
\small
\phantomsection
\endgroup
\end{document}